\documentclass{amsart}
\usepackage{amssymb}
\usepackage[margin=1.25in]{geometry}
\usepackage{enumitem}
\usepackage{booktabs}
\usepackage{array}
\usepackage{placeins}
\usepackage{needspace}
\usepackage[tableposition=top]{caption}
\usepackage[hidelinks]{hyperref}
\allowdisplaybreaks

\newtheorem{theorem}{Theorem}[section]
\newtheorem{lemma}[theorem]{Lemma}
\newtheorem{proposition}[theorem]{Proposition}
\newtheorem{corollary}[theorem]{Corollary}
\newtheorem*{restatedshort}{Theorem~\ref{thm:intro-short}}
\newtheorem*{restatedorder}{Theorem~\ref{thm:intro-order}}
\newtheorem*{restatedfull}{Theorem~\ref{thm:full-families}}
\newtheorem*{restatedfamilies}{Theorem~\ref{thm:intro-families}}
\theoremstyle{definition}
\newtheorem{problem}[theorem]{Problem}
\newtheorem{example}[theorem]{Example}
\theoremstyle{remark}
\newtheorem*{remark}{Remark}

\newcommand{\blocksize}{}

\ExplSyntaxOn
\seq_new:N \l_ksix_block_entries_seq
\box_new:N \l_ksix_block_measure_box
\dim_new:N \l_ksix_block_width_dim
\dim_new:N \l_ksix_block_gap_dim
\int_new:N \l_ksix_block_cols_int
\int_new:N \l_ksix_block_col_int
\NewDocumentEnvironment{alignedblocklist}{O{0}+b}
  {
    \int_set:cn {@beginparpenalty} {10000}
    \begin{list}{}{\setlength{\leftmargin}{2em}\setlength{\rightmargin}{0pt}
      \setlength{\topsep}{4pt}\setlength{\parsep}{0pt}}
    \raggedright\item[]
    \seq_clear:N \l_ksix_block_entries_seq
    \cs_set_protected:Npn \blockentry ##1 {\seq_put_right:Nn \l_ksix_block_entries_seq {##1}}
    #2
    \dim_zero:N \l_ksix_block_width_dim
    \dim_set:Nn \l_ksix_block_gap_dim {1em}
    \seq_map_inline:Nn \l_ksix_block_entries_seq
      {
        \hbox_set:Nn \l_ksix_block_measure_box {##1}
        \dim_set:Nn \l_ksix_block_width_dim
          {\dim_max:nn {\l_ksix_block_width_dim}{\box_wd:N \l_ksix_block_measure_box}}
      }
    \int_set:Nn \l_ksix_block_cols_int
      {\fp_eval:n { max(1,min(\seq_count:N \l_ksix_block_entries_seq,
        floor((\dim_to_fp:n {\linewidth}+\dim_to_fp:n {\l_ksix_block_gap_dim})/
          (\dim_to_fp:n {\l_ksix_block_width_dim}+\dim_to_fp:n {\l_ksix_block_gap_dim})))) }}
    \int_compare:nNnT {#1} > {0} {\int_set:Nn \l_ksix_block_cols_int {#1}}
    \int_zero:N \l_ksix_block_col_int
    \seq_map_inline:Nn \l_ksix_block_entries_seq
      {
        \int_compare:nNnTF {\l_ksix_block_col_int} = {0} {\noindent} {\kern\l_ksix_block_gap_dim}
        \hbox_to_wd:nn {\l_ksix_block_width_dim} {##1\hfil}
        \int_incr:N \l_ksix_block_col_int
        \int_compare:nNnT {\l_ksix_block_col_int} = {\l_ksix_block_cols_int}
          {\par\int_zero:N \l_ksix_block_col_int}
      }
    \par\end{list}
  }{}
\ExplSyntaxOff
\newcommand{\F}{\mathbb{F}}
\newcommand{\Z}{\mathbb{Z}}
\newcommand{\dev}{\operatorname{dev}}
\newcommand{\GL}{\mathrm{GL}}
\newcommand{\Aut}{\mathrm{Aut}}
\newcommand{\cF}{\mathcal{F}}
\newcommand{\cB}{\mathcal{B}}

\newcommand{\cH}{\mathcal{H}}

\newcommand{\cA}{\mathcal{A}}
\newcommand{\cT}{\mathcal{T}}
\newcommand{\repourl}{\url{https://github.com/xnlu-math/k6-nonabelian-difference-families}}
\newcommand{\shortblock}[3]{\langle#1\rangle\{#2,#3\}}

\title{Difference families of block size $6$ over non-abelian groups}
\author{Xiao-Nan Lu}
\address{Department of Electrical, Electronics and Computer Engineering, Gifu University, 1-1 Yanagido, Gifu 501-1193, Japan}
\email{lu.xiaonan.b3@f.gifu-u.ac.jp}
\thanks{This work was partly supported by JSPS KAKENHI Grant Numbers JP22K13949 and JP24K14819.}
\subjclass[2020]{Primary 05B10, 20B25; Secondary 05B05, 05E18, 20D60}
\keywords{difference family, relative difference family, short orbit, Steiner system, point-regular, $1$-rotational}

\begin{document}

\begin{abstract}
We study (relative) difference families of block size $6$ over groups of odd order. Such difference families give
point-regular Steiner systems
$S(2,6,v)$ with $v \equiv 21 \pmod{30}$ and $1$-rotational ones with $v \equiv 16 \pmod{30}$. In these two cases, short base blocks are unavoidable. We show that every short base block is a union of two cosets of a
non-normal subgroup of order $3$. In contrast to block sizes $3$, $4$, and $5$, the group must be
non-abelian. We also determine which odd integers are orders of groups with a non-normal subgroup of order $3$.
We construct point-regular designs for $15$ new orders and $1$-rotational designs for $17$ new orders. These
include the orders $v \in \{231,286,316,351,376,406,471,646,651,676\}$, which were listed as unsolved in the
\textit{Handbook of Combinatorial Designs} (2007). Together with nonexistence results, our constructions determine the
existence of both types of designs for $v<1000$. For $A$ trivial or $A=\mathbb{Z}_5$, we determine the prime powers $q$
for which there is a difference family with only full base blocks over $A \times(\mathbb{F}_q \rtimes \mathbb{Z}_3)$ relative to the
subgroup $A \times \mathbb{Z}_3$. A recursive construction based on these difference families then yields point-regular designs
over $\mathbb{F}_q \rtimes \mathbb{Z}_3$ for infinitely many $q \equiv 7 \pmod{30}$ and $1$-rotational designs over $\mathbb{Z}_5 \times(\mathbb{F}_q \rtimes \mathbb{Z}_3)$ for infinitely many
$q \equiv 1 \pmod 6$, and more generally over $R \rtimes \mathbb{Z}_3$ and $\mathbb{Z}_5 \times(R \rtimes \mathbb{Z}_3)$, where $R$ is a product of finite fields.
\end{abstract}

\maketitle

\section{Introduction}\label{sec:intro}

Let $V$ be a finite set of $v$ points, and let $\cB$ be a family of $k$-subsets of $V$, called \emph{blocks}.
The pair $(V,\cB)$ is a Steiner system $S(2,k,v)$, or a $2$-$(v,k,1)$ design, if every pair of distinct points
of $V$ lies in exactly one block of $\cB$. A design $(V,\cB)$ is \emph{point-regular} over a group $G$ if $G$ is
a group of automorphisms acting regularly on $V$, and it is \emph{$1$-rotational} over $G$ if $G$ fixes one point
and acts regularly on the others. Difference families are the standard tool for constructing point-regular
and $1$-rotational designs (see \cite[\S\S16.1 and 16.6]{AB}). For $k=6$, the necessary conditions for the
existence of an $S(2,6,v)$ are $v \equiv 1$ or $6 \pmod{15}$; such orders are called \emph{admissible}.

Let $G$ be a finite group, written multiplicatively with identity $1$, and let $B$ be a $k$-subset of $G$. The
\emph{stabilizer} of $B$ is $G_B=\{g \in G:g B=B\}$. The multiset
\[
\Delta B=[\,x^{-1} y:x,y \in B,\ x \ne y\,]
\]
is called the \emph{list of differences} of $B$. Every element of $G$ occurs in $\Delta B$ a multiple of $|G_B|$ times, and the \emph{list of partial differences} $\partial B$ is the multiset
obtained from $\Delta B$ by dividing every multiplicity by $|G_B|$. For a subgroup
$N$ of $G$, a family $\cF$ of $k$-subsets of $G$ is a \emph{$(G,N,k,1)$ relative difference family}
if $\biguplus_{B \in \cF} \partial B$ contains every element of $G \setminus N$ exactly once and no
element of $N$. For $N=\{1\}$, it is called a \emph{$(G,k,1)$ difference family}. In this paper, we use the term
\emph{difference family} also when $|N|>1$, with $N$ specified in the notation. The members of a difference
family $\cF$ are called \emph{base blocks}. A base block $B$ is \emph{full} if $G_B$ is trivial, and \emph{short}
otherwise. We write $\dev \cF=\{g B:g \in G,\ B \in \cF\}$ for the development of $\cF$. 

If $\cF$ is a $(G,k,1)$ difference family, then $(G,\dev \cF)$ is a point-regular $S(2,k,|G|)$ over $G$. If
$\cF$ is a $(G,N,k,1)$ difference family with $|N|=k-1$, then adding a point $\infty$ and the blocks
$\{\infty\}\cup g N$ $(g \in G)$ to $\dev \cF$ gives a $1$-rotational $S(2,k,|G|+1)$ over $G$. Conversely, every
point-regular or $1$-rotational $S(2,k,v)$ over $G$ arises in this way from a difference family $\cF$, consisting
of one block from each $G$-orbit of blocks not containing $\infty$ (see
\cite[\S\S16.1 and 16.6]{AB}, \cite{BurPR,BZ99,Bur01}).

Difference families over abelian groups have been studied extensively (see, e.g.,
\cite[Theorems 16.66 and 16.79]{AB}). Over an abelian group, a short base block is a coset of a subgroup of order $k$
(see \cite[Theorem 2.2]{BurPR}, \cite[Corollary 2.4]{BZ99}, \cite[Remark 16.5(5)]{AB}).
Similarly, when $k$ is an odd prime, short base blocks are cosets of subgroups of order $k$, regardless of whether $G$ is abelian or not.
When $k$ is a power of $2$ and $|G|$ is odd, every difference family with block size $k$ over $G$ has no short base blocks.

For $k=6$, if $G$ is an abelian group of odd order, there is no subgroup of order $6$, so every base block is full,
contributes $30$ partial differences, and hence $|G| \equiv |N| \pmod{30}$.
Consequently, over an abelian group of odd order, a point-regular $S(2,6,v)$ can exist only if
$v \equiv 1 \pmod{30}$, and a $1$-rotational $S(2,6,v)$ only if $v \equiv 6 \pmod{30}$.

In this paper, we consider the remaining cases with $|G|$ odd, namely $v \equiv 21 \pmod{30}$ for point-regular designs and
$v \equiv 16 \pmod{30}$ for $1$-rotational designs. In both cases, difference families must have short base blocks, so the underlying groups must be non-abelian.
This is quite different from block sizes $k=3,4,5$, for which short base blocks never
rule out abelian groups. Thus $k=6$ is the smallest block size for which short base blocks force a group $G$ of odd
order to be non-abelian.

For $v \equiv 21$ or $16 \pmod{30}$, point-regular designs are known for $v=111,171,441$ \cite{AG,AM,BHR2,Mil78,Mil96},
and $1$-rotational designs are known for $v=136,226$ \cite{AG,BHR1,BHR2}. Banakh, Hetman, and Ravsky
\cite[Example~2.1]{BHR1} also report the nonexistence of $1$-rotational designs for $v=76,106$.
Apart from these examples, little is known about such designs.

The following is the first key result, stating that, for $k=6$ and $|G|$ odd, the stabilizer of a short base
block must be a non-normal subgroup of order $3$.

\begin{theorem}\label{thm:intro-short}
Let $G$ be a group of odd order, $N \le G$, and let $\cF$ be a $(G,N,6,1)$ difference family with $f$
full and $s$ short base blocks. Then $|G|-|N|=30f+10s$. Every short base block has a translate $H \cup H b$,
where $H$ is a non-normal subgroup of order $3$ and $b^{-1} H b \ne H$, and the $2s$ subgroups $H$, $b^{-1} H b$ obtained
in this way are distinct. If $|G| \not\equiv |N| \pmod{30}$, then $s \ge 1$, and $G$ is non-abelian and has a non-normal
subgroup of order $3$.
\end{theorem}

It is natural to ask which odd integers occur as the order of a group with a non-normal subgroup of order $3$.
The second key result answers this question.

\begin{theorem}\label{thm:intro-order}
Let $n$ be an odd multiple of $3$. There is a group of order $n$ with a non-normal subgroup of order $3$ if
and only if
\[
27 \mid n,\quad \text{or}\quad p \mid n\ \text{for a prime }p \equiv 1\!\!\pmod 3,\quad \text{or}\quad
p^2 \mid n\ \text{for a prime }p \equiv 2\!\!\pmod 3.
\]
\end{theorem}

Consequently, a point-regular $S(2,6,v)$ with $v \equiv 21 \pmod{30}$ can exist only if $n=v$ satisfies the
arithmetic condition of Theorem~\ref{thm:intro-order}, and a $1$-rotational $S(2,6,v)$ with $v \equiv 16 \pmod{30}$
only if $n=v-1$ does. This gives nonexistence results for infinitely many admissible orders,
for instance $v=3p$ for every prime $p \equiv 17 \pmod{30}$ in the point-regular case and $v=15p+1$ for every
prime $p \equiv 11 \pmod{30}$ in the $1$-rotational case.

By Fisher's inequality, no $S(2,6,v)$ exists for $v=16$ or $21$. For larger orders below $1000$,
the arithmetic condition turns out to be nearly sufficient.

\begin{theorem}\label{thm:intro-ex}
Let $21<n<1000$ be an integer satisfying the condition of Theorem~\ref{thm:intro-order}.
\begin{enumerate}[label=(\roman*)]
\item If $n \equiv 21 \pmod{30}$ and $n \ne 81$, then there is a $(G,6,1)$ difference family over a group $G$ of
order $n$. These are the orders
\[
n \in \{111,171,201,231,291,351,381,441,471,621,651,711,741,831,861,891,921,981\}.
\]
\item If $n \equiv 15 \pmod{30}$ and $n \notin \{75,105\}$, then there is a $(G,Q,6,1)$ difference family with $|Q|=5$
over a group $G$ of order $n$. These are the orders
\[
n \in \{135,195,225,285,315,375,405,465,525,555,585,645,675,735,825,855,915,945,975\}.
\]
\end{enumerate}
\end{theorem}

Theorem~\ref{thm:intro-ex} contains point-regular
designs for $15$ new orders and $1$-rotational designs for $17$ new orders. For $22$ of these $32$ orders, an $S(2,6,v)$ was known before \cite{AG}, but not a
point-regular or $1$-rotational one.
For the orders excluded in Theorem~\ref{thm:intro-ex}, we show that there is no
$(G,6,1)$ difference family over a group $G$ of order $81$, and no $(G,Q,6,1)$ difference family with $|Q|=5$
over a group $G$ of order $75$ or $105$. 
Thus, for $v<1000$, the existence of a point-regular $S(2,6,v)$ with $v \equiv 21 \pmod{30}$ and of a $1$-rotational
$S(2,6,v)$ with $v \equiv 16 \pmod{30}$ is completely determined.

The \emph{Handbook of Combinatorial Designs}~\cite[Table II.3.4]{AG} lists $29$ admissible orders for which the
existence of an $S(2,6,v)$ was unsolved in 2007. Except for $v=61$, all of them lie in the classes
$v \equiv 16,21 \pmod{30}$. Among these $28$ orders, exactly $13$ satisfy the arithmetic condition of
Theorem~\ref{thm:intro-order}. For $12$ of them, a design of the corresponding type exists, in $10$ cases by our new
constructions, namely for $v \in \{231,286,316,351,376,406,471,646,651,676\}$.

Among the orders in Theorem~\ref{thm:intro-ex}, those of the form $3q$ or $15q$ with a prime power
$q \equiv 1 \pmod 3$ are $n=3p$ for $p \in \{37,67,97,127,157,277,307\}$ and $n=15q$ for
$q \in \{13,19,25,31,37,43,49,61\}$. For $n=3p$, the group in~(i) is $\F_p \rtimes \Z_3$. For $n=15q$, we construct the difference family
in~(ii) over $\Z_5 \times(\F_q \rtimes \Z_3)$, with $Q=\Z_5 \times \{(0,0)\}$.

A recursive construction extends the difference families over $\F_q \rtimes \Z_3$ and
$\Z_5 \times(\F_q \rtimes \Z_3)$ to infinite families. For subgroups $N \le L$ and a normal subgroup
$K \le L$ of $G$, it combines a $(G/K,L/K,6,1)$ difference family with only full base blocks and an $(L,N,6,1)$ difference
family by means of a $(K,6,1)$ difference matrix. In our applications, the $(G/K,L/K,6,1)$ difference family is over
$A \times(\F_q \rtimes \Z_3)$ relative to $A \times \Z_3$, where $A$ is trivial or $A=\Z_5$, and $\Z_3$ is identified with
the subgroup $\{(0,a):a \in \Z_3\}$ of $\F_q \rtimes \Z_3$. The next theorem determines when such difference families exist.

\begin{theorem}\label{thm:full-families}
Let $A$ be trivial or $A=\Z_5$, let $q \equiv 1 \pmod 3$ be a prime power, and let $G=A \times(\F_q \rtimes \Z_3)$.
There is a $(G,A \times \Z_3,6,1)$ difference family with only full base blocks if and only if
$q \equiv 1 \pmod{30/|A|}$ and $(|A|,q) \ne (5,7)$.
\end{theorem}

With these difference families, the recursive construction gives the following.

\begin{theorem}\label{thm:intro-families}
Let $q_0,q_1,\dots,q_m$ be prime powers congruent to $1$ modulo $6$, and let
$R=\F_{q_0} \times \F_{q_1} \times \dots \times \F_{q_m}$, where a generator of $\Z_3$ acts on each factor by
multiplication by an element of order $3$.
\begin{enumerate}[label=(\roman*)]
\item If there is an $(\F_{q_0} \rtimes \Z_3,6,1)$ difference family and $q_1,\dots,q_m \equiv 1 \pmod{30}$, then
there is an $(R \rtimes \Z_3,6,1)$ difference family.
\item If there is a $(\Z_5 \times(\F_{q_0} \rtimes \Z_3),Q,6,1)$ difference family and $q_1,\dots,q_m \ne 7$, then
there is a $(\Z_5 \times(R \rtimes \Z_3),Q,6,1)$ difference family, where $Q=\Z_5 \times \{(0,0)\}$.
\end{enumerate}
\end{theorem}

The conditions on $q_1,\dots,q_m$ are those of Theorem~\ref{thm:full-families}.
If $q_0,\dots,q_m$ are powers of the same prime, then, for suitable elements of order $3$, the group
$R \rtimes \Z_3$ is isomorphic to $\F_{q_0 \cdots q_m} \rtimes \Z_3$. Together with the difference families above, Theorem~\ref{thm:intro-families} gives an
$(\F_q \rtimes \Z_3,6,1)$ difference family for every $q=p^{4j+1}$ with $p \in \{37,67,97,127,157,277,307\}$ and
$j \ge 0$, and a $(\Z_5 \times(\F_q \rtimes \Z_3),Q,6,1)$ difference family for every $q=p^j$ with
$p \in \{13,19,31,37,43,61\}$ and $j \ge 1$, for every $q=5^{2j}$ with $j \ge 1$, and for every $q=7^j$ with $j \ge 2$. It also applies to fields of different
characteristics.

Besides existence, we study how the structure of $G$ restricts the automorphisms of $G$ that preserve the
development of a difference family, and we determine the full automorphism groups of the $32$ new designs.
The difference families in the examples were found by computer search.
The base blocks, the developed designs, and the programs used to verify the difference
families and to prove the nonexistence results are available at \repourl.

The rest of this paper is organized as follows. Sections~\ref{sec:pre} and~\ref{sec:k6} prove
Theorems~\ref{thm:intro-short} and~\ref{thm:intro-order}, respectively. Section~\ref{sec:con} presents the
constructions, proves Theorem~\ref{thm:intro-ex} and gives the automorphism results.
Section~\ref{sec:extensions} gives a recursive construction and proves Theorems~\ref{thm:full-families} and~\ref{thm:intro-families}.
Section~\ref{sec:small} proves the nonexistence results
and determines the existence of both types of designs for $v<1000$. Section~\ref{sec:end} lists open problems.

\section{The structure and number of short base blocks}\label{sec:pre}

Throughout, $G$ is a finite group written multiplicatively, with identity $1$, acting on itself by
left multiplication. We denote the center of $G$ by $Z(G)$, and the normalizer and the centralizer of a subgroup $H$ by
$N_G(H)$ and $C_G(H)$. For $H \le G$ and $b \in G$, denote $H^b=b^{-1} H b$. For $B \subseteq G$, the stabilizer
$G_B$ and the lists $\Delta B$ and $\partial B$ are defined as in Section~\ref{sec:intro}, and
$\dev B=\{g B:g \in G\}$ is the $G$-orbit (development) of $B$, so that $|\dev B|=|G:G_B|$.
For $g \in G$, we have $\Delta(g B)=\Delta B$ and $\partial(g B)=\partial B$, since $(g x)^{-1}(g y)=x^{-1} y$ and
$|G_{gB}|=|g G_B g^{-1}|=|G_B|$.

For a $k$-subset $B$ of $G$, the stabilizer $H=G_B$ acts semiregularly on $B$, so $B$ is a union of $k/|H|$ right cosets of $H$.
For distinct $x,y \in G$, the number of blocks in $\dev B$ containing $x$ and $y$ is the multiplicity of
$x^{-1} y$ in $\partial B$. Indeed, an ordered pair $(u,v)$ of points of $B$ with $u^{-1} v=x^{-1} y$
determines the translate $x u^{-1} B$, and each such translate is obtained from exactly $|H|$ ordered pairs.
This gives the following well-known correspondence.

\begin{proposition}[see {\cite[Remarks 16.5, 16.8, and 16.75]{AB}, \cite{Bur01,BZ99}}]\label{prop:known}
Let $N \le G$ and let $\cF$ be a family of $k$-subsets of $G$ representing distinct $G$-orbits.
Then $\cF$ is a $(G,N,k,1)$ difference family if and only if $\dev \cF$ is a $k$-GDD of type
$|N|^{|G:N|}$ on $G$ whose groups are the left cosets of $N$. That is, every pair of points in distinct cosets
lies in exactly one block and no pair in the same coset lies in a block. In particular, $|G:N| \ge k$ if
$\cF \ne \emptyset$.
\end{proposition}

\begin{lemma}\label{lem:cosets}
Let $\cF$ be a $(G,N,k,1)$ difference family. For each short base block $B$ of $\cF$ with stabilizer $H$,
write $B=H b_1 \cup \dots \cup H b_m$ with distinct cosets $H b_i$.
\begin{enumerate}[label=(\roman*)]
\item For each $i$, the ordered pairs of distinct points of $H b_i$ contribute every element of
$H^{b_i} \setminus \{1\}$ exactly once to $\partial B$.
\item The subgroups $H^{b_i}$ obtained from all the cosets of all short base blocks intersect pairwise trivially,
and each of them intersects $N$ trivially.
\item If $m \ge 2$, then $H$ contains no nontrivial normal subgroup of $G$. In particular, $H$ is non-normal and
$H \cap Z(G)=\{1\}$.
\end{enumerate}
\end{lemma}
\begin{proof}
\begin{enumerate}[label=(\roman*)]
\item Put $d=|H|$. For distinct $x,y \in H$, the pair $(x b_i,y b_i)$ has difference
$b_i^{-1} x^{-1} y b_i \in H^{b_i} \setminus \{1\}$. For each $c \in H \setminus \{1\}$, the difference
$b_i^{-1} c b_i$ arises from the $d$ pairs with $y=x c$, so these pairs contribute it once to $\partial B$.
\item Let $H b$ and $H'b'$ be two different cosets of short base blocks, where $H$ and $H'$ are the
stabilizers of these blocks. Suppose that $H^b$ and ${H'}^{b'}$ share an element $c \ne 1$. By (i), the ordered
pairs of distinct points of $H b$ contribute $c$ once to $\biguplus_{B \in \cF} \partial B$. The same holds for
$H'b'$. Hence $c$ occurs at least twice in $\biguplus_{B \in \cF} \partial B$. Similarly, an element
$c \ne 1$ of $H^b \cap N$ occurs at least once there. Both contradict the definition of a $(G,N,k,1)$ difference family.
\item Let $m \ge 2$ and let $M \trianglelefteq G$ be contained in $H$. Then $M$ is contained in both
$H^{b_1}$ and $H^{b_2}$ and hence is trivial by (ii). Since $H$ is nontrivial, it is not normal in $G$, and since
$H \cap Z(G)$ is normal in $G$, it is trivial.
\end{enumerate}
\end{proof}

\begin{lemma}\label{lem:stabilizer}
Let $B$ be a $k$-subset of $G$ whose stabilizer $H$ has odd order $d$. Then $d \mid \gcd(k,\binom{k}{2})$.
\end{lemma}
\begin{proof}
Since $H$ acts semiregularly on $B$, $d$ divides $k$. A nonidentity element of $H$
fixing an unordered pair of points of $B$ setwise would interchange its two points and have order $2$.
Since $d$ is odd, $H$ therefore acts semiregularly on the $\binom{k}{2}$ pairs of points of $B$, so $d$ divides
$\binom{k}{2}$.
\end{proof}

Counting partial differences gives a further consequence of the preceding lemmas.

\begin{lemma}\label{lem:count}
Let $\cF$ be a $(G,N,k,1)$ difference family. Then
\[
|G|-|N|=\sum_{B \in \cF} \frac{k(k-1)}{|G_B|}.
\]
If $|G|$ is odd, $k$ is even, and $|G|-|N| \not\equiv 0 \pmod{k(k-1)}$, then $\cF$ has a short base block
and $G$ has a non-normal subgroup of prime order dividing $k/2$.
\end{lemma}
\begin{proof}
The counting formula follows from the fact that $\partial B$ has $k(k-1)/|G_B|$ elements and the
partial differences of $\cF$ partition $G \setminus N$. The congruence assumption implies that some
base block $B$ is short. By Lemma~\ref{lem:stabilizer}, its stabilizer has order $d>1$ dividing $k/2$,
since $\gcd(k,\binom{k}{2})=k/2$ for even $k$. Thus $B$ is a union of at least two right cosets of $G_B$.
If $p$ is a prime divisor of $d$, any subgroup of $G_B$ of order $p$ is non-normal in $G$ by
Lemma~\ref{lem:cosets}~(iii).
\end{proof}

We now specialize the above lemmas to block size $6$ to prove Theorem~\ref{thm:intro-short}.

\begin{restatedshort}[restated]
Let $G$ be a group of odd order, $N \le G$, and let $\cF$ be a $(G,N,6,1)$ difference family with $f$
full and $s$ short base blocks. Then $|G|-|N|=30f+10s$. Every short base block has a translate $H \cup H b$,
where $H$ is a non-normal subgroup of order $3$ and $b^{-1} H b \ne H$, and the $2s$ subgroups $H$, $b^{-1} H b$ obtained
in this way are distinct. If $|G| \not\equiv |N| \pmod{30}$, then $s \ge 1$, and $G$ is non-abelian and has a non-normal
subgroup of order $3$.
\end{restatedshort}
\begin{proof}
Let $B$ be a short base block with stabilizer $H_0$. By Lemma~\ref{lem:stabilizer}, $|H_0|$ divides
$\gcd(6,15)=3$, so $|H_0|=3$. Write $B=H_0 b_1 \cup H_0 b_2$. Its translate $b_1^{-1} B$ can be written as $H \cup H b$,
where $H=H_0^{b_1}$ and $b=b_1^{-1} b_2$. The two subgroups arising from these cosets are $H$ and $H^b$.
By Lemma~\ref{lem:cosets}~(iii) and~(ii), $H$ is non-normal, and the two subgroups obtained from each of the $s$ short
base blocks in this way are all distinct.

Since the stabilizers of full and short base blocks have orders $1$ and $3$, respectively,
Lemma~\ref{lem:count} gives $|G|-|N|=30f+10s$. Its last assertion for $k=6$ shows that if
$|G| \not\equiv |N| \pmod{30}$, then $s \ge 1$ and $G$ has a non-normal subgroup of order $3$, so $G$ is non-abelian.
\end{proof}

For block size $6$, the partial differences of a short base block have a particularly simple form.

\begin{lemma}\label{lem:shortdiff}
Let $\cF$ be a $(G,N,6,1)$ difference family over a group $G$ of odd order, and let $H \cup H b$ be
a short base block in the form of Theorem~\ref{thm:intro-short}. Then
\[
\partial(H \cup H b)=(H \setminus \{1\}) \cup(H^b \setminus \{1\}) \cup H b \cup b^{-1} H,
\]
and $\partial(H \cup H b)$ contains no element of $Z(G)$.
\end{lemma}
\begin{proof}
The pairs within $H$ and within $H b$ contribute $H \setminus \{1\}$ and $H^b \setminus \{1\}$ by
Lemma~\ref{lem:cosets}~(i). The ordered pairs $(x,y b)$ and $(y b,x)$ with $x,y \in H$ have differences
$x^{-1} y b \in H b$ and $b^{-1} y^{-1} x \in b^{-1} H$, each element occurring three times in $\Delta(H \cup H b)$.
This proves the formula, and the sets are pairwise disjoint by the uniqueness of partial differences.

For $h \in H$, we have $H^{hb}=H^b$ and $(H^b)^{b^{-1} h}=H$. Since $H \ne H^b$, no element of either
$H b$ or $b^{-1} H$ is central. The subgroups $H$ and $H^b$ have order $3$ and are non-normal, so neither
contains a nonidentity central element.
\end{proof}

Let $\nu(G)$ denote the number of non-normal subgroups of order $3$ of $G$.

\begin{corollary}\label{cor:k6-counts}
Let $G$ have odd order and let $\cF$ be a $(G,N,6,1)$ difference family with $f$ full and $s$ short
base blocks. Then $t=(|G|-|N|)/10$ is an integer and
\[
3f+s=t,\qquad s \equiv t \pmod 3,\qquad 2s \le \nu(G),\qquad 30f \ge |Z(G) \setminus N|.
\]
\end{corollary}
\begin{proof}
The first three relations follow from Theorem~\ref{thm:intro-short}. By Lemma~\ref{lem:shortdiff},
every element of $Z(G) \setminus N$ must be a partial difference of a full base block, which gives the last inequality.
\end{proof}

\section{Groups of odd order with a non-normal subgroup of order 3}\label{sec:k6}

By Theorem~\ref{thm:intro-short}, a $(G,N,6,1)$ difference family over a group $G$ of odd order with
$|G| \not\equiv |N| \pmod{30}$ requires a non-normal subgroup of order $3$. In this section, we determine the odd
orders $n$ for which some group of order $n$ has such a subgroup. We first clarify when a subgroup of order $3$
is normal.

\begin{lemma}\label{lem:central}
In a group of odd order, a subgroup of order $3$ is normal if and only if it is central.
\end{lemma}
\begin{proof}
A central subgroup is normal. Conversely, let $X \trianglelefteq G$ with $|X|=3$, let $x$ generate $X$, and
let $g \in G$. Since $X$ is normal, $g^{-1} x g$ is $x$ or $x^{-1}$. If $g^{-1} x g=x^{-1}$, then $g^2$ commutes with
$x$. Since $g$ has odd order, $g$ is a power of $g^2$, so $g$ also commutes with $x$. Then $x=x^{-1}$, which is
impossible. Hence $g$ commutes with $x$, and $X$ is central.
\end{proof}

We use Burnside's normal $p$-complement theorem.

\begin{theorem}[Burnside; see {\cite[Theorem 7.4.3]{Gor}}]\label{thm:burnside}
Let $P$ be a Sylow $p$-subgroup of a finite group $G$. If $P$ lies in the center of $N_G(P)$, then $G$
has a normal subgroup $K$ with $K \cap P=\{1\}$ and $G=K P$.
\end{theorem}

We now prove Theorem~\ref{thm:intro-order}.

\begin{restatedorder}[restated]
Let $n$ be an odd multiple of $3$. There is a group of order $n$ with a non-normal subgroup of order $3$ if
and only if
\[
27 \mid n,\quad \text{or}\quad p \mid n\ \text{for a prime }p \equiv 1\!\!\pmod 3,\quad \text{or}\quad
p^2 \mid n\ \text{for a prime }p \equiv 2\!\!\pmod 3.
\]
\end{restatedorder}
\begin{proof}
Suppose first that one of the three conditions holds. If $X$ is a non-normal subgroup of a group $G_0$, then $X \times \{1\}$ is a
non-normal subgroup of $G_0 \times C$ for every group $C$. So it suffices to find a group $G_0$ of odd
order $n_0$ dividing $n$ with a non-normal subgroup of order $3$. Then $G=G_0 \times \Z_{n/n_0}$ has odd
order $n$ and a non-normal subgroup of order $3$.

We use the following observation. Let $V$ be an abelian group, written additively, and let $\alpha$ be an
automorphism of $V$ of order $3$. The semidirect product $V \rtimes \langle \alpha \rangle$ consists of
the pairs $(v,\beta)$ with $v \in V$ and $\beta \in \langle \alpha \rangle$, with product
$(v,\beta)(w,\gamma)=(v+\beta(w),\,\beta \gamma)$. Its subgroup $X=\{(0,\beta):\beta \in \langle \alpha \rangle\}$
of order $3$ is not normal: choose $w \in V$ with $\alpha(w) \ne w$; then $(w,1)^{-1}=(-w,1)$ and
\[
(w,1)\,(0,\alpha)\,(-w,1)=(w,\alpha)(-w,1)=(w-\alpha(w),\,\alpha) \notin X.
\]

Let $p \equiv 1 \pmod 3$ be a prime dividing $n$. The multiplicative group $\F_p^{*}$ has order $p-1$, which is
divisible by $3$, so it contains an element $\omega$ of order $3$. Take $V=\F_p$ and let $\alpha$ be
multiplication by $\omega$. Then $G_0=\F_p \rtimes \langle \alpha \rangle$ has order $n_0=3p$, which
divides $n$ because $3 \mid n$, $p \mid n$, and $p \ne 3$.

Let $p \equiv 2 \pmod 3$ be a prime with $p^2 \mid n$. Then $3 \mid p^2-1$, so the multiplicative group
$\F_{p^2}^{*}$ contains an element $\omega$ of order $3$. Take $V=\F_{p^2}$ and let $\alpha$ be
multiplication by $\omega$. Then $G_0=\F_{p^2} \rtimes \langle \alpha \rangle$ has order $n_0=3p^2$,
which divides $n$.

Let $27 \mid n$. Let $G_0=\cH$ be the Heisenberg group of order $n_0=27$, with elements
$(x,y,z) \in \Z_3^3$ and product $(x,y,z)(x',y',z')=(x+x',\,y+y',\,z+z'+x y')$. The subgroup generated
by $(1,0,0)$ is $X=\{(0,0,0),(1,0,0),(2,0,0)\}$. Since $(0,1,0)^{-1}=(0,2,0)$ and
\[
(0,1,0)(1,0,0)(0,2,0)=(1,1,0)(0,2,0)=(1,0,2) \notin X,
\]
the subgroup $X$ is not normal.

Conversely, suppose that none of the three conditions holds. Then
\[
n=3^a\,r_1 r_2 \cdots r_k
\]
with $a \in \{1,2\}$, $k \ge 0$, and distinct primes $r_1,\dots,r_k$, all congruent to $2$ modulo $3$. Let $G$ be a
group of order $n$, and let $g \in G$ have order $3$. By Lemma~\ref{lem:central}, it suffices to show that $g$ is central.

Let $P$ be a Sylow $3$-subgroup of $G$ containing $g$. Then
$|P| \in \{3,9\}$, so $P$ is abelian, and $P$ is $\Z_3$, $\Z_9$, or $\Z_3^2$. Hence $|\Aut(P)|$ is $2$,
$6$, or $|\GL(2,3)|=48$. Conjugation gives a homomorphism $N_G(P) \to \Aut(P)$ with kernel $C_G(P)$,
so $|N_G(P):C_G(P)|$ divides $|\Aut(P)|$. This index is odd, since $n$ is odd. It is prime to $3$,
since $P$ is a Sylow $3$-subgroup of $N_G(P)$ and $P \le C_G(P)$ as $P$ is abelian. Hence the index is $1$,
that is, $N_G(P)=C_G(P)$, so $P$ lies in the center of $N_G(P)$, and by
Theorem~\ref{thm:burnside}, $G$ has a normal subgroup $K$ with $K \cap P=\{1\}$ and $G=K P$; thus
$|K|=r_1 \cdots r_k$.

We show that $g$ centralizes $K$. Fix $i \in \{1,\dots,k\}$, and let $\Omega$ be the set of Sylow
$r_i$-subgroups of $K$, which have order $r_i$. Since $K$ is normal, conjugation by $g$ maps $\Omega$
to itself. The number $|\Omega|$ divides $|K|$, so it is prime to $3$. Every orbit of
$\langle g \rangle$ on $\Omega$ has size $1$ or $3$, so some $R_i \in \Omega$ satisfies
$g R_i g^{-1}=R_i$. Then $x \mapsto g x g^{-1}$ is an automorphism of the cyclic group $R_i$ of order
$r_i$, and its order divides both $3$ and $|\Aut(R_i)|=r_i-1$. Since $r_i \equiv 2 \pmod 3$, it is the
identity, so $g$ commutes with every element of $R_i$. The subgroup generated by
$R_1,\dots,R_k$ has order divisible by each $r_i$, so it is $K$. Hence $g$ commutes with every
element of $K$.

Since $P$ is abelian and $g \in P$, the element $g$ also commutes with
every element of $P$. Every element of $G=K P$ is a product of an element of $K$ and an element of
$P$, so $g$ is central in $G$.
\end{proof}

Theorem~\ref{thm:intro-order} determines the orders for which non-normal subgroups of order $3$
can occur. For difference families with short base blocks, the number of such subgroups is also relevant,
since Corollary~\ref{cor:k6-counts} gives $2s \le \nu(G)$. If $G$ has odd order divisible by $3$ but not by $9$,
the normal subgroup of index $3$ obtained from Burnside's theorem, as in the proof of Theorem~\ref{thm:intro-order},
gives an additional bound on $s$ in terms of $|G|$.

\begin{lemma}\label{lem:index3}
Let $G$ be a group of odd order divisible by $3$ but not by $9$, and let $N \le G$ with $3 \nmid |N|$. 
Let $\cF$ be a $(G,N,6,1)$ difference family with $s$ short base blocks. Then $s \le |G|/12$.
\end{lemma}
\begin{proof}
Let $P$ be a Sylow $3$-subgroup of $G$. Then $|P|=3$, and $P$ is normal in $N_G(P)$, which has odd order.
By Lemma~\ref{lem:central}, $P$ lies in the center of $N_G(P)$. By Theorem~\ref{thm:burnside}, $G$ has a normal
subgroup $K$ of index $3$, and $3 \nmid |K|$. Every subgroup $H$ of order $3$ therefore meets $K$
trivially and is a transversal of $K$, so each coset of $H$ meets $K$ in exactly one
element. By Lemma~\ref{lem:shortdiff}, $\partial B$ contains exactly two elements of $K$ and
eight elements of $G \setminus K$ for every short base block $B$. A full base block $B$ with $n_i(B)$ points in the coset
$K_i$, where $K_0,K_1,K_2$ denote the cosets of $K$, has $2 \sum_{i=0}^2 \binom{n_i(B)}2 \le 30$ differences in $K$ and the remaining ones
outside $K$. Since $|G:K|=3$ and $3 \nmid |N|$, we have $N \le K$. Hence each of the $|G|-|K|=2|G|/3$ elements of
$G \setminus K$ occurs exactly once as a partial difference, so
\[
\frac{2|G|}3=8s+\sum_{B:~\text{full}}\Bigl(30-2 \sum_{i=0}^2 \binom{n_i(B)}2\Bigr) \ge 8s,
\]
and hence $s \le |G|/12$.
\end{proof}

For $G=\F_q \rtimes \Z_3$ with an odd prime power $q \equiv 1 \pmod 3$, where a generator of $\Z_3$ acts by
multiplication by an element of order $3$ in $\F_q^*$, the subgroup $\Z_3$ is its own normalizer, so it has $q$
conjugates. By Sylow's theorem, these are all the subgroups of order $3$, so $\nu(G)=q$. Since $|G|=3q$ and $3 \nmid q$, Lemma~\ref{lem:index3} gives $s \le q/4$ for a $(G,6,1)$
difference family, which halves the upper bound $s \le \nu(G)/2$ of
Corollary~\ref{cor:k6-counts}.

\section{Difference families with short base blocks}\label{sec:con}

In this section, we prove Theorem~\ref{thm:intro-ex} by giving explicit constructions of the $(G,6,1)$ and $(G,Q,6,1)$ difference families with $|Q|=5$, and we study the automorphisms that preserve their developments.
We describe the groups and the structure of the difference families here, and their base blocks are listed in
Appendix~\ref{app:blocks}.

Let $A$ be an abelian group, written additively, let $R$ be a
product of finite fields, and let
$w \in R$ have multiplicative order $3$. In the group $G=A \times(R \rtimes \Z_3)$, an element $a \in \Z_3$ acts on the
additive group of $R$ by $x \mapsto w^a x$. We write the elements of $G$ as $(c,x,a)$ with $c \in A$, $x \in R$, and
$a \in \Z_3$, so that
\[
(c,x,a)(d,y,b)=(c+d,\,x+w^a y,\,a+b),\qquad (c,x,a)^{-1}=(-c,-w^{-a} x,-a),
\]
and for trivial $A$ we write $(x,a)$. We identify $\Z_3$ with the subgroup $\{(0,0,a):a \in \Z_3\}$ of $G$. For distinct $x,y \in R$, the set
\[
S(x,y)=\Z_3(0,x,0) \cup \Z_3(0,y,0)
\]
is a union of two right cosets of $\Z_3$ and is fixed by $\Z_3$. For $\alpha \in \Aut(A)$ and $\beta \in R^\times$, the map
$(c,x,a) \mapsto(\alpha(c),\beta x,a)$ is an automorphism of $G$. We write $\mu(c,x,a)=(c,w x,a)$ for the map with
$\alpha=1$ and $\beta=w$. It is the inner automorphism $g \mapsto h g h^{-1}$ with $h=(0,0,1)$, and it maps $S(x,y)$ to
$S(w x,w y)$.

Let $\cF$ be a $(G,N,6,1)$ difference family and $\alpha$ an automorphism of $G$ with
$\alpha(N)=N$. Then $\alpha(\cF)$ is again a $(G,N,6,1)$ difference family. We call $\cF$ \emph{$\alpha$-invariant}
if $\alpha(\dev \cF)=\dev \cF$. Then $\Gamma=G \rtimes \langle \alpha \rangle$, in which $(g,\alpha^i)$ acts on $G$ by
$x \mapsto g\,\alpha^i(x)$, acts on $\dev \cF$, and each $\Gamma$-orbit is a union of $G$-orbits. For $\alpha \ne 1$, the map
$x \mapsto \alpha(x)$ fixes the point $1$, so it is an automorphism of the Steiner system other than the translations by
$G$. In the examples of
Appendix~\ref{app:blocks}, we list one block from each
$\Gamma$-orbit. In the examples, we use $\sigma$, $\mu$, and $\theta$ for automorphisms of orders $2$, $3$, and $4$,
respectively.

Three of the groups contain the Heisenberg group $\cH$ of order $27$ on $\Z_3^3$, with
$(x,y,z)(x',y',z')=(x+x',\,y+y',\,z+z'+x y')$; we write its elements as strings $x y z$.

We first consider the point-regular case. Table~\ref{tab:pr} summarizes the $(G,6,1)$ difference families.
Unless $G$ is given explicitly, $G=A \times(R \rtimes \Z_3)$ as above, with the element $w \in R$ of order $3$ specified in the corresponding example in Appendix~\ref{app:blocks}. In Table~\ref{tab:pr},
$\Gamma=G \rtimes \langle \alpha \rangle$ is the full automorphism group of the resulting Steiner system, with
$\alpha=1$ when $\Gamma=G$. The entries $f$ and $s$ count the full and short base blocks, respectively,
and the column ``$\#\,\Gamma$-orbits'' counts the orbits of $\Gamma$ on $\dev \cF$.

\begin{table}[tbp]
\centering\footnotesize\setlength{\tabcolsep}{4pt}
\caption{The $(G,6,1)$ difference families.}\label{tab:pr}
\begin{tabular}{rllrrrrl}
\toprule
$|G|$ & $A$ & $R$ & Order of $\alpha$ & $\#\,\Gamma$-orbits & $f$ & $s$ & Example\\
\midrule
$201$ & $\{0\}$ & $\F_{67}$ & $1$ & $16$ & $2$ & $14$ & \ref{ex:201}\\
$231$ & $\Z_{11}$ & $\F_7$ & $1$ & $9$ & $7$ & $2$ & \ref{ex:231}\\
$291$ & $\{0\}$ & $\F_{97}$ & $1$ & $23$ & $3$ & $20$ & \ref{ex:291}\\
$351$ & $\Z_9$ & $\F_{13}$ & $2$ & $9$ & $11$ & $2$ & \ref{ex:351}\\
$381$ & $\{0\}$ & $\F_{127}$ & $1$ & $30$ & $4$ & $26$ & \ref{ex:381}\\
$471$ & $\{0\}$ & $\F_{157}$ & $1$ & $25$ & $11$ & $14$ & \ref{ex:471}\\
$621$ & \multicolumn{2}{l}{$G=\Z_{23} \times \cH$} & $1$ & $22$ & $20$ & $2$ & \ref{ex:621}\\
$651$ & $\{0\}$ & $\F_7 \times \F_{31}$ & $2$ & $29$ & $7$ & $44$ & \ref{ex:651}\\
$711$ & $\Z_3$ & $\F_{79}$ & $2$ & $21$ & $22$ & $5$ & \ref{ex:711}\\
$741$ & $\Z_{13}$ & $\F_{19}$ & $2$ & $17$ & $23$ & $5$ & \ref{ex:741}\\
$831$ & $\{0\}$ & $\F_{277}$ & $1$ & $63$ & $10$ & $53$ & \ref{ex:831}\\
$861$ & $\Z_{41}$ & $\F_7$ & $1$ & $30$ & $28$ & $2$ & \ref{ex:861}\\
$891$ & \multicolumn{2}{l}{$G=\Z_{11} \times \cH \times \Z_3$} & $2$ & $19$ & $29$ & $2$ & \ref{ex:891}\\
$921$ & $\{0\}$ & $\F_{307}$ & $1$ & $54$ & $19$ & $35$ & \ref{ex:921}\\
$981$ & $\Z_3$ & $\F_{109}$ & $4$ & $16$ & $30$ & $8$ & \ref{ex:981}\\
\bottomrule
\end{tabular}
\end{table}

The following proposition collects the difference families of Table~\ref{tab:pr}. Appendix~\ref{app:blocks} lists
them and describes how they were verified by computer.

\begin{proposition}\label{prop:pr-families}
For each row of Table~\ref{tab:pr}, the example in the last column gives a $(G,6,1)$ difference family with $f$
full and $s$ short base blocks. It is $\alpha$-invariant, and $\Gamma=G \rtimes \langle \alpha \rangle$ is the full
automorphism group of the resulting Steiner system $S(2,6,|G|)$.
\end{proposition}

For the primes $q=67$, $97$, $127$, $157$, $277$, and $307$,
which are congruent to $7$ modulo $30$, the following proposition, whose proof is given in Appendix~\ref{app:proofs}, shows that no $(G,6,1)$ difference family
over $G=\F_q \rtimes \Z_3$ is invariant under any nonidentity automorphism of $G$.

\begin{proposition}\label{prop:fq}
Let $q \equiv 7 \pmod{30}$ be a prime and $G=\F_q \rtimes \Z_3$.
There is no $\alpha$-invariant $(G,6,1)$ difference family for a nonidentity $\alpha \in \Aut(G)$.
\end{proposition}

For $q=157$, $277$, and $307$, many
base blocks $B$ nevertheless satisfy $\mu(B) \in \dev \cF$, where $\mu(x,a)=(w x,a)$ is the automorphism of order $3$;
see Appendix~\ref{app:blocks}.

The difference families of orders $351$, $651$, $711$, $741$, and $891$ are invariant under an involution, and the difference family of order
$981$ under an automorphism of order $4$. For the groups of orders $231$ and $861$, the following proposition,
whose proof is given in Appendix~\ref{app:proofs}, shows that no difference family is invariant under any nonidentity automorphism of $G$.

\begin{proposition}\label{prop:861}
Let $p \equiv 11 \pmod{30}$ be a prime and $G=\Z_p \times(\F_7 \rtimes \Z_3)$ with $w=2$.
There is no $\alpha$-invariant $(G,6,1)$ difference family for a nonidentity $\alpha \in \Aut(G)$.
\end{proposition}

Nevertheless, many base blocks $B$ of the
difference family $\cF$ of order $861$ satisfy $\theta(B) \in \dev \cF$ for an automorphism $\theta$ of order $4$, and
similarly for order $621$ with an involution $\sigma$; see Appendix~\ref{app:blocks}.

We now turn to the $1$-rotational case. Table~\ref{tab:onerot} summarizes the $(G,Q,6,1)$ difference families, using the notation of
Table~\ref{tab:pr}. 
Here, $Q$ is a subgroup of order $5$ of $G$, which is specified in the respective example.

\begin{table}[tbp]
\centering\footnotesize\setlength{\tabcolsep}{4pt}
\caption{The $(G,Q,6,1)$ difference families with $|Q|=5$.}\label{tab:onerot}
\begin{tabular}{rlllrrrrl}
\toprule
$|G|$ & $A$ & $R$ & $Q$ & Order of $\alpha$ & $\#\,\Gamma$-orbits & $f$ & $s$ & Example\\
\midrule
$195$ & $\Z_5$ & $\F_{13}$ & $A$ & $1$ & $7$ & $6$ & $1$ & \ref{ex:195}\\
$285$ & $\Z_5$ & $\F_{19}$ & $A$ & $1$ & $12$ & $8$ & $4$ & \ref{ex:285}\\
$315$ & $\Z_{15}$ & $\F_7$ & $3A$ & $2$ & $9$ & $9$ & $4$ & \ref{ex:315}\\
$375$ & $\Z_5$ & $\F_{25}$ & $A$ & $2$ & $11$ & $11$ & $4$ & \ref{ex:375}\\
$405$ & \multicolumn{2}{l}{$G=\F_{81} \rtimes \Z_5$} & $\Z_5$ & $4$ & $7$ & $12$ & $4$ & \ref{ex:405}\\
$465$ & $\Z_5$ & $\F_{31}$ & $A$ & $2$ & $13$ & $14$ & $4$ & \ref{ex:465}\\
$525$ & $\Z_{25}$ & $\F_7$ & $5A$ & $4$ & $8$ & $17$ & $1$ & \ref{ex:525}\\
$555$ & $\Z_5$ & $\F_{37}$ & $A$ & $4$ & $9$ & $15$ & $10$ & \ref{ex:555}\\
$585$ & $\Z_{15}$ & $\F_{13}$ & $3A$ & $4$ & $10$ & $18$ & $4$ & \ref{ex:585}\\
$645$ & $\Z_5$ & $\F_{43}$ & $A$ & $2$ & $17$ & $20$ & $4$ & \ref{ex:645}\\
$675$ & \multicolumn{2}{l}{$G=\F_{25} \rtimes \cH$} & $\F_5$ & $2$ & $29$ & $8$ & $43$ & \ref{ex:675}\\
$735$ & $\Z_5$ & $\F_{49}$ & $A$ & $4$ & $11$ & $21$ & $10$ & \ref{ex:735}\\
$825$ & $\Z_{11}$ & $\F_{25}$ & $\F_5$ & $2$ & $17$ & $27$ & $1$ & \ref{ex:825}\\
$855$ & $\Z_{15}$ & $\F_{19}$ & $3A$ & $2$ & $17$ & $28$ & $1$ & \ref{ex:855}\\
$915$ & $\Z_5$ & $\F_{61}$ & $A$ & $4$ & $13$ & $27$ & $10$ & \ref{ex:915}\\
$945$ & $\Z_5 \times \Z_3^2$ & $\F_7$ & $\Z_5$ & $4$ & $15$ & $26$ & $16$ & \ref{ex:945}\\
$975$ & $\Z_{13}$ & $\F_{25}$ & $\F_5$ & $4$ & $14$ & $29$ & $10$ & \ref{ex:975}\\
\bottomrule
\end{tabular}
\end{table}

The following proposition collects the difference families of Table~\ref{tab:onerot}. 

\begin{proposition}\label{prop:1r-families}
For each row of Table~\ref{tab:onerot}, the example in the last column gives a $(G,Q,6,1)$ difference family
with $f$ full and $s$ short base blocks. It is $\alpha$-invariant, and $\Gamma=G \rtimes \langle \alpha \rangle$ is
the full automorphism group of the resulting $1$-rotational Steiner system $S(2,6,|G|+1)$.
\end{proposition}

Table~\ref{tab:onerot} contains $(G,Q,6,1)$ difference families for every prime power $q \equiv 1 \pmod 6$
with $13 \le q \le 61$, where $G=\Z_5 \times(\F_q \rtimes \Z_3)$ and $Q=\Z_5 \times \{(0,0)\}$.
For these groups, the following proposition, whose proof is given in Appendix~\ref{app:proofs}, gives lower bounds on the numbers of $\Gamma$-orbits
of invariant difference families.

\begin{proposition}\label{prop:normal}
Let $q \equiv 1 \pmod 6$ be a prime power, $G=\Z_5 \times(\F_q \rtimes \Z_3)$, and $Q=\Z_5 \times \{(0,0)\}$. Let
$\sigma(c,x,a)=(c,-x,a)$ and, for $q \equiv 1 \pmod{12}$, $\theta(c,x,a)=(-c,i x,a)$ with $i^2=-1$. Let $\cF$ be an
$\alpha$-invariant $(G,Q,6,1)$ difference family with $\alpha=\sigma$ or $\alpha=\theta$, and put
$\Gamma=G \rtimes \langle \alpha \rangle$. Then $q \ge 25$, and $\Gamma$ has at least $(q+8)/3$ orbits on $\dev \cF$ if
$\alpha=\sigma$, and at least $(q+17)/6$ if $\alpha=\theta$. Equality holds if and only if $\cF$ has $4$ or $10$
short base blocks, respectively.
\end{proposition}

For $q=25$, $31$, and $43$, the difference families in Table~\ref{tab:onerot} are $\sigma$-invariant with $(q+8)/3$ $\Gamma$-orbits.
For $q=37$, $49$, and $61$, they are $\theta$-invariant with $(q+17)/6$ $\Gamma$-orbits.
By Proposition~\ref{prop:normal}, these numbers of $\Gamma$-orbits are the smallest possible.

The remaining groups are $A \times(R \rtimes \Z_3)$ with larger $A$ or with $R=\F_{25}$ and
$Q \le R$, and two groups of a different kind, $\F_{81} \rtimes \Z_5$ and $\F_{25} \rtimes \cH$, in which $Q$ is not
normal. For $|G|=825$ and $855$, let $\mu(c,x,a)=(c,w x,a)$ and $\sigma(c,x,a)=(-c,x,a)$. There are four full
blocks $B_1,\dots,B_4$ such that $22$ of the $24$ blocks $\sigma^\varepsilon \mu^j(B_i)$, with $\varepsilon \in \{0,1\}$
and $j \in \Z_3$, are full base blocks. The two omitted blocks form a pair $\{B,\sigma(B)\}$. The remaining differences are covered by blocks fixed by $\sigma$ and, for $|G|=855$,
by two blocks obtained from the omitted pair by moving one point.

We now prove Theorem~\ref{thm:intro-ex}.

\begin{proof}[Proof of Theorem~\ref{thm:intro-ex}]
The lists of orders in (i) and (ii) follow from the divisibility conditions of Theorem~\ref{thm:intro-order}.
For (i), Table~\ref{tab:pr} gives the difference families for all listed orders except $111$, $171$, and $441$,
for which point-regular designs, and hence difference families, are known \cite[Table II.3.32]{AG}, \cite{AM,BHR2,Mil78}. For (ii),
Table~\ref{tab:onerot} gives the difference families except for $n=135$ and $225$, for which $1$-rotational
designs, and hence difference families, are known \cite{BHR1,BHR2}, and for $n=135$ also \cite[Table II.3.32]{AG}.
\end{proof}

\section{A recursive construction and infinite families}\label{sec:extensions}

\subsection{Composition of difference families}\label{sec:extension-method}

In this subsection, we give a recursive construction that combines two difference families by means of a
difference matrix. Let $K$ be a finite group. A $(K,k,1)$ \emph{difference matrix} is a $k \times |K|$ matrix
$(m_{i,y})$, with rows indexed by $1 \le i \le k$, columns indexed by $y \in K$, and entries in $K$, such that,
for any two distinct rows $i$ and $j$, the element $m_{i,y}^{-1} m_{j,y}$ takes each value in $K$ exactly once as $y$
runs through $K$. In our applications, $K$ is the additive group of a finite product of finite fields,
and the following construction gives the difference matrices.

\begin{proposition}[{\cite{Jun79}; see also \cite[Corollary~2.3]{Bur98}}]\label{prop:dm}
Let $R$ be a finite product of finite fields, each with at least $k$ elements, and let $K$ be the additive group
of $R$. Then there is a $(K,k,1)$ difference matrix.
\end{proposition}
\begin{proof}
There are $r_1,\dots,r_k \in R$ whose coordinates are distinct in each factor. Then $r_j-r_i$ is a unit of $R$ for
$i \ne j$, so the element $r_j y-r_i y$ takes each value in $R$ exactly once as $y$ runs through $R$. Hence the
matrix $(m_{i,y})$ with $m_{i,y}=r_i y$ is a $(K,k,1)$ difference matrix.
\end{proof}

The following lemma combines a difference family over $\bar G$ relative to a subgroup $\bar L$ with a
difference family over the preimage of $\bar L$ in $G$, and it keeps the short base blocks of the latter.

\begin{lemma}\label{lem:extension}
Let $\pi:G \to \bar G$ be a surjective homomorphism with kernel $K$, let $\bar L \le \bar G$, and put
$L=\pi^{-1}(\bar L)$. Suppose that there are a $(K,k,1)$ difference matrix, an $(L,N,k,1)$ difference family
with $f$ full and $s$ short base blocks, and a $(\bar G,\bar L,k,1)$ difference family with $f'$ base blocks,
all of them full. Then there is a $(G,N,k,1)$ difference family with $f+|K|f'$ full and $s$ short base blocks.
\end{lemma}
\begin{proof}
Let $(m_{i,y})$ be the difference matrix. For every base block $\{\bar b_1,\dots,\bar b_k\}$ of the
$(\bar G,\bar L,k,1)$ difference family, choose $b_i \in G$ with $\pi(b_i)=\bar b_i$, and take the $|K|$ blocks
$\{m_{1,y} b_1,\dots,m_{k,y} b_k\}$ for $y \in K$. For $i \ne j$, the difference
$b_i^{-1} m_{i,y}^{-1} m_{j,y} b_j$ takes each value in the coset $b_i^{-1} K b_j=\pi^{-1}(\bar b_i^{-1} \bar b_j)$ exactly
once as $y$ runs through $K$, since $K$ is normal. The differences $\bar b_i^{-1} \bar b_j$ of the base blocks of the $(\bar G,\bar L,k,1)$ difference family are the
elements of $\bar G \setminus \bar L$, each once. Hence the differences of the new blocks are the elements of
$G \setminus L$, each once. In particular, the new blocks are full and lie in distinct $G$-orbits. The base
blocks of the $(L,N,k,1)$ difference family keep their stabilizers: if $g \in G$ and $g B=B$ for
such a block $B$, then $g=(g x) x^{-1} \in L$ for $x \in B$. Their partial differences are the elements of
$L \setminus N$, each once. Since $G \setminus N$ is the disjoint union of $G \setminus L$ and $L \setminus N$, the new
blocks together with the base blocks of the $(L,N,k,1)$ difference family form a $(G,N,k,1)$ difference family with
$f+|K|f'$ full and $s$ short base blocks.
\end{proof}

\begin{remark}
Lemma~\ref{lem:extension} is a relative version of the composition theorems of Jungnickel \cite{Jun78} and
Jimbo \cite[Theorem~5.2]{Jim93}; see also
\cite[Theorem~3.2]{BurPR}. Jungnickel's theorem uses the direct product of $\bar G$ and $K$, and Jimbo's theorem
allows any group $G$ with a normal subgroup $K$ and $G/K \cong \bar G$, abelian or not, for difference families
without short base blocks.
\end{remark}

From now on, $A$ is trivial or $A=\Z_5$. We apply Lemma~\ref{lem:extension} to the groups $A \times(R \rtimes \Z_3)$ of Section~\ref{sec:con}, where $R$ is a
finite product of finite fields of odd orders congruent to $1$ modulo $3$. The element $w \in R$ of order $3$ is chosen
so that each of its coordinates has order $3$, and
$(c,x,a)(d,y,b)=(c+d,x+w^a y,a+b)$. As in Section~\ref{sec:con}, we identify $\Z_3$ with $\{(0,0,a):a \in \Z_3\}$ and $A$
with $\{(c,0,0):c \in A\}$, so that $A \times \Z_3=\{(c,0,a)\}$. For these groups, the construction of
Lemma~\ref{lem:extension} also lifts short base blocks.

\begin{lemma}\label{lem:recursive}
Let $R$ and $R'$ be as above, with elements $w \in R$ and $w' \in R'$ of order $3$, and use the element
$(w,w')$ for $R \times R'$. Let $G=A \times((R \times R') \rtimes \Z_3)$,
let $\pi:G \to \bar G=A \times(R' \rtimes \Z_3)$ be the map $(c,(x,y),a) \mapsto(c,y,a)$, let $\bar L \le \bar G$, put
$L=\pi^{-1}(\bar L)$, and let $N \le L$. Suppose that there are an $(L,N,6,1)$ difference family with $f$ full and $s$
short base blocks and a $(\bar G,\bar L,6,1)$ difference family with $f'$ full and $s'$ short base blocks. Then there
is a $(G,N,6,1)$ difference family with $f+|R|f'$ full and $s+|R|s'$ short base blocks.
\end{lemma}
\begin{proof}
The map $\pi$ is a surjective homomorphism. Its kernel $K=\{(0,(x,0),0):x \in R\}$ is isomorphic to the additive
group of $R$. Every field factor of $R$ has odd order congruent to $1$ modulo $3$, hence at least seven elements, so
Proposition~\ref{prop:dm} gives a $(K,6,1)$ difference matrix. By the proof of Lemma~\ref{lem:extension}, each full
base block $\bar B$ over $\bar G$ gives $|R|$ full blocks over $G$ whose partial differences are the elements of
$\pi^{-1}(\partial \bar B)$, each once.

Let $\bar B$ be a short base block over $\bar G$. By Theorem~\ref{thm:intro-short}, it has a translate
$\langle \bar s \rangle \cup \langle \bar s \rangle \bar g$ with $\bar s$ of order $3$.
Since $3 \nmid |A|$ and $3 \nmid |R'|$, the elements of order $3$ of $\bar G$ have the form
$(0,\bar x,\pm 1)$, so we may assume that $\bar s=(0,\bar x,1)$. Choose $s=(0,x,1)$ and $g=(c,y,a)$ in $G$ with
$\pi(s)=\bar s$ and $\pi(g)=\bar g$. For $u \in R$, put
\[
s_u=(0,x+(u,0),1),\qquad g_u=(c,y-(w u,0),a),\qquad B_u=\langle s_u \rangle \cup \langle s_u \rangle g_u.
\]
Then $\pi(B_u)=\langle \bar s \rangle \cup \langle \bar s \rangle \bar g$ has six elements, so $|B_u|=6$. The
stabilizer of $B_u$ contains $\langle s_u \rangle$, and its order divides $\gcd(6,15)=3$ by
Lemma~\ref{lem:stabilizer}, since $|G|$ is odd. Hence it is $\langle s_u \rangle$.

The ten partial differences of $B_u$ consist of five elements, $s_u$, $g_u^{-1} s_u g_u$, $g_u$, $s_u g_u$, and
$s_u^2 g_u$, together with their inverses, since $s_u^2=s_u^{-1}$, $g_u^{-1} s_u^2 g_u=(g_u^{-1} s_u g_u)^{-1}$, and the inverses of
the three elements of $\langle s_u \rangle g_u$ form $g_u^{-1} \langle s_u \rangle$. Their images under
$\pi$ are the ten partial differences of $\bar B$, which are distinct. The preimage under $\pi$ of each element of $\bar G$ is a coset of $K$ and has
$|R|$ elements. It therefore suffices to show that each of the five elements takes distinct values
for distinct $u \in R$, since then so does its inverse. Their
first and third coordinates do not depend on $u$. Their second coordinates have the form $z+(\gamma u,0)$, where
$z \in R \times R'$ does not depend on $u$ and $\gamma \in R$ is, respectively,
\[
1,\quad w^{-a}(1+w-w^2)=-2w^{2-a},\quad -w,\quad 1-w^2,\quad 1+w-w^3=w.
\]
These coefficients are units of $R$, since every coordinate of $w$ has order $3$ and every field factor of $R$ has
odd order. Hence the partial
differences of the blocks $B_u$, $u \in R$, are the elements of $\pi^{-1}(\partial \bar B)$, each once.
As in the proof of Lemma~\ref{lem:extension}, the new blocks and the base blocks of the difference family over $L$
form the required difference family.
\end{proof}

For $\bar L=A \times \Z_3$, the group $L=\{(c,(x,0),a)\}$ is isomorphic to $A \times(R \rtimes \Z_3)$.
If $R=\F_q$ and $R'=\F_{q'}$ have the same characteristic, the next proposition identifies the group $G$ of
Lemma~\ref{lem:recursive} with $A \times(\F_{qq'} \rtimes \Z_3)$. Lemma~\ref{lem:recursive} then gives a
difference family over a group of the same form as the two given ones.

\begin{proposition}\label{prop:iso}
Let $q$ and $q'$ be powers of the same prime with $q,q' \equiv 1 \pmod 3$. Then, for suitable elements of order $3$,
$A \times((\F_q \times \F_{q'}) \rtimes \Z_3) \cong A \times(\F_{qq'} \rtimes \Z_3)$.
\end{proposition}
\begin{proof}
Let $p$ be the prime, and let $E$ be the field of order $p$ if $p \equiv 1 \pmod 3$, and of order $p^2$ if
$p \equiv 2 \pmod 3$. Then $\F_q$, $\F_{q'}$, and $\F_{qq'}$ contain $E$, and $E$ contains an element $w$ of order $3$.
We use this element $w$ in all three fields. Replacing $w$ by $w^2$ gives an
isomorphic group via $(c,x,a) \mapsto(c,x,-a)$. The additive groups of $\F_q \times \F_{q'}$ and $\F_{qq'}$ are vector
spaces over $E$ of the same dimension. Every $E$-linear isomorphism between them commutes with multiplication by
$w$, and so it induces the required isomorphism.
\end{proof}

For $A=\Z_5$ and $q=343$, Lemma~\ref{lem:recursive} with $\bar L=A \times \Z_3$ does not apply, since by
Theorem~\ref{thm:full-families} there is no $(\Z_5 \times(\F_7 \rtimes \Z_3),\Z_5 \times \Z_3,6,1)$ difference family
with only full base blocks. Instead, we use the $(\Z_5 \times(\F_{49} \rtimes \Z_3),\Z_5 \times(\F_7 \rtimes \Z_3),6,1)$
difference family with $18$ full and $9$ short base blocks in Example~\ref{ex:5146}. By
Proposition~\ref{prop:iso}, $\Z_5 \times(\F_{343} \rtimes \Z_3) \cong \Z_5 \times((\F_7 \times \F_{49}) \rtimes \Z_3)$. We
apply Lemma~\ref{lem:recursive} with $R=\F_7$, $R'=\F_{49}$, $\bar L=\Z_5 \times(\F_7 \rtimes \Z_3)$, and
$N=Q=\Z_5 \times \{(0,0)\}$. Then $L=\Z_5 \times((\F_7 \times \F_7) \rtimes \Z_3)$, which is isomorphic to
$\Z_5 \times(\F_{49} \rtimes \Z_3)$ by Proposition~\ref{prop:iso}, and Example~\ref{ex:735} gives an $(L,Q,6,1)$ difference
family with $21$ full and $10$ short base blocks. The result is a $(\Z_5 \times(\F_{343} \rtimes \Z_3),Q,6,1)$
difference family with $21+7 \cdot 18=147$ full and $10+7 \cdot 9=73$ short base blocks.

\subsection{\texorpdfstring{Difference families over $\F_q \rtimes \Z_\ell$ from cyclotomic classes}{Difference families over F\_q : Z\_l from cyclotomic classes}}\label{sec:cyclotomic}

The recursive construction of Subsection~\ref{sec:extension-method} uses difference families with only full base
blocks over $A \times(\F_q \rtimes \Z_3)$ relative to $A \times \Z_3$. In this
subsection, we construct such difference families from cyclotomic classes, for any block size.

Let $q$ be a prime power, and let $g$ be a primitive element of $\F_q$. For a divisor $e$ of $q-1$, the \emph{cyclotomic classes} of index $e$
are $C_a^{(e)}=g^a \langle g^e \rangle$, $a \in \Z_e$, and we write $[x]_e=a$ if $x \in C_a^{(e)}$. The following
lemma counts elements with prescribed classes. It is a consequence of Weil's theorem on multiplicative character
sums \cite[Theorem~5.41]{LN}.

\begin{lemma}\label{lem:weil}
Let $e>1$ divide $q-1$, let $f_1,\dots,f_m \in \F_q[X]$ be nonconstant, square-free, and pairwise coprime polynomials
of degrees $d_1,\dots,d_m$, and let $\cA \subseteq \Z_e^m$ be nonempty. Let $\zeta$ be a primitive $e$th root
of unity in $\mathbb C$, and put
\[
L=\frac{1}{|\cA|} \sum_{\mathbf h \in \Z_e^m \setminus \{\mathbf 0\}}
\left|\sum_{\mathbf a \in \cA} \zeta^{\mathbf h \cdot \mathbf a}\right|\left(\sum_{i:h_i \ne 0} d_i-1\right),
\]
where $\mathbf h=(h_1,\dots,h_m)$, and $\mathbf h \cdot \mathbf a=h_1a_1+\dots+h_ma_m \in \Z_e$ for
$\mathbf a=(a_1,\dots,a_m)$. Then the number of $x \in \F_q$ with $f_i(x) \ne 0$ for all $i$ and $([f_1(x)]_e,\dots,[f_m(x)]_e) \in \cA$ is at
least
\[
\frac{|\cA|}{e^m}\bigl(q-L \sqrt q\bigr)-\sum_{i=1}^m d_i.
\]
\end{lemma}
\begin{proof}
Let $\chi$ be the multiplicative character of $\F_q$ with $\chi(g)=\zeta$. We put $\chi^0(0)=1$ and $\chi^t(0)=0$
for $t \not\equiv 0 \pmod e$. For $y \in \F_q^*$, the sum $e^{-1} \sum_{t \in \Z_e} \zeta^{-ta} \chi^t(y)$ is $1$ if
$[y]_e=a$ and $0$ otherwise, and for $y=0$ it is $1/e$. Hence
\[
I(x)=\frac{1}{e^m} \sum_{\mathbf a \in \cA} \sum_{\mathbf h \in \Z_e^m} \zeta^{-\mathbf h \cdot \mathbf a} \prod_{i=1}^m \chi^{h_i}(f_i(x))
\]
is the indicator of the required property if $x$ is not a root of any $f_i$, and lies in $[0,1]$ otherwise. There
are at most $\sum_{i=1}^m d_i$ roots, so the required number is at least $\sum_{x \in \F_q} I(x)-\sum_{i=1}^m d_i$. The term $\mathbf h=\mathbf 0$
contributes $q|\cA|/e^m$. For $\mathbf h \ne \mathbf 0$, we take $h_i \in \{0,\dots,e-1\}$ and put $F_{\mathbf h}=\prod_{i=1}^mf_i^{h_i}$. Then
$\prod_{i=1}^m \chi^{h_i}(f_i(x))=\chi(F_{\mathbf h}(x))$ for all $x$. The polynomial $F_{\mathbf h}$ has $\sum_{i:h_i \ne 0} d_i$ distinct roots,
of multiplicities $h_i$ not divisible by $e$, so it is not a constant multiple of an $e$th power. By Weil's theorem,
\[
\left|\sum_{x \in \F_q} \chi(F_{\mathbf h}(x))\right| \le \left(\sum_{i:h_i \ne 0} d_i-1\right) \sqrt q.
\]
Since $\left|\sum_{\mathbf a \in \cA} \zeta^{-\mathbf h \cdot \mathbf a}\right|=\left|\sum_{\mathbf a \in \cA} \zeta^{\mathbf h \cdot \mathbf a}\right|$, summing over
$\mathbf h \ne \mathbf 0$ gives
\[
\left|\sum_{x \in \F_q} I(x)-\frac{q|\cA|}{e^m}\right|
\le \frac{\sqrt q}{e^m} \sum_{\mathbf h \in \Z_e^m \setminus \{\mathbf 0\}}\left|\sum_{\mathbf a \in \cA} \zeta^{\mathbf h \cdot \mathbf a}\right|
\left(\sum_{i:h_i \ne 0} d_i-1\right)=\frac{|\cA|L \sqrt q}{e^m}.
\]
Hence the required number is at least $\frac{|\cA|}{e^m}(q-L \sqrt q)-\sum_{i=1}^m d_i$.
\end{proof}

\begin{remark}
Lemma~\ref{lem:weil} extends theorems of Buratti and Pasotti \cite[Theorem~2.2]{BP} and of Lu
\cite[Theorem~3]{Lu17} from linear polynomials to polynomials of any degree, and to any set of prescribed tuples
of classes. For linear polynomials and $|\cA|=1$, \cite[Theorem~2.2]{BP} gives the slightly better bound
$(q-L\sqrt q)/e^m-m/e$.
\end{remark}

Let $\ell$ be a positive integer, let $w \in \F_q^*$ satisfy $w^\ell=1$, and let $G=\F_q \rtimes \Z_\ell$, where a
generator of $\Z_\ell$ acts by multiplication by $w$. We write the elements of $G$ as $(x,z)$ with $x \in \F_q$ and
$z \in \Z_\ell$. Then
\[
(x,z)(y,z')=(x+w^z y,z+z'),\qquad (x,z)^{-1}=(-w^{-z} x,-z),\qquad (x,z)^{-1}(y,z')=(w^{-z}(y-x),z'-z).
\]
We call $x$ and $z$ the \emph{first} and \emph{second coordinates} of $(x,z)$. For $m \in \F_q^*$, the map $(x,z) \mapsto(m x,z)$ is an
automorphism of $G$. We write $m B$ for the image of a subset $B$ of $G$, so that $\Delta(m B)=m \Delta B$, where $m$
multiplies the first coordinates.

Let $e$ and $h$ be positive integers with $e h \mid q-1$. Let $B$ be a subset of $G$ whose elements have distinct
first coordinates, and suppose that $m \Delta B=\Delta B$ for every $m \in \F_q$ with $m^h=1$. We then say that $B$
\emph{can be used with the pair $(e,h)$}, and we call the $(q-1)/(e h)$ blocks $g^{e j} B$ with
$0 \le j<(q-1)/(e h)$ the \emph{blocks obtained from $B$ with the pair $(e,h)$}. For $h=1$, the
condition on $m$ is trivial, so every such $B$ can be used with the pair $(e,1)$ for every divisor $e$ of $q-1$.

The following lemma reduces the construction to a condition on the classes of the differences of a few blocks.
It is essentially Wilson's method of evenly distributed differences \cite{Wil72},
adapted to the group $G$. Different blocks may be used with different pairs $(e,h)$.

\begin{lemma}\label{lem:criterion}
Let $k \ge 2$, and let $B_1,\dots,B_n$ be $k$-subsets of $G$ whose elements have distinct first coordinates.
Suppose that $B_i$ can be used with the pair $(e_i,h_i)$, and that
\begin{equation}\label{eq:scalar-count}
\sum_{i=1}^n \frac{N_i(y,d)}{h_i}=1
\qquad\text{for all } y \in \F_q^* \text{ and } d \in \{0,1,\dots,\lfloor \ell/2 \rfloor\},
\end{equation}
where $N_i(y,d)$ is the number of elements of $\Delta B_i$ in $y C_0^{(e_i)} \times \{d\}$, counted with
multiplicity. Then the blocks obtained from $B_1,\dots,B_n$ with these pairs are the base
blocks of a $(G,\{0\} \times \Z_\ell,k,1)$ difference family with only full base blocks.
\end{lemma}
\begin{proof}
Let $y \ne 0$. An element $\delta=(x,d')$ of $\Delta B_i$ satisfies $m \delta=(y,d)$ for some $m \in C_0^{(e_i)}$
if and only if $d'=d$ and $x \in y C_0^{(e_i)}$, and then $m=y/x$. Every $m \in C_0^{(e_i)}$ can be written uniquely as
$m=g^{e_i j} \tau$ with $0 \le j<(q-1)/(e_i h_i)$ and $\tau^{h_i}=1$, and multiplication by $\tau$ permutes $\Delta B_i$. Hence $(y,d)$
occurs $N_i(y,d)/h_i$ times among the differences of the blocks obtained from $B_i$.
Since $\Delta B_i$ is closed under inversion and $(x,d)^{-1}=(-w^{-d} x,-d)$, we have
$N_i(y,d)=N_i(-w^{-d} y,-d)$, so condition~\eqref{eq:scalar-count} holds for all $y \in \F_q^*$ and $d \in \Z_\ell$.
By condition~\eqref{eq:scalar-count}, every element $(y,d)$ with $y \ne 0$ is a difference of exactly one of the obtained blocks, exactly once. These elements
form $G \setminus(\{0\} \times \Z_\ell)$. No element $(0,d)$ of $\{0\} \times \Z_\ell$ is a difference, since the first coordinates of each
of them are distinct. In particular, each of them has $k(k-1)$ distinct differences, so its stabilizer is trivial and it is
full. Two of them in the same $G$-orbit would have the same differences, so they lie in distinct $G$-orbits.
\end{proof}

\begin{remark}
Suppose that $e_i=e$ and $h_i=1$ for all $i$. Then condition~\eqref{eq:scalar-count}, which then holds for all $d \in \Z_\ell$, says that, for each
$d \in \Z_\ell$, exactly $e$ differences of $B_1,\dots,B_n$ have second coordinate $d$, one in each class $y C_0^{(e)}$.
Thus the lists of second coordinates of $B_1,\dots,B_n$ form a $(\Z_\ell,k,e)$ strong difference family in the
sense of Buratti \cite{Bur99}. For $w=1$, Lemma~\ref{lem:criterion} is then a special case of his fundamental
construction \cite[Theorems~3.1 and~3.2]{Bur99}, and for $w \ne 1$, it extends this construction to the semidirect
product $G$.
\end{remark}

\subsection{\texorpdfstring{Existence of difference families with only full base blocks}{Existence of difference families with only full base blocks}}\label{sec:fullexist}

In this subsection, we prove Theorem~\ref{thm:full-families}. We apply Lemma~\ref{lem:criterion} to
blocks of the types $B_r$ and $D_v$ defined below, and we prescribe the cyclotomic classes of a few elements
determined by $r$ and $v$ so that condition~\eqref{eq:scalar-count} holds. Lemma~\ref{lem:weil} shows that suitable elements $r$ and $v$ exist when $q$ is large.

Let $A$ be trivial or $A=\Z_5$, let $q \equiv 1 \pmod 3$, let $w \in \F_q$ have order $3$, and put $\ell=3|A|$. We identify
$A \times(\F_q \rtimes \Z_3)$ with $\F_q \rtimes \Z_\ell$ by $(c,x,a) \mapsto(x,z)$. If $A$ is trivial, then $z=a$. If
$A=\Z_5$, then $z$ is given by the Chinese remainder theorem with $z \equiv c \pmod 5$ and $z \equiv a \pmod 3$.
This is an isomorphism since $w^z=w^a$, and it maps $A \times \Z_3=\{(c,0,a):c \in A,\ a \in \Z_3\}$ onto $\{0\} \times \Z_\ell$.

The two types of blocks are as follows. For $r \in \F_q^*$ with $r \ne \pm 1$ and $r^2 \ne-1$, and for $z_0,z_1,z_2 \in \Z_\ell$, put
\[
B_r(z_0,z_1,z_2)=\{(\pm r^i,z_i):0 \le i \le 2\}.
\]
For $v \in \F_q \setminus \{0,1,w,w^2\}$ and $z_0,z_1,z_2,z'_0,z'_1,z'_2 \in \Z_\ell$, put
\[
D_v(z_0,z_1,z_2;z'_0,z'_1,z'_2)=\left\{\left(\frac{w^i}{w-1},z_i\right),\left(\frac{v w^i}{w-1},z'_i\right):0 \le i \le 2\right\}.
\]
If $q$ is odd, then both blocks have six distinct first coordinates, and $[w]_6$ is even, since $w$ is
$g^{(q-1)/3}$ or $g^{2(q-1)/3}$. Replacing $g$ by $g^{-1}$ if necessary, we then assume that $[w]_6 \in \{0,2\}$. Moreover, $[w]_6=0$, that is,
$w \in C_0^{(6)}$, if and only if $q \equiv 1 \pmod{18}$, since the cyclic group $C_0^{(6)}$ of order $(q-1)/6$ contains
an element of order $3$ if and only if $3$ divides $(q-1)/6$. Below, the indices $i$ of $z_i$ and $z'_i$ are
taken modulo $3$.

The following lemma lists the differences of the two blocks and their classes, where the cyclotomic classes of $r$,
$v$, and a few elements determined by them are prescribed in advance.

\begin{lemma}\label{lem:classes}
Let $q$ be odd and $s \in \Z$, and let $g$ be the primitive element of $\F_q$ that defines the cyclotomic
classes.
\begin{enumerate}[label=(\roman*)]
\item Let $q \equiv 1 \pmod{12}$, let $c,u \in \Z_6$, and let $r \in \F_q$ satisfy
\begin{equation}\label{eq:sign-tuple}
([r]_6,[r-1]_6,[r+1]_6,[r^2+1]_6)=(c,u,u+3,2u).
\end{equation}
Then $r \notin \{0,\pm 1\}$ and $r^2 \ne-1$, and the $30$
differences of $g^s B_r(z_0,z_1,z_2)$ and the indices of the cyclotomic classes of index $6$ of their first coordinates are
the following, where $i,k \in \{0,1,2\}$.
\begin{itemize}
\item $(\pm 2 g^s w^{-z_i} r^i,0)$, with index $[2]_6+s+ic-[w]_6 z_i$.
\item $\bigl(\pm g^s w^{-z_i} r^{\min(i,k)}(r^{|i-k|} \pm 1),z_k-z_i\bigr)$ for $i \ne k$, with independent signs. Two of
these four differences have index $a_{ik}$, and two have index $a_{ik}+3$, where
$a_{ik}=s+\min(i,k)c+|i-k|u-[w]_6 z_i$.
\end{itemize}
\item Let $e \mid q-1$, let $\beta,u_0,u_1,u_2 \in \Z_e$, and let $v \in \F_q$ satisfy
\begin{equation}\label{eq:aux-vforms}
\left([v]_e,\left[\frac{v-1}{w-1}\right]_e,\left[\frac{w v-1}{w-1}\right]_e,
\left[\frac{w^2 v-1}{w-1}\right]_e\right)=(\beta,u_0,u_1,u_2).
\end{equation}
Then $v \notin \{0,1,w,w^2\}$, and the $30$
differences of $g^s D_v(z_0,z_1,z_2;z'_0,z'_1,z'_2)$ are the following $15$ differences and their inverses,
where $i \in \{0,1,2\}$; we also give the indices of the cyclotomic classes of index $e$ of their first
coordinates.
\begin{itemize}
\item $(g^s w^{i-z_i},z_{i+1}-z_i)$, with index $s+(i-z_i)[w]_e$.
\item $(g^s v w^{i-z'_i},z'_{i+1}-z'_i)$, with index $s+\beta+(i-z'_i)[w]_e$.
\item $\bigl(g^s w^{i-z_i} \tfrac{w^n v-1}{w-1},z'_{i+n}-z_i\bigr)$ for $n=0,1,2$, with index $s+(i-z_i)[w]_e+u_n$.
\end{itemize}
The inverse of a difference $(y,d)$ is $(-w^{-d} y,-d)$, and its index is that of $y$ plus $[-1]_e-d[w]_e$.
\end{enumerate}
\end{lemma}
\begin{proof}
By $(x,z)^{-1}(y,z')=(w^{-z}(y-x),z'-z)$, the difference from $(x,z)$ to $(y,z')$ has first coordinate
$w^{-z}(y-x)$, and multiplication by $g^s$ adds $s$ to all indices.
\begin{enumerate}[label=(\roman*)]
\item Condition~\eqref{eq:sign-tuple} refers to the classes of $r$, $r-1$, $r+1$, and $r^2+1$, so
these elements are nonzero, that is, $r \notin \{0,\pm 1\}$ and $r^2 \ne-1$. Moreover,
$r^2-1=(r-1)(r+1)$ has index $u+(u+3)=2u+3$. Since $q \equiv 1 \pmod{12}$, we have
$-1 \in C_0^{(6)}$, so signs do not change the indices. The two points with the same $i$ give $(\pm 2 w^{-z_i} r^i,0)$. Two points with $i \ne k$ give first
coordinates $w^{-z_i}(\pm r^k \pm r^i)=\pm w^{-z_i} r^{\min(i,k)}(r^{|i-k|} \pm 1)$.
\item Similarly, condition~\eqref{eq:aux-vforms} gives $v \ne 0$ and $w^n v \ne 1$ for $n=0,1,2$, that is,
$v \notin \{0,1,w,w^2\}$. Put $x_i=w^i/(w-1)$. Then $x_{i+1}-x_i=w^i$. This gives the differences from $(x_i,z_i)$ to
$(x_{i+1},z_{i+1})$ and from $(v x_i,z'_i)$ to $(v x_{i+1},z'_{i+1})$, where $[v]_e=\beta$. From
$(x_i,z_i)$ to $(v x_{i+n},z'_{i+n})$, the first coordinate is $w^{i-z_i}(w^n v-1)/(w-1)$, with
$[(w^n v-1)/(w-1)]_e=u_n$ by condition~\eqref{eq:aux-vforms}. These $15$ ordered pairs contain each of the $15$ pairs
of points once, and the last assertion follows from $(y,d)^{-1}=(-w^{-d} y,-d)$.
\end{enumerate}
\end{proof}

The following four lemmas treat the cases $q \equiv 1$ and $q \equiv 31 \pmod{60}$ for trivial $A$, and
$q \equiv 7$ and $q \equiv 1 \pmod{12}$ for $A=\Z_5$. Recall that every block can be used with a pair $(e,1)$. So each
proof first checks that the blocks with $h>1$ can be used with their pairs, and then shows that
condition~\eqref{eq:scalar-count} holds.

\begin{lemma}\label{lem:q1mod60}
Let $A$ be trivial and $q \equiv 1 \pmod{60}$. Let $s \in \{0,1\}$ be such that
$[2]_6+s$ is odd. Suppose that $r$ satisfies condition~\eqref{eq:sign-tuple} with $c=4$ and $u=2$, and that $v$ satisfies condition~\eqref{eq:aux-vforms} with
$e=10$ and with a permutation of $(2,4,6,8)$ as $(\beta,u_0,u_1,u_2)$. Then the blocks obtained from
\[
g^s B_r(0,1,2)\ \text{with the pair }(6,2),\qquad D_v(0,0,0;0,0,0)\ \text{with the pair }(10,6)
\]
are the base blocks of an $(\F_q \rtimes \Z_3,\Z_3,6,1)$ difference family with only full base blocks.
\end{lemma}
\begin{proof}
Since
$q \equiv 1 \pmod{60}$, the elements $-1$ and $w$ lie in $C_0^{(10)}$, and $-1 \in C_0^{(6)}$. Put $B=g^s B_r(0,1,2)$
and $D=D_v(0,0,0;0,0,0)$. Multiplication of the first coordinates by $-1$ maps $B$ to itself, and
multiplication by $w$ maps $D$ to itself. Since all second coordinates of $D$ are $0$, the multiset $\Delta D$ is
also invariant under multiplication by $-1$. So $B$ can be used with the pair $(6,2)$,
and $D$ with the pair $(10,6)$, since the elements $m$ with $m^6=1$ are $\pm 1$, $\pm w$, and $\pm w^2$.
By Lemma~\ref{lem:criterion}, it remains to verify condition~\eqref{eq:scalar-count} for
$0 \le d \le \lfloor \ell/2 \rfloor=1$.

Let $d=0$. All $30$ differences of $D$ have second coordinate $0$. Since $[w]_{10}=[-1]_{10}=0$,
Lemma~\ref{lem:classes}~(ii) shows that their classes of index $10$ are $0,\beta,u_0,u_1,u_2$, six differences each.
These are the five even indices, so the term of $D$ in condition~\eqref{eq:scalar-count} is $1$ if $[y]_{10}$ is even and $0$
otherwise. By Lemma~\ref{lem:classes}~(i) with $z_i=i$, the differences of $B$ with second coordinate $0$ lie in the
classes of index $6$ with indices $[2]_6+s+i(4-[w]_6)$, two in each. Since $4-[w]_6 \in \{2,4\}$, these
are the three odd indices, so the term of $B$ is $1$ if $[y]_6$ is odd and $0$ otherwise. Since $[y]_{10}$ and
$[y]_6$ have the same parity, the sum is $1$.

Let $d=1$. Only $B$ has differences with second coordinate $1$, namely those from $(\pm r^i,i)$ to
$(\pm r^k,k)$ with $k-i \equiv 1 \pmod 3$, that is, $(i,k)=(0,1)$, $(1,2)$, and $(2,0)$. By Lemma~\ref{lem:classes}~(i),
for each such pair, two of the four differences have index $a_{ik}$ and two have index $a_{ik}+3$, where
$a_{ik}=s+4\min(i,k)+2|i-k|-[w]_6 i$. The indices $a_{01}$, $a_{12}$, and $a_{20}$
are congruent modulo $3$ to $s-1$, $s-[w]_6$, and $s+1+[w]_6$, which are pairwise incongruent, since
$[w]_6 \in \{0,2\}$. So each class of index $6$ contains exactly two differences with second
coordinate $1$, and since $h=2$, the term of $B$ is $1$ for every $y$, which is condition~\eqref{eq:scalar-count} for $d=1$.
\end{proof}

For trivial $A$ and $q \equiv 31 \pmod{60}$, we have $-1 \notin C_0^{(10)}$, and we use three blocks of type $D_v$ with the pair $(10,3)$.

\begin{lemma}\label{lem:pr31}
Let $A$ be trivial and $q \equiv 31 \pmod{60}$. Let $v$ satisfy condition~\eqref{eq:aux-vforms} with $e=10$, put
$U=\{u_0,u_1,u_2\}$, and let $s,s' \in \Z_{10}$ satisfy
\begin{equation}\label{eq:pr31-partition}
\{0,\beta,s,s+\beta,s'+u_0\}=\Z_5,\qquad
U \cup(s+U) \cup \bigl(s'+\{5,5+\beta,u_2,u_1+5\}\bigr)=\Z_{10},
\end{equation}
where the first set is taken modulo $5$. Put
\[
E=D_v(0,0,0;1,1,1),\qquad F=D_v(0,2,1;0,2,1).
\]
Then the blocks obtained from $E$,
$g^s E$, and $g^{s'} F$, each with the pair $(10,3)$, are the base blocks of an $(\F_q \rtimes \Z_3,\Z_3,6,1)$
difference family with only full base blocks.
\end{lemma}
\begin{proof}
Since $q \equiv 31 \pmod{60}$, the integer $(q-1)/3$ is divisible by $10$ and $(q-1)/2 \equiv 5 \pmod{10}$. So
$[w]_{10}=0$ and $[-1]_{10}=5$. Multiplication of the first coordinates by $w$ maps $E$ to itself and $F$ to $D_v(1,0,2;1,0,2)=$ $(0,2)F$,
a translate of $F$. So $\Delta E$ and $\Delta F$ are invariant under multiplication by $w$, and the three blocks can
be used with the pair $(10,3)$, since the elements $m$ with $m^3=1$ are $1$, $w$, and $w^2$.

By Lemma~\ref{lem:criterion}, it remains to verify condition~\eqref{eq:scalar-count} for
$0 \le d \le \lfloor \ell/2 \rfloor=1$. By Lemma~\ref{lem:classes}~(ii), for $d \in \{0,1\}$, each of the following
classes of index $10$ contains exactly three differences with second coordinate $d$, one for each $i$, and
there are no other such differences. $E$ has the classes $0,5,\beta,\beta+5$ for $d=0$ and the
classes $u_0,u_1,u_2$ for $d=1$. $F$ has the classes $u_0,u_0+5$ for $d=0$ and the classes
$5,\beta+5,u_2,u_1+5$ for $d=1$. For $g^s E$ and $g^{s'} F$, the classes are shifted by $s$ and $s'$.

Since $h=3$, condition~\eqref{eq:scalar-count} holds for $d$ if and only if the classes of the three blocks for $d$
partition $\Z_{10}$. For $d=0$, the classes form a union of cosets of $\{0,5\}$, and this requirement is the first
part of condition~\eqref{eq:pr31-partition}. For $d=1$, it is the second part. Hence condition~\eqref{eq:scalar-count} follows from
condition~\eqref{eq:pr31-partition}.
\end{proof}

The following table gives, for $\beta=1$, pairs $(s,s')$ satisfying condition~\eqref{eq:pr31-partition}.
Multiplying $\beta$, $u_0$, $u_1$, $u_2$, $s$, and $s'$ by an element of $\Z_{10}^\times$ preserves
condition~\eqref{eq:pr31-partition}. This gives pairs $(s,s')$ for $32$ tuples $(\beta,u_0,u_1,u_2)$, one for each $\beta \in \Z_{10}^\times$ and each row of the table.
\begin{center}\footnotesize\setlength{\tabcolsep}{4pt}
\begin{tabular}{cc@{\qquad}cc}
\toprule
$(u_0,u_1,u_2)$ & $(s,s')$ & $(u_0,u_1,u_2)$ & $(s,s')$\\
\midrule
$(3,2,4)$ & $(3,4)$ & $(8,4,2)$ & $(3,4)$\\
$(3,2,9)$ & $(2,1)$ & $(8,4,7)$ & $(2,6)$\\
$(3,7,4)$ & $(2,6)$ & $(8,9,2)$ & $(2,1)$\\
$(3,7,9)$ & $(3,9)$ & $(8,9,7)$ & $(3,9)$\\
\bottomrule
\end{tabular}
\end{center}

Now let $A=\Z_5$, so that $\ell=15$.

\begin{lemma}\label{lem:1r7}
Let $A=\Z_5$ and $q \equiv 7 \pmod{12}$. Then the blocks obtained from the following blocks, each with the pair
$(6,1)$, are the base blocks of a $(\Z_5 \times(\F_q \rtimes \Z_3),\Z_5 \times \Z_3,6,1)$ difference family with only
full base blocks.
\begin{enumerate}[label=(\roman*)]
\item If $q \equiv 19 \pmod{36}$, in which case $[w]_6=0$:
\[
D_v(0,14,11;1,1,9),\qquad g D_v(0,12,14;8,8,3),\qquad g^2 D_v(0,13,12;9,0,8),
\]
where $v$ satisfies condition~\eqref{eq:aux-vforms} with $e=6$ and $(\beta,u_0,u_1,u_2)=(2,0,2,4)$.
\item If $q \equiv 7$ or $31 \pmod{36}$, in which case $[w]_6=2$:
\[
D_v(0,6,13;14,14,3),\qquad D_v(0,4,3;13,13,11),\qquad g^4 D_v(0,2,14;5,5,9),
\]
where $v$ satisfies condition~\eqref{eq:aux-vforms} with $e=6$ and $(\beta,u_0,u_1,u_2)=(0,2,4,0)$.
\end{enumerate}
\end{lemma}
\begin{proof}
By Lemma~\ref{lem:criterion}, it suffices to verify
condition~\eqref{eq:scalar-count} for $0 \le d \le \lfloor \ell/2 \rfloor=7$. As $q \equiv 7 \pmod{12}$, we have $[-1]_6=3$. By Lemma~\ref{lem:classes}~(ii) with $e=6$,
the $90$ differences of the three blocks give $90$ pairs $(d,[y]_6)$, and the following table shows those
with $0 \le d \le 7$. The entry in
row $a$ and column $d$ is $1$, $2$, or $3$ according as the first, second, or third block has a difference
$(y,d)$ with $[y]_6=a$.
\begin{center}\footnotesize\setlength{\tabcolsep}{4pt}
\begin{tabular}{c*{8}{c}@{\qquad}*{8}{c}}
\toprule
&\multicolumn{8}{c}{$[w]_6=0$}&\multicolumn{8}{c}{$[w]_6=2$}\\
\cmidrule(lr){2-9}\cmidrule(lr){10-17}
$a \backslash d$&0&1&2&3&4&5&6&7&0&1&2&3&4&5&6&7\\
\midrule
0&2&1&1&3&1&2&2&2&3&1&2&1&2&3&1&3\\
1&3&2&2&3&2&3&1&3&2&1&2&2&3&3&3&1\\
2&1&1&3&3&2&1&2&1&1&1&1&3&3&3&3&1\\
3&2&1&1&1&3&2&2&3&3&1&2&1&1&2&2&1\\
4&3&3&1&2&2&1&3&2&2&3&3&3&1&1&3&2\\
5&1&3&3&2&3&1&3&1&1&2&2&3&2&2&2&2\\
\bottomrule
\end{tabular}
\end{center}
Each pair $(d,a)$ with $0 \le d \le 7$ occurs exactly once. Since $h=1$, this is condition~\eqref{eq:scalar-count}
for $0 \le d \le 7$.
\end{proof}

\begin{lemma}\label{lem:1r1}
Let $A=\Z_5$ and $q \equiv 1 \pmod{12}$. Then the blocks obtained from the following blocks with the given pairs
are the base blocks of a $(\Z_5 \times(\F_q \rtimes \Z_3),\Z_5 \times \Z_3,6,1)$ difference family with only full base
blocks.
\begin{enumerate}[label=(\roman*)]
\item If $q \equiv 1 \pmod{36}$, in which case $[w]_6=0$:
\[
\begin{gathered}
B_{r_1}(0,5,11)\ \text{and}\ g B_{r_2}(0,7,10)\ \text{with the pair }(6,2),\\
g^2 D_v(0,4,12;10,11,13)\ \text{with the pair }(3,1),
\end{gathered}
\]
where $r_1$ satisfies condition~\eqref{eq:sign-tuple} with $(c,u)=(2,2)$, $r_2$ satisfies condition~\eqref{eq:sign-tuple} with
$(c,u)=(2,0)$, and $v$ satisfies condition~\eqref{eq:aux-vforms} with $e=3$ and $(\beta,u_0,u_1,u_2)=(2,1,1,0)$.
\item If $q \equiv 13$ or $25 \pmod{36}$, in which case $[w]_6=2$:
\[
\begin{gathered}
B_r(0,4,8)\ \text{and}\ g^3 B_r(0,3,9)\ \text{with the pair }(6,2),\\
D_v(0,5,10;1,3,2)\ \text{with the pair }(3,1),
\end{gathered}
\]
where $r$ satisfies condition~\eqref{eq:sign-tuple} with $(c,u)=(4,2)$, and $v$ satisfies condition~\eqref{eq:aux-vforms} with $e=3$ and
$(\beta,u_0,u_1,u_2)=(0,0,0,0)$.
\end{enumerate}
\end{lemma}
\begin{proof}
Multiplication of the first coordinates by $-1$ maps the first two blocks to themselves, so they can be used
with the pair $(6,2)$. By Lemma~\ref{lem:criterion}, it
remains to verify condition~\eqref{eq:scalar-count} for $0 \le d \le \lfloor \ell/2 \rfloor=7$. Let $d=0$. The six second
coordinates of the third block are distinct, so it has
no difference with $d=0$. By Lemma~\ref{lem:classes}~(i), the differences of the first two blocks with $d=0$ lie in
the classes of index $6$ with indices $[2]_6+t$, $t \in \{0,2,4\}$, and $[2]_6+t$, $t \in \{1,3,5\}$, two in each. So the two blocks cover each class
once. Let $1 \le d \le 7$. By Lemma~\ref{lem:classes}~(i), the four differences of the first or second block given by
$i \ne k$ lie in one class of index $3$, which they cover once since $h=2$. The $30$ differences of the third block
lie in classes of index $3$ by Lemma~\ref{lem:classes}~(ii), with $e=3$, where $[w]_3 \equiv [w]_6 \pmod 3$ and $[-1]_3=0$. They
cover these classes once each, since $h=1$. The following table shows the resulting pairs $(d,[y]_3)$ for
$1 \le d \le 7$. The entry in row $a$ and column $d$ is $1$, $2$, or $3$ according as the first, second, or third block
covers the class of index $3$ with index $a$ for $d$.
\begin{center}\footnotesize\setlength{\tabcolsep}{4pt}
\begin{tabular}{c*{7}{c}@{\qquad}*{7}{c}}
\toprule
&\multicolumn{7}{c}{$[w]_6=0$}&\multicolumn{7}{c}{$[w]_6=2$}\\
\cmidrule(lr){2-8}\cmidrule(lr){9-15}
$a \backslash d$&1&2&3&4&5&6&7&1&2&3&4&5&6&7\\
\midrule
0&3&3&2&3&3&3&3&3&3&3&3&3&2&1\\
1&3&3&3&1&2&1&2&3&3&3&1&3&2&3\\
2&3&3&3&3&1&3&3&3&3&2&1&3&3&3\\
\bottomrule
\end{tabular}
\end{center}
Each pair $(d,a)$ with $1 \le d \le 7$
occurs exactly once, so condition~\eqref{eq:scalar-count} also holds for $1 \le d \le 7$.
\end{proof}

By Lemma~\ref{lem:weil}, elements $r$ and $v$ with the prescribed classes exist for all large $q$. This gives
difference families with only full base blocks for all large $q$.

\begin{proposition}\label{prop:large-q}
Let $q \equiv 1 \pmod 3$ be a prime power and $G=A \times(\F_q \rtimes \Z_3)$. There is a $(G,A \times \Z_3,6,1)$ difference
family with only full base blocks in each of the following cases.
\begin{enumerate}[label=(\roman*)]
\item $A$ is trivial, $q \equiv 1 \pmod{60}$, and $q \ge 20\,952\,263$.
\item $A$ is trivial, $q \equiv 31 \pmod{60}$, and $q \ge 1\,282\,258$.
\item $A=\Z_5$, $q \equiv 7 \pmod{12}$, and $q \ge 688\,968$.
\item $A=\Z_5$, $q \equiv 1 \pmod{12}$, and $q \ge 833\,364$.
\end{enumerate}
\end{proposition}
\begin{proof}
Assume that $q$ satisfies the conditions of one of the cases (i)--(iv). By Lemma~\ref{lem:q1mod60},
\ref{lem:pr31}, \ref{lem:1r7}, or~\ref{lem:1r1}, respectively, it suffices to show that $\F_q$ contains the required
elements: elements $r$ satisfying condition~\eqref{eq:sign-tuple} and elements $v$ satisfying
condition~\eqref{eq:aux-vforms}, with the parameters given there. Condition~\eqref{eq:sign-tuple} occurs only in
cases (i) and (iv), so $q \equiv 1 \pmod{12}$ whenever it is used.

For condition~\eqref{eq:sign-tuple}, let $e=6$, and let $f_1=X$, $f_2=X-1$, $f_3=X+1$, and $f_4=X^2+1$, of total
degree $5$. For condition~\eqref{eq:aux-vforms}, let $f_1=X$ and $f_{n+2}=(w^n X-1)/(w-1)$ for $n=0,1,2$, of total
degree $4$. Since $q$ is odd and $w$ has order $3$, these polynomials are square-free and pairwise coprime. Let $S$
be the set of $x \in \F_q$ with $f_i(x) \ne 0$ for all $i$, and for $x \in S$, call
$([f_1(x)]_e,\dots,[f_4(x)]_e) \in \Z_e^4$ the tuple of $x$. Then $r$ satisfies condition~\eqref{eq:sign-tuple} if
and only if $r \in S$ and the tuple of $r$ is $(c,u,u+3,2u)$, and $v$ satisfies condition~\eqref{eq:aux-vforms} if
and only if $v \in S$ and the tuple of $v$ is $(\beta,u_0,u_1,u_2)$. We call the tuples allowed by
Lemmas~\ref{lem:q1mod60}--\ref{lem:1r1} the prescribed tuples. So it suffices to show that, for each required
element, some element of $S$ has a prescribed tuple.

Let $\cT \subseteq \Z_e^4$ be the set of tuples of the elements of $S$. We claim that $\cT$ contains a prescribed tuple
if it contains a tuple in the orbit of a prescribed tuple under the following rules. For condition~\eqref{eq:sign-tuple}, if $r \in S$,
then $-r$ and $(r-1)/(r+1)$ lie in $S$. For condition~\eqref{eq:aux-vforms}, if $v \in S$, then $wv$ and $1/v$ lie in
$S$. Their tuples are obtained as follows, where $(a_0,a_1,a_2,a_3)$ and $(\beta,u_0,u_1,u_2)$ denote the tuples
of $r$ and $v$:
\begin{align*}
r \mapsto-r:&\quad (a_0,a_1,a_2,a_3) \mapsto(a_0,a_2,a_1,a_3),\\
r \mapsto \frac{r-1}{r+1}:&\quad (a_0,a_1,a_2,a_3) \mapsto(a_1-a_2,\,[2]_6-a_2,\,[2]_6+a_0-a_2,\,[2]_6+a_3-2a_2),\\
v \mapsto w v:&\quad (\beta,u_0,u_1,u_2) \mapsto(\beta+[w]_e,u_1,u_2,u_0),\\
v \mapsto \frac 1v:&\quad (\beta,u_0,u_1,u_2) \mapsto(-\beta,\,[-1]_e+u_0-\beta,\\
&\qquad\quad [-1]_e+[w]_e+u_2-\beta,\,[-1]_e+2[w]_e+u_1-\beta).
\end{align*}
The first two rules use $[-1]_6=0$, which holds since $q \equiv 1 \pmod{12}$. So each rule maps $\cT$ into $\cT$.
Each rule is also a bijection of $\Z_e^4$, so it maps the finite set $\cT$ onto $\cT$, and hence $\cT$ is a union of
orbits. This proves the claim.

For a nonempty set $\cA \subseteq \Z_e^4$, the number $L$ of Lemma~\ref{lem:weil} with $m=4$ is
\[
L=\frac{1}{|\cA|} \sum_{\mathbf h \in \Z_e^4 \setminus \{\mathbf 0\}}
\left|\sum_{\mathbf a \in \cA} \zeta^{\mathbf h \cdot \mathbf a}\right|\left(\sum_{i:h_i \ne 0} d_i-1\right),
\]
where $(d_1,d_2,d_3,d_4)=(1,1,1,2)$ for condition~\eqref{eq:sign-tuple} and $(1,1,1,1)$ for
condition~\eqref{eq:aux-vforms}. For each required element, the following table gives a set $\cA$ of tuples in the
orbits of prescribed tuples, an upper bound on $L$, and the least $q$ with $|\cA|(q-L\sqrt q)/e^4>\sum_{i=1}^4 d_i$
for this bound. The column ``Cases'' lists the cases that use the row.
\begin{center}\footnotesize\setlength{\tabcolsep}{4pt}
\begin{tabular}{llr>{\raggedright\arraybackslash\leavevmode}p{5.4cm}rrr}
\toprule
Element & Cases & $e$ & Tuples in $\cA$ & $|\cA|$ & Bound on $L$ & Sufficient $q$\\
\midrule
$r$ & (i), (iv) & $6$ & orbit of the prescribed $(c,u,u+3,2u)$ under the first two rules & $8$ & $912$ & $833\,364$\\
$v$ & (i) & $10$ & the $24$ permutations of $(2,4,6,8)$ & $24$ & $4577$ & $20\,952\,263$\\
$v$ & (ii) & $10$ & the $32$ tuples after Lemma~\ref{lem:pr31} and their images under $v \mapsto w v$, $v \mapsto w^2 v$ & $96$ & $1132$ & $1\,282\,258$\\
$v$ & (iii) & $6$ & orbit of the tuple of Lemma~\ref{lem:1r7} under the last two rules & $6$ & $829$ & $688\,968$\\
$v$ & (iv) & $3$ & the tuple of Lemma~\ref{lem:1r1} & $1$ & $136$ & $19\,139$\\
\bottomrule
\end{tabular}
\end{center}

Here $L$ is a finite sum that depends only on $e$, $\cA$, and $d_1,\dots,d_4$, and not on $q$. In the first
row, $\cA$ also depends on $[2]_6$ and on the pair $(c,u)$ of Lemma~\ref{lem:q1mod60} or~\ref{lem:1r1}, and in the
fourth row, it depends on $[w]_6$. These take finitely many values, and the column ``Bound on $L$'' gives an integer
that is at least $L$ for all of them. This suffices, since the bound of Lemma~\ref{lem:weil} decreases as $L$
increases. In the second and third rows, the bound is $L$ itself, which is an integer: $\cA$ is invariant under
multiplication by each unit $k$ of $\Z_{10}$, so the automorphism $\zeta \mapsto \zeta^k$ of $\mathbb Q(\zeta)$
fixes each inner sum $\sum_{\mathbf a \in \cA} \zeta^{\mathbf h \cdot \mathbf a}$, which is therefore a rational
algebraic integer.
For example, in the last row of the table, $e=3$, $|\cA|=1$, and the four polynomials are linear. If $\mathbf h$ has $n$
nonzero coordinates, its term in $L$ is $n-1$, so $L=\sum_{n=1}^4 \binom 4n2^n(n-1)=136$. The bound of
Lemma~\ref{lem:weil} is positive if $q-136 \sqrt q>4 \cdot 3^4=324$, that is, if $q \ge 19\,139$.

In each of the cases (i)--(iv), $q$ is at least the sufficient $q$ of every row for that case. So, for each
required element, Lemma~\ref{lem:weil} gives an element of $S$ whose tuple lies in $\cA$. This tuple lies in $\cT$ and
in the orbit of a prescribed tuple, so, by the claim, some element of $S$ has a prescribed tuple.
\end{proof}

We now prove Theorem~\ref{thm:full-families}.

\begin{restatedfull}[restated]
Let $A$ be trivial or $A=\Z_5$, let $q \equiv 1 \pmod 3$ be a prime power, and let $G=A \times(\F_q \rtimes \Z_3)$.
There is a $(G,A \times \Z_3,6,1)$ difference family with only full base blocks if and only if
$q \equiv 1 \pmod{30/|A|}$ and $(|A|,q) \ne (5,7)$.
\end{restatedfull}
\begin{proof}
Suppose that all base blocks are full. By Lemma~\ref{lem:count}, $30$ divides $3|A|(q-1)$, the number of
elements of $G \setminus(A \times \Z_3)$. As $q \equiv 1 \pmod 3$, this means $q \equiv 1 \pmod{30/|A|}$. For
$(|A|,q)=(5,7)$, there would be three full base blocks, and an exhaustive computer search shows that no three full
blocks form such a difference family.

Conversely, assume that $q \equiv 1 \pmod{30/|A|}$ and $(|A|,q) \ne(5,7)$. In this proof, a difference family for a
prime power $q'$ means an $(A \times(\F_{q'} \rtimes \Z_3),A \times \Z_3,6,1)$ difference family with only full base
blocks. If $q_1,q_2 \equiv 1 \pmod 6$ are powers of the same prime, then Lemma~\ref{lem:recursive} with $R=\F_{q_1}$,
$R'=\F_{q_2}$, and $\bar L=N=A \times \Z_3$, together with Proposition~\ref{prop:iso}, turns difference families for
$q_1$ and $q_2$ into one for $q_1 q_2$.

Let $p$ be the characteristic of $\F_q$, and let $\delta$ be the multiplicative order of $p$ modulo $30/|A|$. Then
$q=p^{\delta j}$ for some $j \ge 1$. By induction on $j$, it suffices to construct difference families for
$q=p^\delta$ if $(|A|,p) \ne(5,7)$, and for $q=49$ and $q=343$ if $(|A|,p)=(5,7)$, since then $\delta=1$ and every
integer $j \ge 2$ is a sum of $2$'s and $3$'s. If $\delta=1$, then $p$ lies in one of the four cases of
Proposition~\ref{prop:large-q}. If $\delta>1$, then $\delta \in \{2,4\}$, so $p^\delta \equiv 1 \pmod 4$, and case~(i)
or~(iv) applies. So Proposition~\ref{prop:large-q} gives the required difference families above its bounds. For the
fields $\F_{p^\delta}$ below these bounds, and for $q=49$ and $q=343$ when $(|A|,p)=(5,7)$, a computer search gives
difference families from cyclotomic constructions of a similar kind.
\end{proof}

By Proposition~\ref{prop:known}, Theorem~\ref{thm:full-families} gives $6$-GDDs of type $3^q$ for every prime power
$q \equiv 1 \pmod{30}$, and of type $15^q$ for every prime power $q \equiv 1 \pmod 6$ with $q \ne 7$.
More generally, for prime powers $q_1,\dots,q_m$ as in Theorem~\ref{thm:full-families} and
$R=\F_{q_1} \times \dots \times \F_{q_m}$, repeated use of Lemma~\ref{lem:recursive} with $\bar L=N=A \times \Z_3$ gives an
$(A \times(R \rtimes \Z_3),A \times \Z_3,6,1)$ difference family with only full base blocks, and hence a $6$-GDD of
type $(3|A|)^{q_1 \cdots q_m}$.

\begin{remark}
For abelian groups, Chang, Costa, Feng, and Wang \cite[Theorem~3]{CCFW20} constructed
$(\Z_h \times \F_q,\Z_h \times \{0\},6,1)$ difference families for $h \in \{5,15\}$ and every prime $q \equiv 1 \pmod{12}$,
except for $(h,q)=(5,13)$, from strong difference families. The group $\Z_{15} \times \F_q$ is the direct product
analogue of $\Z_5 \times(\F_q \rtimes \Z_3)$. Theorem~\ref{thm:full-families} is the analogous result for the non-abelian groups
$A \times(\F_q \rtimes \Z_3)$.
For $h=15$, their construction uses a strong difference family over $\Z_{15}$, and the developments of the
resulting difference families are invariant under the maps $(r,x) \mapsto(r,m x)$ with $m \in C_0^{(6)}$. If $q \equiv 1 \pmod{36}$,
then $C_0^{(6)}$ contains an element $\xi$ of order $3$, and the maps $(r,x) \mapsto(r,x+b)$ with $b \in \F_q$,
$(r,x) \mapsto(r+3,x)$, and $(r,x) \mapsto(r+5,\xi x)$ generate a group isomorphic to $\Z_5 \times(\F_q \rtimes \Z_3)$ that acts regularly on
$\Z_{15} \times \F_q$ and preserves the development. No block of the strong difference family is invariant under
addition of $5$, so no block of the development is fixed by an element of order $3$ of this group. Thus, for every prime $q \equiv 1 \pmod{36}$, their construction also gives difference families as in Theorem~\ref{thm:full-families}
with $A=\Z_5$, relative to the subgroup generated by the last two maps.
\end{remark}

\subsection{\texorpdfstring{Proof of Theorem~\ref{thm:intro-families}}{Proof of Theorem 1.5}}\label{sec:families}

We now prove Theorem~\ref{thm:intro-families}, which applies the recursive construction to the difference families of Section~\ref{sec:con}.

\begin{restatedfamilies}[restated]
Let $q_0,q_1,\dots,q_m$ be prime powers congruent to $1$ modulo $6$, and let
$R=\F_{q_0} \times \F_{q_1} \times \dots \times \F_{q_m}$, where a generator of $\Z_3$ acts on each factor by
multiplication by an element of order $3$.
\begin{enumerate}[label=(\roman*)]
\item If there is an $(\F_{q_0} \rtimes \Z_3,6,1)$ difference family and $q_1,\dots,q_m \equiv 1 \pmod{30}$, then
there is an $(R \rtimes \Z_3,6,1)$ difference family.
\item If there is a $(\Z_5 \times(\F_{q_0} \rtimes \Z_3),Q,6,1)$ difference family and $q_1,\dots,q_m \ne 7$, then
there is a $(\Z_5 \times(R \rtimes \Z_3),Q,6,1)$ difference family, where $Q=\Z_5 \times \{(0,0)\}$.
\end{enumerate}
\end{restatedfamilies}
\begin{proof}
Let $A$ be trivial in case~(i) and $A=\Z_5$ in case~(ii), so that $Q=A$ in case~(ii) and the given difference
family is an $(A \times(\F_{q_0} \rtimes \Z_3),A,6,1)$ difference family. In both cases, $q_1,\dots,q_m$ satisfy
the conditions of Theorem~\ref{thm:full-families}, which gives an $(A \times(\F_{q_t} \rtimes \Z_3),A \times \Z_3,6,1)$
difference family with only full base blocks for $1 \le t \le m$. For $t=1,\dots,m$ in turn,
Lemma~\ref{lem:recursive} with $\F_{q_0} \times \dots \times \F_{q_{t-1}}$ and $\F_{q_t}$ in place of $R$ and $R'$,
$\bar L=A \times \Z_3$, and $N=A$ turns an $(A \times((\F_{q_0} \times \dots \times \F_{q_{t-1}}) \rtimes \Z_3),A,6,1)$
difference family into an $(A \times((\F_{q_0} \times \dots \times \F_{q_t}) \rtimes \Z_3),A,6,1)$ difference family.
\end{proof}

If $q_0,\dots,q_m$ are powers of the same prime, then the proof of Proposition~\ref{prop:iso}, with $R$ in
place of $\F_q \times \F_{q'}$, shows that
$R \rtimes \Z_3 \cong \F_{q_0 \cdots q_m} \rtimes \Z_3$ for suitable elements of order $3$, as stated after
Theorem~\ref{thm:intro-families} in Section~\ref{sec:intro}.

The difference families listed there follow from
Theorem~\ref{thm:intro-families}. Table~\ref{tab:pr} and the difference family of order $111$ in
Example~\ref{ex:111} give $(\F_p \rtimes \Z_3,6,1)$ difference families for $p=37$, $67$, $97$, $127$, $157$,
$277$, and $307$. These primes satisfy $p^4 \equiv 1 \pmod{30}$, so we may take $q_0=p$ and, for $j \ge 1$, $q_1=p^{4j}$ in~(i); for $j=0$, we take $m=0$.
Table~\ref{tab:onerot} gives $(G,Q,6,1)$ difference families with $G=\Z_5 \times(\F_{q_0} \rtimes \Z_3)$ for
$q_0=13$, $19$, $25$, $31$, $37$, $43$, $49$, and $61$, and Subsection~\ref{sec:extension-method} gives one for
$q_0=343$. In~(ii), we take $q_0=p$ and $q_1=p^{j-1}$ for $p \in \{13,19,31,37,43,61\}$ and $j \ge 2$, $q_0=25$ and
$q_1=25^{j-1}$ for $j \ge 2$, and $q_0=49$ and $q_1=7^{j-2}$ for $j \ge 4$, and $m=0$ in the remaining cases
$q=p$, $25$, $49$, and $343$. These $q_1$ are congruent to $1$ modulo
$6$ and differ from $7$.

\begin{remark}
Mills \cite{Mil78} constructed a point-regular $S(2,6,111)$ over $\F_{37} \rtimes \Z_3$ from a difference
family with two full and five short base blocks; see also \cite[Section~2]{Mil96} and \cite[Table II.3.32]{AG}. By
Theorem~\ref{thm:intro-short}, every point-regular $S(2,6,111)$ is over this group, the only non-abelian group of
order $111$. Example~\ref{ex:111} gives another difference family of this kind.
\end{remark}

\section{\texorpdfstring{Nonexistence results and orders below $1000$}{Nonexistence results and orders below 1000}}\label{sec:small}

We first show that there is no $1$-rotational $S(2,6,v)$ with $v \equiv 21 \pmod{30}$ and no point-regular
$S(2,6,v)$ with $v \equiv 16 \pmod{30}$. We then prove the nonexistence results stated in Section~\ref{sec:intro} and
apply Theorem~\ref{thm:intro-ex} and these results to the orders listed as unsolved in the
\emph{Handbook of Combinatorial Designs} \cite[Table II.3.4]{AG} in 2007.

For groups of even order, the involutions give the following restriction.

\begin{lemma}\label{lem:fixed}
Let $\cF$ be a $(G,N,k,1)$ difference family with $|N|$ odd and $|G|$ even. Then $k$ is even, and
every involution $u$ of $G$ fixes exactly $|G|/k$ blocks of $\dev \cF$. In
particular, $k$ divides $|G|$.
\end{lemma}
\begin{proof}
Let $u$ be an involution of $G$; it exists because $|G|$ is even. Left multiplication by $u$ fixes
no element of $G$ and interchanges the two points of each of the $|G|/2$ pairs $\{x,u x\}$. The
difference $x^{-1} u x$ of such a pair is an involution, so it does not lie in $N$, and by
Proposition~\ref{prop:known}, the pair lies in exactly one block $C$. The development is closed under
left multiplication, so $u C$ is also a block, and it contains the same pair; hence $u C=C$. Conversely, $u$ acts semiregularly on every block $C$ with $u C=C$, so
such a block is the union of $k/2$ pairs $\{x,u x\}$; since such blocks exist, $k$ is even. Hence
the blocks fixed by $u$ partition the $|G|/2$ pairs $\{x,u x\}$ into sets of size $k/2$, and there
are $|G|/k$ of them.
\end{proof}

\begin{proposition}\label{prop:k6}
There is no $1$-rotational $S(2,6,v)$ with $v \equiv 21 \pmod{30}$, and no point-regular $S(2,6,v)$ with
$v \equiv 16 \pmod{30}$.
\end{proposition}
\begin{proof}
By the correspondence between Steiner systems and difference families in Section~\ref{sec:intro}, in the first case we would have a $(G,Q,6,1)$ difference
family with $|G|=v-1 \equiv 20 \pmod{30}$ and $|Q|=5$, and in the second a $(G,6,1)$ difference family
with $|G|=v \equiv 16 \pmod{30}$. In both cases the group order is even and the order of the subgroup
$N$ is odd. Lemma~\ref{lem:fixed} then implies $6 \mid |G|$, contradicting $3 \nmid |G|$.
\end{proof}

For instance, an $S(2,6,141)$ is known, with an automorphism group of order $105$ \cite[Table II.3.32]{AG}. By
Proposition~\ref{prop:k6}, it is not $1$-rotational, and by Theorem~\ref{thm:intro-short}, no $S(2,6,141)$ is
point-regular, since every group of order $141$ is cyclic.

Banakh, Hetman, and Ravsky \cite[Example~2.1]{BHR1} report the nonexistence of $1$-rotational
$S(2,6,76)$ and $S(2,6,106)$ without giving the details of the searches for these orders.
We give independent proofs for both cases and prove the nonexistence of a point-regular $S(2,6,81)$.
These proofs use exhaustive computer searches.
Designs $S(2,6,76)$ and $S(2,6,106)$ exist; the automorphism groups given for them in
\cite[Table II.3.32]{AG} have orders $57$ and $53$.

\begin{proposition}\label{prop:81}
There is no $(G,6,1)$ difference family over a group $G$ of order $81$.
\end{proposition}
\begin{proof}
Suppose that such a difference family exists over $G$. By Corollary~\ref{cor:k6-counts}, we have
$3f+s=8$, $s \equiv 2 \pmod 3$, and $\nu(G) \ge 2s \ge 4$.

We denote by $\mathrm{SmallGroup}(n,i)$ the group of order $n$ with index $i$ in the SmallGroups library
of GAP \cite{GAP}. The groups $G=\mathrm{SmallGroup}(81,i)$ with $\nu(G) \ge 4$ are listed below. For each
semidirect product, the third column gives the action of a generator of its cyclic factor of order $3$
on the preceding normal factor. The coordinates are taken modulo the corresponding cyclic factors, and
$\cH$ is the Heisenberg group of order $27$ defined in Section~\ref{sec:con}.
\begin{center}
\footnotesize\setlength{\tabcolsep}{4pt}
\begin{tabular}{rllr}
\toprule
$i$ & $G=\mathrm{SmallGroup}(81,i)$ & Action & $\nu(G)$\\
\midrule
$3$ & $(\Z_9 \times \Z_3) \rtimes \Z_3$ & $(x,y) \mapsto(x,x+y)$ & $9$\\
$7$ & $\Z_3^3 \rtimes \Z_3$ & $(x,y,z) \mapsto(x,x+y,y+z)$ & $21$\\
$8$ & $(\Z_9 \times \Z_3) \rtimes \Z_3$ & $(x,y) \mapsto(x+3y,x+y)$ & $12$\\
$9$ & $(\Z_9 \times \Z_3) \rtimes \Z_3$ & $(x,y) \mapsto(x+3y,2x+y)$ & $30$\\
$12$ & $\Z_3 \times \cH$ & -- & $36$\\
$13$ & $\Z_3 \times(\Z_9 \rtimes \Z_3)$ & $x \mapsto 4x$ & $9$\\
$14$ & $(\Z_9 \times \Z_3) \rtimes \Z_3$ & $(x,y) \mapsto(x+3y,y)$ & $12$\\
\bottomrule
\end{tabular}
\end{center}
The center of $G$ is nontrivial, so $f \ge 1$ by Corollary~\ref{cor:k6-counts} and $(f,s) \in \{(2,2),(1,5)\}$.
An exhaustive computer search shows that no such difference family exists over any of these seven groups.
\end{proof}

\begin{proposition}\label{prop:76-106}
There is no $(G,Q,6,1)$ difference family with $|G| \in \{75,105\}$ and $|Q|=5$.
\end{proposition}
\begin{proof}
Suppose that such a difference family exists. By Theorem~\ref{thm:intro-short}, $G$ has a non-normal subgroup
of order $3$. Using the SmallGroups library of GAP \cite{GAP}, we find that for each of the two orders there
is exactly one group, up to isomorphism, with this property.

For $|G|=75$, this group is $G=\F_{25} \rtimes \Z_3$, where a generator of
$\Z_3$ acts by multiplication by $\lambda$ with $\lambda^2+\lambda+1=0$. The automorphisms
$(x,a) \mapsto(c x,a)$, $c \in \F_{25}^*$, act transitively on the subgroups of order $5$, so we may take
$Q=\{(r,0):r \in \F_5\}$. Corollary~\ref{cor:k6-counts} and Lemma~\ref{lem:index3} give $3f+s=7$ and
$s \le 75/12$, so $(f,s) \in \{(2,1),(1,4)\}$.

For $|G|=105$, this group is $G=\Z_5 \times(\F_7 \rtimes \Z_3)$. Its only subgroup of order $5$ is $Q=\Z_5 \times \{(0,0)\}$.
Since $\nu(G)=7$, Corollary~\ref{cor:k6-counts} gives $3f+s=10$, $s \equiv 1 \pmod 3$, and $2s \le 7$.
Thus $(f,s)=(3,1)$.

An exhaustive computer search in each case shows that no such difference family exists.
\end{proof}

Theorems~\ref{thm:intro-short}, \ref{thm:intro-order}, and~\ref{thm:intro-ex}, together with
Propositions~\ref{prop:k6}, \ref{prop:81}, and~\ref{prop:76-106} and Fisher's inequality, determine the existence of both types of designs for $v<1000$ in the two
residue classes of the introduction.

The existence of an $S(2,6,v)$ was listed as unsolved for $29$ admissible orders in the
\emph{Handbook of Combinatorial Designs} \cite[Table II.3.4]{AG} in 2007.
Of these, $v=61$ is the only order outside the two residue classes considered here. Since every group
of order $61$ is cyclic, the nonexistence of a point-regular $S(2,6,61)$ follows from Chen and Zhu
\cite{CZ}. Banakh, Hetman, and Ravsky \cite[Example~2.1]{BHR1} report that no $1$-rotational $S(2,6,61)$ exists
over any group of order $60$.
Applying Theorems~\ref{thm:intro-short}, \ref{thm:intro-order}, and~\ref{thm:intro-ex} and
Propositions~\ref{prop:k6}, \ref{prop:81}, and~\ref{prop:76-106} to the remaining $28$ orders gives the
following. A point-regular design exists for $v=231$, $351$, $441$, $471$, and $651$. A $1$-rotational design exists
for $v=226$, $286$, $316$, $376$, $406$, $646$, and $676$. Neither type of design exists for $v=51$, $81$, $166$, $256$, $261$,
$321$, $346$, $411$, $436$, $501$, $561$, $591$, $616$, $771$, $796$, and $801$.

\section{Open problems}\label{sec:end}

The constructions over two families of semidirect products suggest the following problems.

The constructions in Table~\ref{tab:pr}, together with the difference family of order $111$ in Example~\ref{ex:111},
give point-regular $S(2,6,3q)$ over $\F_q \rtimes \Z_3$ for every prime power $q \equiv 7 \pmod{30}$ with
$37 \le q \le 307$. Theorem~\ref{thm:intro-families}~(i) extends them to the powers $p^{4j+1}$ of these primes $p$.
Open cases also include prime powers whose prime is not one of these,
such as $q=13^3$ and $q=7^5$.

\begin{problem}\label{prob:families}
Is there a point-regular $S(2,6,3q)$ over $\F_q \rtimes \Z_3$ for every prime power
$q \equiv 7 \pmod{30}$ with $q \ge 37$?
\end{problem}

For $G=\Z_5 \times(\F_q \rtimes \Z_3)$, Table~\ref{tab:onerot} gives a $1$-rotational
$S(2,6,15q+1)$ for every prime power $q \equiv 1 \pmod 6$ with $13 \le q \le 61$. Theorem~\ref{thm:intro-families}~(ii)
extends them to infinite families.

\begin{problem}
Is there a $1$-rotational $S(2,6,15q+1)$ over $\Z_5 \times(\F_q \rtimes \Z_3)$ for every prime power
$q \equiv 1 \pmod 6$ with $q \ge 13$?
\end{problem}

Theorem~\ref{thm:intro-order} gives a necessary condition for the existence of a point-regular
$S(2,6,v)$ with $v \equiv 21 \pmod{30}$ and a $1$-rotational $S(2,6,v)$ with $v \equiv 16 \pmod{30}$. For $v<1000$, this condition is also sufficient, except for $v=21$ and $81$ in the point-regular case and $v=76$ and
$106$ in the $1$-rotational case. Theorem~\ref{thm:intro-families} gives infinitely many orders for which it is
sufficient.

\begin{problem}
Let $n$ be an odd multiple of $3$ satisfying the condition of Theorem~\ref{thm:intro-order}.
Does a point-regular $S(2,6,n)$ exist whenever $n \equiv 21 \pmod{30}$ and $n \notin \{21,81\}$?
Does a $1$-rotational $S(2,6,n+1)$ exist whenever $n \equiv 15 \pmod{30}$ and $n \notin \{75,105\}$?
\end{problem}

For block size $k=2t$ with $t \ge 5$ odd, Lemmas~\ref{lem:cosets}~(iii) and~\ref{lem:stabilizer} imply that a
short base block over a group of odd order is a union of $2t/d$ right cosets of a non-normal subgroup of
order $d>1$ dividing $t$. In particular, the two-coset structure of Theorem~\ref{thm:intro-short} persists
when $t$ is prime. The existence of difference families with short base blocks for larger values of $t$
is a natural extension of the problems considered above.

\appendix
\section{\texorpdfstring{Base blocks of the difference families in Sections~\ref{sec:con} and~\ref{sec:extensions}}{Base blocks of the difference families in Sections 4 and 5}}\label{app:blocks}

This appendix gives the difference families of Propositions~\ref{prop:pr-families} and~\ref{prop:1r-families}
in the notation of Section~\ref{sec:con}, and in Subsection~\ref{app:blocks-343} the difference family used for
$q=343$ in Subsection~\ref{sec:extension-method}.
For an $\alpha$-invariant difference family, we list one block from each $\Gamma$-orbit.

For each example, a computer check shows that every element of $G \setminus N$ occurs exactly once as a partial
difference of the base blocks obtained from the listed blocks, where $N=\{1\}$ for the $(G,6,1)$
difference families, $N=Q$ for the $(G,Q,6,1)$ difference families, and $N=\Z_5 \times(\F_7 \rtimes \Z_3)$ in
Subsection~\ref{app:blocks-343}. The full automorphism groups of the resulting Steiner systems
were computed with Traces \cite{McP14}, and SageMath \cite{Sage} checks that the generators of $\Gamma$, among them
$\alpha$, preserve the development.

\subsection{\texorpdfstring{$(G,6,1)$ difference families}{(G,6,1) difference families}}\label{app:blocks-pr}

We first consider $G=\F_q \rtimes \Z_3$ for primes $q \equiv 7 \pmod{30}$, starting with the difference family of
order $111$ used in Section~\ref{sec:extensions}.

\Needspace{4\baselineskip}
\begin{example}[$|G|=111$]\label{ex:111}
Let $G=\F_{37} \rtimes \Z_3$ and $w=10$. The two full base blocks of a $(G,6,1)$ difference family are
\begin{alignedblocklist}
\blockentry{$\{(0,0),(1,0),(22,0),(2,1),(26,1),(35,1)\}$,}
\blockentry{$\{(0,0),(2,0),(20,0),(28,0),(7,1),(10,1)\}$.}
\end{alignedblocklist}
The five short base blocks are $S(x,y)$ for the pairs
\begin{alignedblocklist}
\blockentry{$\{1,32\}$,}
\blockentry{$\{2,26\}$,}
\blockentry{$\{13,36\}$,}
\blockentry{$\{20,30\}$,}
\blockentry{$\{25,28\}$.}
\end{alignedblocklist}
The full automorphism group of the resulting Steiner system is $G$.
\end{example}

\Needspace{4\baselineskip}
\begin{example}[$|G|=201$]\label{ex:201}
Let $G=\F_{67} \rtimes \Z_3$ and $w=29$. The two full base blocks of a $(G,6,1)$ difference family are
\begin{alignedblocklist}
\blockentry{$\{(1,0),(2,0),(7,0),(29,0),(37,0),(58,0)\}$,}
\blockentry{$\{(5,0),(12,0),(3,1),(20,1),(44,1),(0,2)\}$.}
\end{alignedblocklist}%
The fourteen short base blocks are $S(x,y)$ for the following pairs.
\begin{alignedblocklist}
\blockentry{$\{1,53\}$,}
\blockentry{$\{4,57\}$,}
\blockentry{$\{5,30\}$,}
\blockentry{$\{12,24\}$,}
\blockentry{$\{13,16\}$,}
\blockentry{$\{15,48\}$,}
\blockentry{$\{17,64\}$,}
\blockentry{$\{18,36\}$,}
\blockentry{$\{19,63\}$,}
\blockentry{$\{32,45\}$,}
\blockentry{$\{35,37\}$,}
\blockentry{$\{41,60\}$,}
\blockentry{$\{50,59\}$,}
\blockentry{$\{54,58\}$.}
\end{alignedblocklist}%
The full automorphism group of the resulting Steiner system is $G$.
\end{example}

\Needspace{4\baselineskip}
\begin{example}[$|G|=291$]\label{ex:291}
Let $G=\F_{97} \rtimes \Z_3$ and $w=35$. The three full base blocks of a $(G,6,1)$ difference family are
\begin{alignedblocklist}
\blockentry{$\{(0,0),(6,0),(24,0),(59,0),(69,0),(84,0)\}$,}
\blockentry{$\{(0,0),(42,0),(56,0),(64,0),(9,2),(32,2)\}$,}
\blockentry{$\{(0,0),(11,0),(20,0),(81,0),(51,1),(54,2)\}$.}
\end{alignedblocklist}%
The twenty short base blocks are $S(x,y)$ for the following pairs.
\begin{alignedblocklist}
\blockentry{$\{1,96\}$,}
\blockentry{$\{4,55\}$,}
\blockentry{$\{6,45\}$,}
\blockentry{$\{11,65\}$,}
\blockentry{$\{13,87\}$,}
\blockentry{$\{18,25\}$,}
\blockentry{$\{20,86\}$,}
\blockentry{$\{26,31\}$,}
\blockentry{$\{29,32\}$,}
\blockentry{$\{33,73\}$,}
\blockentry{$\{36,84\}$,}
\blockentry{$\{44,76\}$,}
\blockentry{$\{47,94\}$,}
\blockentry{$\{52,69\}$,}
\blockentry{$\{53,57\}$,}
\blockentry{$\{54,75\}$,}
\blockentry{$\{59,60\}$,}
\blockentry{$\{61,91\}$,}
\blockentry{$\{63,89\}$,}
\blockentry{$\{81,93\}$.}
\end{alignedblocklist}%
The full automorphism group of the resulting Steiner system is $G$.
\end{example}

\Needspace{4\baselineskip}
\begin{example}[$|G|=381$]\label{ex:381}
Let $G=\F_{127} \rtimes \Z_3$ and $w=19$. The four full base blocks of a $(G,6,1)$ difference family are
\begin{alignedblocklist}[1]
\blockentry{$\{(0,0),(31,0),(65,0),(117,0),(123,0),(89,1)\}$,}
\blockentry{$\{(0,0),(26,0),(66,0),(73,0),(126,0),(79,2)\}$,}
\blockentry{$\{(0,0),(95,0),(108,0),(110,0),(113,0),(105,2)\}$,}
\blockentry{$\{(0,0),(21,0),(51,0),(63,0),(0,2),(36,2)\}$.}
\end{alignedblocklist}
The twenty-six short base blocks are $S(x,y)$ for the following pairs.
\begin{alignedblocklist}
\blockentry{$\{6,17\}$,}
\blockentry{$\{11,54\}$,}
\blockentry{$\{14,119\}$,}
\blockentry{$\{15,105\}$,}
\blockentry{$\{16,115\}$,}
\blockentry{$\{20,124\}$,}
\blockentry{$\{24,40\}$,}
\blockentry{$\{32,68\}$,}
\blockentry{$\{39,63\}$,}
\blockentry{$\{43,100\}$,}
\blockentry{$\{44,88\}$,}
\blockentry{$\{45,117\}$,}
\blockentry{$\{46,66\}$,}
\blockentry{$\{47,95\}$,}
\blockentry{$\{48,94\}$,}
\blockentry{$\{49,120\}$,}
\blockentry{$\{50,118\}$,}
\blockentry{$\{51,96\}$,}
\blockentry{$\{52,85\}$,}
\blockentry{$\{56,81\}$,}
\blockentry{$\{62,71\}$,}
\blockentry{$\{65,103\}$,}
\blockentry{$\{72,101\}$,}
\blockentry{$\{73,123\}$,}
\blockentry{$\{76,84\}$,}
\blockentry{$\{87,126\}$.}
\end{alignedblocklist}%
The full automorphism group of the resulting Steiner system is $G$.
\end{example}

For $q=157$, $277$, and $307$, we use the following sets. For $u \in \F_q$ and $i \in \Z_3$, put
\[
L_i(u)=\{(u,i),(w u,i),(w^2 u,i)\},\qquad O(u)=\{(u,0),(w^2 u,1),(w u,2)\}.
\]
The automorphism $\mu$ fixes every set $L_i(u)$ and maps $O(u)$ to $O(w u)=(0,2)\,O(u)$. Hence $\mu$ maps
the blocks $L_0(u) \cup L_0(v)$, $L_0(u) \cup L_1(v)$, and $O(u) \cup O(v)$ to translates of themselves.
The base blocks are listed in rows. A row headed
$L_0(u) \cup L_0(v)$ stands for these full blocks for the listed pairs $\{u,v\}$, and similarly for
the rows headed $L_0(u) \cup L_1(v)$, with ordered pairs $(u,v)$, and $O(u) \cup O(v)$. A row headed
$\mu^j S(x,y)$ stands for the three short blocks $S(x,y)$, $S(w x,w y)$, $S(w^2 x,w^2 y)$ for each listed
pair $\{x,y\}$, and a row headed $S(x,y)$ for the short blocks $S(x,y)$.

\Needspace{4\baselineskip}
\begin{example}[$|G|=471$]\label{ex:471}
Let $G=\F_{157} \rtimes \Z_3$ and $w=12$. The eleven full base blocks of a $(G,6,1)$ difference family consist of the ten blocks given by the
following rows
{\blocksize
\begin{align*}
L_0(u) \cup L_0(v) \colon\ &\{3,26\},\ \{38,62\},\\
L_0(u) \cup L_1(v) \colon\ &(18,49),\ (30,78),\\
O(u) \cup O(v) \colon\ &\{1,50\},\ \{2,6\},\ \{7,147\},\ \{11,138\},\ \{21,57\},\ \{26,38\}
\end{align*}}%
and the block $\{(0,0),(21,2),(32,0),(46,1),(87,0),(92,2)\}$.
The fourteen short base blocks are given by the following rows.
{\blocksize
\begin{align*}
\mu^j S(x,y),\ j \in \Z_3 \colon\ &\{31,154\},\\
S(x,y) \colon\ &\{0,44\},\ \{4,104\},\ \{16,61\},\ \{21,46\},\ \{29,43\},\ \{35,149\},\\
&\{37,106\},\ \{41,112\},\ \{53,109\},\ \{82,93\},\ \{95,114\}.
\end{align*}}%
The full automorphism group of the resulting Steiner system is $G$.
\end{example}

\Needspace{4\baselineskip}
\begin{example}[$|G|=831$]\label{ex:831}
Let $G=\F_{277} \rtimes \Z_3$ and $w=116$. The ten full base blocks of a $(G,6,1)$ difference family consist of the eight blocks given by the
following rows
{\blocksize
\begin{align*}
L_0(u) \cup L_0(v) \colon\ &\{4,61\},\ \{7,21\},\ \{28,133\},\\
L_0(u) \cup L_1(v) \colon\ &(14,124),\ (22,51),\ (29,100),\ (45,15),\ (50,9)
\end{align*}}%
and the two blocks \begin{alignedblocklist}
\blockentry{$\{(0,0),(1,0),(16,2),(54,0),(132,2),(210,1)\}$,}
\blockentry{$\{(0,0),(10,2),(30,0),(72,0),(92,1),(186,0)\}$.}
\end{alignedblocklist}%
The fifty-three short base blocks are given by the following rows.
{\blocksize
\begin{align*}
\mu^j S(x,y),\ j \in \Z_3 \colon\ &\{1,80\},\ \{8,251\},\ \{9,101\},\ \{11,92\},\ \{15,248\},\ \{17,214\},\\
&\{20,63\},\ \{23,180\},\ \{28,176\},\ \{29,62\},\ \{38,179\},\ \{41,190\},\\
&\{46,65\},\ \{49,145\},\ \{100,174\},\\
S(x,y) \colon\ &\{16,91\},\ \{22,210\},\ \{51,164\},\ \{67,194\},\ \{75,245\},\ \{76,127\},\\
&\{83,182\},\ \{89,205\}.
\end{align*}}%
The full automorphism group of the resulting Steiner system is $G$.
\end{example}

\Needspace{4\baselineskip}
\begin{example}[$|G|=921$]\label{ex:921}
Let $G=\F_{307} \rtimes \Z_3$ and $w=17$. The nineteen full base blocks of a $(G,6,1)$ difference family consist of the eighteen blocks given by the
following rows
{\blocksize
\begin{align*}
L_0(u) \cup L_0(v) \colon\ &\{2,8\},\ \{6,41\},\ \{7,86\},\ \{9,61\},\\
L_0(u) \cup L_1(v) \colon\ &(10,31),\ (25,160),\ (46,142),\ (159,35),\\
O(u) \cup O(v) \colon\ &\{4,76\},\ \{8,248\},\ \{23,229\},\ \{32,230\},\ \{36,286\},\ \{45,274\},\\
&\{54,125\},\ \{60,78\},\ \{88,228\},\ \{104,223\}
\end{align*}}%
and the block $\{(0,0),(0,2),(59,2),(82,1),(141,2),(279,0)\}$.
The thirty-five short base blocks are given by the following rows.
{\blocksize
\begin{align*}
\mu^j S(x,y),\ j \in \Z_3 \colon\ &\{4,90\},\ \{10,251\},\ \{11,67\},\ \{26,31\},\ \{27,130\},\ \{35,180\},\\
&\{80,114\},\ \{126,263\},\\
S(x,y) \colon\ &\{42,225\},\ \{65,215\},\ \{75,213\},\ \{76,121\},\ \{86,282\},\ \{92,155\},\\
&\{100,256\},\ \{150,244\},\ \{165,248\},\ \{168,278\},\ \{191,232\}.
\end{align*}}%
The full automorphism group of the resulting Steiner system is $G$.
\end{example}

\Needspace{4\baselineskip}
\begin{example}[$|G|=231$]\label{ex:231}
Let $G=\Z_{11} \times(\F_7 \rtimes \Z_3)$ and $w=2$. A $(G,6,1)$ difference family with $f=7$ full and $s=2$ short base blocks
consists of the seven full base blocks
\begin{alignedblocklist}
\blockentry{$\{(0,0,0),(0,1,0),(3,0,0),(3,4,2),(7,0,2),(10,6,1)\}$,}
\blockentry{$\{(0,0,0),(0,1,1),(1,2,1),(1,5,0),(3,3,1),(9,3,1)\}$,}
\blockentry{$\{(0,0,0),(1,0,0),(3,2,1),(4,2,2),(5,1,0),(6,0,2)\}$,}
\blockentry{$\{(0,0,0),(1,0,2),(4,2,0),(6,3,0),(8,1,2),(10,6,0)\}$,}
\blockentry{$\{(0,0,0),(1,2,0),(4,1,2),(6,3,1),(7,1,1),(10,4,1)\}$,}
\blockentry{$\{(0,0,0),(1,3,1),(1,4,1),(6,1,1),(7,0,0),(10,4,0)\}$,}
\blockentry{$\{(0,0,0),(3,2,0),(6,2,1),(8,3,2),(10,3,2),(10,4,2)\}$,}
\end{alignedblocklist}
and the two short base blocks
\begin{alignedblocklist}
\blockentry{$\{(0,0,0),(6,1,2),(0,0,1),(6,2,0),(0,0,2),(6,4,1)\}$,}
\blockentry{$\{(0,0,0),(9,0,1),(0,3,1),(9,3,2),(0,2,2),(9,2,0)\}$.}
\end{alignedblocklist}
The full automorphism group of the resulting Steiner system is $G$.
\end{example}

For an element $h$ of order $3$ and $g \in G$, we write $\langle h \rangle\{1,g\}$ for the union of the two right
cosets $\langle h \rangle$ and $\langle h \rangle g$, with the identity $1$ written in coordinates.
For a $\sigma$-invariant difference family, a superscript $[\sigma]$ on a representative $B$ indicates that
$\sigma(B)$ is a left translate of $B$. Such a representative accounts for one base block, and an unmarked
representative accounts for two. For a $\theta$-invariant difference family, the superscripts $[\theta]$ and $[\theta^2]$
indicate that the orbit of the $G$-orbit of $B$ under $\langle \theta \rangle$ has length $1$ and $2$,
respectively. These representatives account for one and two base blocks, respectively, and an unmarked
representative accounts for four.

\Needspace{4\baselineskip}
\begin{example}[$|G|=351$]\label{ex:351}
Let $G=\Z_9 \times(\F_{13} \rtimes \Z_3)$ and $w=3$. Let $\sigma(c,x,a)=(c,-x,a)$, an automorphism of order $2$. The
following lists specify the nine representatives of the $\Gamma$-orbits of a $\sigma$-invariant $(G,6,1)$
difference family with $f=11$ full and $s=2$ short base blocks.
The seven representatives of the full base blocks are
\begin{alignedblocklist}
\blockentry{$\{(0,0,0),(0,0,1),(1,0,1),(4,0,0),(4,6,1),(4,7,1)\}^{[\sigma]}$,}
\blockentry{$\{(0,0,0),(1,0,2),(3,0,0),(4,6,2),(4,7,2),(7,0,1)\}^{[\sigma]}$,}
\blockentry{$\{(0,0,0),(1,2,2),(1,11,2),(2,0,0),(7,3,1),(7,10,1)\}^{[\sigma]}$,}
\blockentry{$\{(0,0,0),(1,5,0),(2,1,0),(2,6,1),(2,9,2),(4,2,1)\}$,}
\blockentry{$\{(0,0,0),(1,1,0),(2,5,1),(4,3,1),(6,9,0),(8,6,2)\}$,}
\blockentry{$\{(0,0,0),(0,3,2),(4,5,2),(5,6,2),(7,1,2),(8,2,0)\}$,}
\blockentry{$\{(0,0,0),(0,1,2),(1,2,1),(3,7,0),(5,3,0),(8,6,0)\}$.}
\end{alignedblocklist}
The two representatives of the short base blocks are
\begin{alignedblocklist}
\blockentry{$\shortblock{(3,6,2)}{(0,0,0)}{(0,5,0)}^{[\sigma]}$,}
\blockentry{$\shortblock{(3,2,2)}{(0,0,0)}{(0,6,0)}^{[\sigma]}$.}
\end{alignedblocklist}
The full automorphism group of the resulting Steiner system is $\Gamma=G \rtimes \langle \sigma \rangle$.
\end{example}

\Needspace{4\baselineskip}
\begin{example}[$|G|=651$]\label{ex:651}
Let $G=(\F_7 \times \F_{31}) \rtimes \Z_3$ and $w=(2,5)$. We write the elements as $(x_1,x_2,a)$. Let
$\sigma(x_1,x_2,a)=(x_1,-x_2,a)$, an automorphism of order $2$. The following lists specify the twenty-nine
representatives of the $\Gamma$-orbits of a $\sigma$-invariant $(G,6,1)$
difference family with $f=7$ full and $s=44$ short base blocks.
The seven representatives of the full base blocks are
\begin{alignedblocklist}
\blockentry{$\{(0,0,0),(0,0,1),(0,3,2),(0,28,2),(1,0,0),(2,0,2)\}^{[\sigma]}$,}
\blockentry{$\{(0,0,0),(1,3,0),(1,28,0),(2,12,0),(2,19,0),(3,0,0)\}^{[\sigma]}$,}
\blockentry{$\{(0,0,1),(2,5,1),(2,26,1),(3,0,1),(6,8,1),(6,23,1)\}^{[\sigma]}$,}
\blockentry{$\{(0,1,1),(0,30,1),(2,9,1),(2,22,1),(3,6,1),(3,25,1)\}^{[\sigma]}$,}
\blockentry{$\{(0,0,0),(3,2,0),(3,15,2),(3,16,2),(3,29,0),(6,0,2)\}^{[\sigma]}$,}
\blockentry{$\{(0,0,0),(1,4,0),(1,27,0),(2,7,1),(2,24,1),(4,0,1)\}^{[\sigma]}$,}
\blockentry{$\{(0,2,2),(0,9,0),(0,22,0),(0,29,2),(4,4,1),(4,27,1)\}^{[\sigma]}$.}
\end{alignedblocklist}
The remaining twenty-two representatives are the short base blocks $S(x,y)$ for the following pairs
$\{x,y\}\subset \F_7 \times \F_{31}$.
\begin{alignedblocklist}
\blockentry{$\{(2,24),(5,5)\}$,}
\blockentry{$\{(1,2),(6,24)\}$,}
\blockentry{$\{(2,8),(5,15)\}$,}
\blockentry{$\{(1,16),(3,14)\}$,}
\blockentry{$\{(3,20),(4,28)\}$,}
\blockentry{$\{(3,16),(4,10)\}$,}
\blockentry{$\{(2,14),(4,19)\}$,}
\blockentry{$\{(2,20),(5,12)\}$,}
\blockentry{$\{(2,26),(6,5)\}$,}
\blockentry{$\{(1,6),(6,2)\}$,}
\blockentry{$\{(1,19),(6,13)\}$,}
\blockentry{$\{(2,3),(4,24)\}$,}
\blockentry{$\{(3,21),(4,26)\}$,}
\blockentry{$\{(4,16),(5,6)\}$,}
\blockentry{$\{(3,22),(6,11)\}$,}
\blockentry{$\{(0,8),(3,2)\}$,}
\blockentry{$\{(3,6),(5,14)\}$,}
\blockentry{$\{(1,30),(4,8)\}$,}
\blockentry{$\{(1,17),(4,13)\}$,}
\blockentry{$\{(1,28),(2,21)\}$,}
\blockentry{$\{(2,9),(4,2)\}$,}
\blockentry{$\{(2,30),(6,4)\}$.}
\end{alignedblocklist}
The full automorphism group of the resulting Steiner system is $\Gamma=G \rtimes \langle \sigma \rangle$.
\end{example}

\Needspace{4\baselineskip}
\begin{example}[$|G|=711$]\label{ex:711}
Let $G=\Z_3 \times(\F_{79} \rtimes \Z_3)$ and $w=23$. Let $\sigma(c,x,a)=(c,-x,a)$, an automorphism of order $2$. The
following lists specify the twenty-one representatives of the $\Gamma$-orbits of a $\sigma$-invariant $(G,6,1)$
difference family with $f=22$ full and $s=5$ short base blocks.
The eighteen representatives of the full base blocks are
\begin{alignedblocklist}
\blockentry{$\{(0,1,2),(0,19,1),(0,60,1),(0,78,2),(2,12,2),(2,67,2)\}^{[\sigma]}$,}
\blockentry{$\{(0,1,0),(0,36,2),(0,43,2),(0,78,0),(1,37,1),(1,42,1)\}^{[\sigma]}$,}
\blockentry{$\{(0,18,1),(0,61,1),(1,3,0),(1,76,0),(2,2,0),(2,77,0)\}^{[\sigma]}$,}
\blockentry{$\{(0,15,0),(0,64,0),(2,6,2),(2,38,1),(2,41,1),(2,73,2)\}^{[\sigma]}$,}
\blockentry{$\{(0,0,1),(0,0,2),(2,4,0),(2,22,2),(2,57,2),(2,75,0)\}^{[\sigma]}$,}
\blockentry{$\{(0,10,0),(0,69,0),(1,15,1),(1,64,1),(2,8,2),(2,71,2)\}^{[\sigma]}$,}
\blockentry{$\{(0,2,1),(0,77,1),(1,36,1),(1,43,1),(2,3,1),(2,76,1)\}^{[\sigma]}$,}
\blockentry{$\{(0,11,2),(0,68,2),(1,8,1),(1,71,1),(2,9,2),(2,70,2)\}^{[\sigma]}$,}
\blockentry{$\{(0,12,1),(0,67,1),(2,4,1),(2,6,0),(2,73,0),(2,75,1)\}^{[\sigma]}$,}
\blockentry{$\{(0,0,0),(0,2,2),(0,32,1),(0,47,1),(0,77,2),(2,0,1)\}^{[\sigma]}$,}
\blockentry{$\{(0,1,1),(0,15,2),(0,64,2),(0,78,1),(2,34,2),(2,45,2)\}^{[\sigma]}$,}
\blockentry{$\{(0,6,1),(0,21,2),(0,58,2),(0,73,1),(1,9,1),(1,70,1)\}^{[\sigma]}$,}
\blockentry{$\{(0,0,0),(1,0,0),(2,27,2),(2,39,1),(2,40,1),(2,52,2)\}^{[\sigma]}$,}
\blockentry{$\{(0,0,0),(0,4,2),(0,75,2),(1,0,1),(2,22,1),(2,57,1)\}^{[\sigma]}$,}
\blockentry{$\{(0,0,0),(0,5,2),(0,7,1),(1,44,1),(1,49,0),(2,39,0)\}$,}
\blockentry{$\{(0,0,0),(0,3,1),(1,51,0),(1,65,1),(1,74,2),(2,59,0)\}$,}
\blockentry{$\{(0,0,0),(0,9,2),(1,17,1),(1,73,2),(2,19,1),(2,8,2)\}$,}
\blockentry{$\{(0,0,0),(0,8,1),(1,27,1),(1,4,0),(1,55,2),(2,76,1)\}$.}
\end{alignedblocklist}
The three representatives of the short base blocks are
\begin{alignedblocklist}
\blockentry{$\shortblock{(1,36,2)}{(0,0,0)}{(0,25,0)}^{[\sigma]}$,}
\blockentry{$\shortblock{(1,2,1)}{(0,0,0)}{(0,13,2)}$,}
\blockentry{$\shortblock{(0,32,2)}{(0,0,0)}{(2,3,0)}$.}
\end{alignedblocklist}
The full automorphism group of the resulting Steiner system is $\Gamma=G \rtimes \langle \sigma \rangle$.
\end{example}

\Needspace{4\baselineskip}
\begin{example}[$|G|=741$]\label{ex:741}
Let $G=\Z_{13} \times(\F_{19} \rtimes \Z_3)$ and $w=7$. Let $\sigma(c,x,a)=(c,-x,a)$, an automorphism of order $2$.
The following lists specify the seventeen representatives of the $\Gamma$-orbits of a $\sigma$-invariant $(G,6,1)$
difference family with $f=23$ full and $s=5$ short base blocks.
The fourteen representatives of the full base blocks are
\begin{alignedblocklist}
\blockentry{$\{(0,0,0),(0,0,1),(4,0,0),(5,0,1),(8,9,0),(8,10,0)\}^{[\sigma]}$,}
\blockentry{$\{(0,0,0),(1,0,0),(3,0,0),(3,2,1),(3,17,1),(6,0,2)\}^{[\sigma]}$,}
\blockentry{$\{(0,0,0),(1,0,2),(2,6,0),(2,13,0),(3,0,1),(7,0,2)\}^{[\sigma]}$,}
\blockentry{$\{(0,0,0),(2,0,1),(4,1,1),(4,18,1),(8,5,0),(8,14,0)\}^{[\sigma]}$,}
\blockentry{$\{(0,1,0),(0,18,0),(5,5,1),(5,14,1),(9,7,0),(9,12,0)\}^{[\sigma]}$,}
\blockentry{$\{(0,0,0),(0,12,1),(1,1,1),(2,5,1),(4,17,2),(6,13,0)\}$,}
\blockentry{$\{(0,0,0),(1,3,0),(12,1,0),(3,9,2),(5,7,1),(6,15,2)\}$,}
\blockentry{$\{(0,0,0),(1,4,0),(3,8,0),(5,9,2),(8,16,0),(9,5,0)\}$,}
\blockentry{$\{(0,0,0),(1,2,1),(2,12,0),(2,8,1),(3,6,2),(9,7,0)\}$,}
\blockentry{$\{(0,0,0),(1,5,1),(11,18,1),(5,8,2),(8,7,2),(9,3,0)\}$,}
\blockentry{$\{(0,0,0),(1,11,1),(10,3,0),(2,5,0),(7,2,1),(8,13,0)\}$,}
\blockentry{$\{(0,0,0),(1,1,2),(12,18,1),(3,4,1),(6,9,0),(7,12,2)\}$,}
\blockentry{$\{(0,0,0),(1,2,2),(10,8,2),(3,7,1),(6,4,1),(8,12,0)\}$,}
\blockentry{$\{(0,0,0),(1,5,2),(3,6,0),(5,16,2),(6,18,2),(7,2,2)\}$.}
\end{alignedblocklist}
The three representatives of the short base blocks are
\begin{alignedblocklist}
\blockentry{$\shortblock{(0,2,2)}{(0,0,0)}{(0,6,1)}^{[\sigma]}$,}
\blockentry{$\shortblock{(0,11,2)}{(0,0,0)}{(3,2,0)}$,}
\blockentry{$\shortblock{(0,14,2)}{(0,0,0)}{(3,3,2)}$.}
\end{alignedblocklist}
The full automorphism group of the resulting Steiner system is $\Gamma=G \rtimes \langle \sigma \rangle$.
\end{example}

\Needspace{4\baselineskip}
\begin{example}[$|G|=861$]\label{ex:861}
Let $G=\Z_{41} \times(\F_7 \rtimes \Z_3)$ and $w=2$. Let $\theta(c,x,a)=(9c,x,a)$, an automorphism of order $4$ with
$\theta^2(c,x,a)=(-c,x,a)$. The two short base blocks are
\begin{align*}
S_1&=\{(0,0,0),(0,4,1),(0,5,2),(18,0,2),(18,4,0),(18,5,1)\},\\
S_2&=\{(0,0,0),(0,1,2),(0,5,1),(36,2,0),(36,2,2),(36,2,1)\}.
\end{align*}
The next eleven blocks are full base blocks.
\begin{align*}
E_1&=\{(0,0,0),(23,0,2),(18,3,0),(36,6,2),(0,6,1),(28,4,1)\},\\
E_2&=\{(18,1,0),(18,0,2),(23,3,0),(5,6,2),(0,6,1),(13,4,1)\},\\
B_1&=\{(2,0,0),(39,0,0),(4,4,1),(37,4,1),(0,0,1),(0,4,0)\},\\
B_2&=\{(18,0,0),(23,0,0),(16,3,1),(25,3,1),(20,5,1),(21,5,1)\},\\
B_3&=\{(1,0,0),(40,0,0),(5,3,1),(36,3,1),(9,5,0),(32,5,0)\},\\
B_4&=\{(19,0,0),(22,0,0),(7,1,2),(34,1,2),(15,2,1),(26,2,1)\},\\
B_5&=\{(13,0,0),(28,0,0),(6,6,1),(35,6,1),(0,1,1),(0,3,1)\},\\
B_6&=\{(17,0,0),(24,0,0),(11,3,0),(30,3,0),(0,4,0),(0,6,0)\},\\
B_7&=\{(3,0,0),(38,0,0),(14,2,0),(27,2,0),(0,3,0),(0,6,0)\},\\
B_8&=\{(10,0,0),(31,0,0),(12,3,2),(29,3,2),(8,6,0),(33,6,0)\},\\
U&=\{(0,0,0),(6,1,1),(21,4,0),(22,6,2),(29,4,1),(31,0,1)\}.
\end{align*}
We have $E_2=\theta^2(E_1 \setminus \{(0,0,0)\}) \cup \{(18,1,0)\}$ and $\theta^2(B_i)=B_i$ for $1 \le i \le 8$.
The following four blocks generate sixteen further full base blocks under $\theta$.
\begin{align*}
M_1&=\{(0,0,0),(1,1,1),(8,2,1),(11,2,2),(12,4,2),(21,5,2)\},\\
M_2&=\{(0,0,0),(1,0,1),(11,5,2),(27,5,0),(38,6,1),(40,4,2)\},\\
M_3&=\{(0,0,0),(1,1,0),(8,5,1),(15,3,1),(21,3,2),(30,2,1)\},\\
M_4&=\{(0,0,0),(1,1,2),(16,1,0),(17,0,2),(20,5,1),(27,5,2)\}.
\end{align*}
The blocks $S_1$, $S_2$, $E_1$, $E_2$, $B_1,\dots,B_8$, $U$, $\theta^2(U)$, and $\theta^k(M_i)$ with
$0 \le k \le 3$ and $1 \le i \le 4$ form a $(G,6,1)$ difference family with $f=28$ full and $s=2$ short base blocks.
The partial differences of the blocks in the first two lists and $\theta^2(U)$ form a $\theta$-invariant set of
$380$ elements containing every nonidentity element of both direct factors of $G$. Each of the remaining $120$
orbits of $\langle \theta \rangle$ has length $4$ and contains exactly one difference from the four blocks $M_i$.
The automorphism $\theta^2$ maps every base block other than $S_1$, $S_2$, $E_1$, and $E_2$ to a translate
of a base block, and $\theta$ does so exactly for the sixteen blocks $\theta^k(M_i)$.
The full automorphism group of the resulting Steiner system is $G$, so it is not invariant under
$G \rtimes \langle \theta \rangle$.
\end{example}

\Needspace{4\baselineskip}
\begin{example}[$|G|=981$]\label{ex:981}
Let $G=\Z_3 \times(\F_{109} \rtimes \Z_3)$ and $w=45$. Let $\theta(c,x,a)=(2c,33x,a)$, an automorphism of order $4$.
The following lists specify the sixteen representatives of the $\Gamma$-orbits of a $\theta$-invariant $(G,6,1)$
difference family with $f=30$ full and $s=8$ short base blocks.
The thirteen representatives of the full base blocks are
\begin{alignedblocklist}
\blockentry{$\{(1,0,0),(1,43,1),(1,66,1),(2,0,0),(2,2,1),(2,107,1)\}^{[\theta]}$,}
\blockentry{$\{(0,0,1),(0,0,2),(1,4,0),(1,105,0),(2,23,0),(2,86,0)\}^{[\theta]}$,}
\blockentry{$\{(0,0,0),(0,48,1),(0,61,1),(1,0,2),(2,54,2),(2,55,2)\}^{[\theta^2]}$,}
\blockentry{$\{(0,10,1),(0,99,1),(1,8,1),(1,101,1),(2,25,2),(2,84,2)\}^{[\theta^2]}$,}
\blockentry{$\{(0,1,0),(0,108,0),(1,11,1),(1,43,2),(1,66,2),(1,98,1)\}^{[\theta^2]}$,}
\blockentry{$\{(0,11,0),(0,98,0),(1,30,2),(1,37,0),(1,72,0),(1,79,2)\}^{[\theta^2]}$,}
\blockentry{$\{(0,8,0),(0,13,2),(0,96,2),(0,101,0),(1,18,2),(1,91,2)\}^{[\theta^2]}$,}
\blockentry{$\{(0,15,0),(0,34,1),(0,75,1),(0,94,0),(2,9,0),(2,100,0)\}^{[\theta^2]}$,}
\blockentry{$\{(0,25,1),(0,84,1),(1,3,2),(1,26,1),(1,83,1),(1,106,2)\}^{[\theta^2]}$,}
\blockentry{$\{(0,6,0),(0,12,2),(0,97,2),(0,103,0),(1,5,2),(1,104,2)\}^{[\theta^2]}$,}
\blockentry{$\{(0,0,0),(0,6,1),(0,72,2),(1,5,0),(1,73,2),(2,32,1)\}$,}
\blockentry{$\{(0,0,0),(0,1,1),(0,14,2),(1,95,1),(2,74,1),(2,88,2)\}$,}
\blockentry{$\{(0,0,0),(0,15,1),(1,77,2),(1,86,0),(2,5,2),(2,55,0)\}$.}
\end{alignedblocklist}
The three representatives of the short base blocks are
\begin{alignedblocklist}
\blockentry{$\shortblock{(1,21,1)}{(0,0,0)}{(0,4,0)}^{[\theta^2]}$,}
\blockentry{$\shortblock{(1,33,2)}{(0,0,0)}{(0,13,0)}^{[\theta^2]}$,}
\blockentry{$\shortblock{(0,33,2)}{(0,0,0)}{(1,15,2)}$.}
\end{alignedblocklist}
The full automorphism group of the resulting Steiner system is $\Gamma=G \rtimes \langle \theta \rangle$.
\end{example}

The remaining two groups contain the Heisenberg group $\cH$ of Section~\ref{sec:con}.

\Needspace{4\baselineskip}
\begin{example}[$|G|=621$]\label{ex:621}
For $G=\Z_{23} \times \cH$, we write the elements as $(t;x y z)$. Let $\sigma(t;x y z)=(-t;x y z)$, an automorphism of
order $2$.
The following seven full blocks and their images under $\sigma$ give fourteen full base blocks.
\begin{alignedblocklist}
\blockentry{$\{(0;000),(8;220),(13;002),(14;001),(21;202),(22;010)\}$,}
\blockentry{$\{(0;000),(9;121),(10;212),(15;002),(17;211),(22;021)\}$,}
\blockentry{$\{(0;000),(5;002),(10;101),(12;121),(17;201),(22;022)\}$,}
\blockentry{$\{(0;000),(6;221),(10;021),(14;110),(17;220),(20;210)\}$,}
\blockentry{$\{(0;000),(6;212),(10;122),(14;111),(17;011),(20;110)\}$,}
\blockentry{$\{(0;000),(6;202),(9;101),(13;110),(17;012),(20;220)\}$,}
\blockentry{$\{(0;000),(4;201),(8;120),(12;012),(16;021),(20;020)\}$.}
\end{alignedblocklist}%
Each of the next four full blocks is mapped by $\sigma$ to a translate of itself.
\begin{alignedblocklist}
\blockentry{$\{(0;000),(0;010),(1;200),(4;222),(19;222),(22;200)\}$,}
\blockentry{$\{(0;000),(0;012),(5;211),(10;220),(13;220),(18;211)\}$,}
\blockentry{$\{(2;000),(7;100),(9;020),(14;020),(16;100),(21;000)\}$,}
\blockentry{$\{(3;000),(6;120),(8;011),(15;011),(17;120),(20;000)\}$.}
\end{alignedblocklist}%
The remaining two full base blocks are
\begin{alignedblocklist}
\blockentry{$\{(0;000),(0;112),(1;201),(1;211),(2;020),(2;100)\}$,}
\blockentry{$\{(0;000),(0;001),(2;002),(2;122),(2;201),(3;002)\}$.}
\end{alignedblocklist}
The two short base blocks are
\begin{alignedblocklist}
\blockentry{$\{(0;000),(0;100),(0;200),(21;022),(21;121),(21;220)\}$,}
\blockentry{$\{(0;000),(0;121),(0;211),(2;010),(2;102),(2;220)\}$.}
\end{alignedblocklist}
These blocks form a $(G,6,1)$ difference family with $f=20$ full and $s=2$ short base blocks.
The images under $\sigma$ of the two full base blocks in the third list are not blocks of the development, so
the difference family is not $\sigma$-invariant.
The full automorphism group of the resulting Steiner system is $G$.
\end{example}

\Needspace{4\baselineskip}
\begin{example}[$|G|=891$]\label{ex:891}
For $G=\Z_{11} \times \cH \times \Z_3$, we write the elements as $(i;x y z u)$ with $i \in \Z_{11}$, $x y z \in \cH$, and
$u \in \Z_3$, and let
$\sigma(i;x y z u)=(-i;x y z u)$. The automorphism $\sigma$ has order $2$. Let $D=\{0,1,3,4,5,9\}$, the $(11,6,3)$
difference set of $\Z_{11}$
consisting of $0$ and the nonzero squares. The first twelve full blocks are $\{(d;h_d):d \in D\}$,
where the tuples $(h_0,h_1,h_3,h_4,h_5,h_9)$ are
\begin{alignedblocklist}
\blockentry{$(0000,0201,1210,2100,1102,2212)$,}
\blockentry{$(0000,2212,1202,0220,2120,0120)$,}
\blockentry{$(0000,0121,2102,2200,1000,2111)$,}
\blockentry{$(0000,2122,1001,1020,2012,1000)$,}
\blockentry{$(0000,0012,1200,0212,1101,0100)$,}
\blockentry{$(0000,1122,0120,2222,1202,1001)$,}
\blockentry{$(0000,1102,0202,0011,1220,0112)$,}
\blockentry{$(0000,0010,0021,0020,1210,2010)$,}
\blockentry{$(0000,0100,1002,2121,1122,0111)$,}
\blockentry{$(0000,2022,0102,1112,1012,2210)$,}
\blockentry{$(0000,0202,1110,2211,1120,1121)$,}
\blockentry{$(0000,0122,0001,2001,2101,2200)$.}
\end{alignedblocklist}
The next five full blocks are $(\{0\}\times T_d) \cup \{(d;0000),(-d;0000)\}$, for $1 \le d \le 5$,
where the sets $T_d$ are listed in order of $d$.
\begin{alignedblocklist}
\blockentry{$\{2121,2220,1100,1211\}$,}
\blockentry{$\{0002,0012,0102,1102\}$,}
\blockentry{$\{0110,0221,1100,1102\}$,}
\blockentry{$\{0021,0101,1222,1210\}$,}
\blockentry{$\{1001,2011,0220,0212\}$.}
\end{alignedblocklist}
Each of these five blocks is fixed by $\sigma$ and accounts for one base block. The two short base blocks are
\begin{alignedblocklist}
\blockentry{$\{(0;0000),(0;1001),(0;2002),(0;2110),(0;0121),(0;1102)\}^{[\sigma]}$,}
\blockentry{$\{(0;0000),(0;0102),(0;0201),(0;1002),(0;1101),(0;1200)\}^{[\sigma]}$.}
\end{alignedblocklist}%
The seventeen full blocks and the two short blocks represent the $\Gamma$-orbits of a $\sigma$-invariant $(G,6,1)$
difference family
with $f=29$ full and $s=2$ short base blocks.
The full automorphism group of the resulting Steiner system is $\Gamma=G \rtimes \langle \sigma \rangle$.
\end{example}

\subsection{\texorpdfstring{$(G,Q,6,1)$ difference families with $|Q|=5$}{(G,Q,6,1) difference families with |Q|=5}}\label{app:blocks-1r}

We first treat the groups $\Z_5 \times(\F_q \rtimes \Z_3)$, with $Q=\{(c,0,0):c \in \Z_5\}$.

\Needspace{4\baselineskip}
\begin{example}[$|G|=195$]\label{ex:195}
Let $G=\Z_5 \times(\F_{13} \rtimes \Z_3)$ and $w=3$. A $(G,Q,6,1)$ difference family with $f=6$ full and $s=1$ short base block
consists of the six full base blocks
\begin{alignedblocklist}
\blockentry{$\{(0,0,0),(0,6,2),(1,8,1),(2,10,1),(4,0,1),(4,7,1)\}$,}
\blockentry{$\{(0,0,0),(0,7,0),(1,3,2),(2,9,1),(3,8,1),(3,11,2)\}$,}
\blockentry{$\{(0,0,0),(0,9,2),(2,3,1),(3,7,2),(4,10,2),(4,11,2)\}$,}
\blockentry{$\{(0,0,0),(1,1,2),(1,7,1),(1,11,2),(3,9,1),(4,1,1)\}$,}
\blockentry{$\{(0,0,0),(1,10,2),(2,4,1),(2,10,0),(3,0,1),(3,11,1)\}$,}
\blockentry{$\{(0,0,0),(2,1,2),(2,3,0),(2,4,0),(2,8,1),(3,5,0)\}$,}
\end{alignedblocklist}
and the short base block
\begin{alignedblocklist}
\blockentry{$\{(0,0,0),(1,7,2),(0,0,1),(1,8,0),(0,0,2),(1,11,1)\}$.}
\end{alignedblocklist}
The full automorphism group of the resulting Steiner system is $G$.
\end{example}

\Needspace{4\baselineskip}
\begin{example}[$|G|=285$]\label{ex:285}
Let $G=\Z_5 \times(\F_{19} \rtimes \Z_3)$ and $w=7$. A $(G,Q,6,1)$ difference family with $f=8$ full and $s=4$ short base blocks
consists of the eight full base blocks
\begin{alignedblocklist}
\blockentry{$\{(2,0,0),(2,0,1),(0,10,0),(0,9,0),(3,7,2),(3,12,2)\}$,}
\blockentry{$\{(1,0,0),(4,0,1),(2,18,2),(2,1,2),(3,3,0),(3,16,0)\}$,}
\blockentry{$\{(4,0,0),(0,0,1),(1,10,2),(1,9,2),(2,3,1),(2,16,1)\}$,}
\blockentry{$\{(4,1,0),(4,18,0),(3,14,1),(3,5,1),(3,4,0),(3,15,0)\}$,}
\blockentry{$\{(1,0,0),(0,1,0),(2,2,0),(3,8,0),(4,15,1),(0,16,1)\}$,}
\blockentry{$\{(1,0,0),(0,18,0),(2,17,0),(3,11,0),(4,4,1),(0,3,1)\}$,}
\blockentry{$\{(4,0,0),(1,2,0),(0,9,0),(3,2,1),(3,10,2),(4,16,2)\}$,}
\blockentry{$\{(2,0,0),(4,17,0),(3,10,0),(3,17,1),(1,9,2),(2,3,2)\}$,}
\end{alignedblocklist}
and the four short base blocks
\begin{alignedblocklist}
\blockentry{$\{(4,1,0),(1,5,0),(4,7,1),(1,16,1),(4,11,2),(1,17,2)\}$,}
\blockentry{$\{(4,18,0),(1,14,0),(4,12,1),(1,3,1),(4,8,2),(1,2,2)\}$,}
\blockentry{$\{(1,4,0),(4,10,0),(1,9,1),(4,13,1),(1,6,2),(4,15,2)\}$,}
\blockentry{$\{(1,15,0),(4,9,0),(1,10,1),(4,6,1),(1,13,2),(4,4,2)\}$.}
\end{alignedblocklist}
The full automorphism group of the resulting Steiner system is $G$.
\end{example}

\Needspace{4\baselineskip}
\begin{example}[$|G|=375$]\label{ex:375}
Let $G=\Z_5 \times(\F_{25} \rtimes \Z_3)$ with $\F_{25}=\F_5(\lambda)$, $\lambda^2+\lambda+1=0$, and $w=\lambda$. Let
$\sigma(c,x,a)=(c,-x,a)$, an automorphism of order $2$.
The following lists specify the eleven representatives of the $\Gamma$-orbits of a $\sigma$-invariant $(G,Q,6,1)$
difference family
with $f=11$ full and $s=4$ short base blocks.
The eight representatives of the full base blocks are
\begin{alignedblocklist}
\blockentry{$\{(0,0,1),(0,0,2),(3,2+\lambda,2),(3,3+4 \lambda,2),(4,3+\lambda,0),(4,2+4 \lambda,0)\}^{[\sigma]}$,}
\blockentry{$\{(0,0,0),(1,4,2),(1,1,2),(2,4 \lambda,2),(2,\lambda,2),(4,0,2)\}^{[\sigma]}$,}
\blockentry{$\{(0,0,0),(1,1+3 \lambda,2),(1,4+2 \lambda,2),(2,2+\lambda,1),(2,3+4 \lambda,1),(3,0,2)\}^{[\sigma]}$,}
\blockentry{$\{(0,0,0),(2,0,2),(3,2 \lambda,2),(3,3 \lambda,2),(4,3+\lambda,2),(4,2+4 \lambda,2)\}^{[\sigma]}$,}
\blockentry{$\{(0,0,0),(1,0,2),(2,4+3 \lambda,2),(2,1+2 \lambda,2),(3,3,2),(3,2,2)\}^{[\sigma]}$,}
\blockentry{$\{(0,0,0),(0,1+2 \lambda,1),(1,4+4 \lambda,1),(2,1+\lambda,2),(3,2+4 \lambda,0),(4,2+2 \lambda,2)\}$,}
\blockentry{$\{(0,0,0),(0,3+4 \lambda,1),(1,4+4 \lambda,0),(3,2+3 \lambda,2),(3,3+\lambda,1),(4,4+3 \lambda,2)\}$,}
\blockentry{$\{(0,0,0),(0,1+3 \lambda,1),(0,1,2),(1,4 \lambda,0),(2,2+4 \lambda,2),(3,2+2 \lambda,1)\}$.}
\end{alignedblocklist}
The three representatives of the short base blocks are
\begin{alignedblocklist}
\blockentry{$\shortblock{(0,2+\lambda,2)}{(0,0,0)}{(0,2,0)}^{[\sigma]}$,}
\blockentry{$\shortblock{(0,1+3 \lambda,2)}{(0,0,0)}{(0,1,0)}^{[\sigma]}$,}
\blockentry{$\shortblock{(0,1,1)}{(0,0,0)}{(2,3,1)}$.}
\end{alignedblocklist}
The full automorphism group of the resulting Steiner system is $\Gamma=G \rtimes \langle \sigma \rangle$.
\end{example}

\Needspace{4\baselineskip}
\begin{example}[$|G|=465$]\label{ex:465}
Let $G=\Z_5 \times(\F_{31} \rtimes \Z_3)$ and $w=5$. Let $\sigma(c,x,a)=(c,-x,a)$, an automorphism of order $2$. The
following lists specify the thirteen representatives of the $\Gamma$-orbits of a $\sigma$-invariant $(G,Q,6,1)$
difference family with $f=14$ full and $s=4$ short base blocks.
The ten representatives of the full base blocks are
\begin{alignedblocklist}
\blockentry{$\{(0,12,0),(0,19,0),(1,3,2),(1,28,2),(2,5,2),(2,26,2)\}^{[\sigma]}$,}
\blockentry{$\{(0,0,0),(1,3,1),(1,28,1),(2,0,2),(3,6,2),(3,25,2)\}^{[\sigma]}$,}
\blockentry{$\{(0,0,0),(0,0,2),(2,3,0),(2,28,0),(3,9,2),(3,22,2)\}^{[\sigma]}$,}
\blockentry{$\{(0,0,0),(2,2,2),(2,29,2),(4,0,1),(4,12,2),(4,19,2)\}^{[\sigma]}$,}
\blockentry{$\{(0,0,1),(1,9,1),(1,22,1),(2,0,2),(3,7,2),(3,24,2)\}^{[\sigma]}$,}
\blockentry{$\{(0,0,0),(1,0,1),(2,4,1),(2,27,1),(4,7,1),(4,24,1)\}^{[\sigma]}$,}
\blockentry{$\{(0,0,0),(1,1,1),(1,28,2),(2,25,2),(2,9,1),(4,2,2)\}$,}
\blockentry{$\{(0,0,0),(1,18,0),(1,9,1),(2,1,2),(4,3,0),(4,5,1)\}$,}
\blockentry{$\{(0,0,0),(0,28,2),(1,24,2),(1,4,1),(2,3,2),(4,2,0)\}$,}
\blockentry{$\{(0,0,0),(1,13,2),(1,15,1),(3,3,1),(4,1,2),(4,9,1)\}$.}
\end{alignedblocklist}
The three representatives of the short base blocks are
\begin{alignedblocklist}
\blockentry{$\shortblock{(0,4,2)}{(0,0,0)}{(0,6,2)}^{[\sigma]}$,}
\blockentry{$\shortblock{(0,5,1)}{(0,0,0)}{(0,8,1)}^{[\sigma]}$,}
\blockentry{$\shortblock{(0,5,2)}{(0,0,0)}{(1,7,1)}$.}
\end{alignedblocklist}
The full automorphism group of the resulting Steiner system is $\Gamma=G \rtimes \langle \sigma \rangle$.
\end{example}

\Needspace{4\baselineskip}
\begin{example}[$|G|=555$]\label{ex:555}
Let $G=\Z_5 \times(\F_{37} \rtimes \Z_3)$ and $w=10$. Let $\theta(c,x,a)=(-c,6x,a)$, an automorphism of order $4$. The
following lists specify the nine representatives of the $\Gamma$-orbits of a $\theta$-invariant $(G,Q,6,1)$
difference family with $f=15$ full and $s=10$ short base blocks.
The six representatives of the full base blocks are
\begin{alignedblocklist}
\blockentry{$\{(0,0,0),(0,0,1),(2,2,1),(2,35,1),(3,12,1),(3,25,1)\}^{[\theta]}$,}
\blockentry{$\{(0,0,1),(1,0,2),(3,7,1),(3,30,1),(4,5,0),(4,32,0)\}^{[\theta^2]}$,}
\blockentry{$\{(0,1,0),(0,36,0),(2,10,0),(2,27,0),(4,18,1),(4,19,1)\}^{[\theta^2]}$,}
\blockentry{$\{(0,0,0),(1,8,0),(1,29,0),(2,0,1),(4,2,2),(4,35,2)\}^{[\theta^2]}$,}
\blockentry{$\{(0,0,0),(0,26,1),(2,13,1),(2,3,2),(3,9,2),(4,4,0)\}$,}
\blockentry{$\{(0,0,0),(1,5,0),(2,1,1),(3,4,0),(4,10,1),(4,19,0)\}$.}
\end{alignedblocklist}
The three representatives of the short base blocks are
\begin{alignedblocklist}
\blockentry{$\shortblock{(0,19,1)}{(0,0,0)}{(0,4,0)}^{[\theta^2]}$,}
\blockentry{$\shortblock{(0,1,2)}{(0,0,0)}{(1,12,0)}$,}
\blockentry{$\shortblock{(0,5,1)}{(0,0,0)}{(1,6,2)}$.}
\end{alignedblocklist}
The full automorphism group of the resulting Steiner system is $\Gamma=G \rtimes \langle \theta \rangle$.
\end{example}

\Needspace{4\baselineskip}
\begin{example}[$|G|=645$]\label{ex:645}
Let $G=\Z_5 \times(\F_{43} \rtimes \Z_3)$ and $w=6$. Let $\sigma(c,x,a)=(c,-x,a)$, an automorphism of order $2$. The
following lists specify the seventeen representatives of the $\Gamma$-orbits of a $\sigma$-invariant $(G,Q,6,1)$
difference family with $f=20$ full and $s=4$ short base blocks.
The fourteen representatives of the full base blocks are
\begin{alignedblocklist}
\blockentry{$\{(0,0,0),(0,0,2),(1,18,2),(1,25,2),(3,9,0),(3,34,0)\}^{[\sigma]}$,}
\blockentry{$\{(0,10,2),(0,33,2),(1,4,1),(1,39,1),(3,6,1),(3,37,1)\}^{[\sigma]}$,}
\blockentry{$\{(0,0,0),(2,20,0),(2,23,0),(3,0,1),(4,2,1),(4,41,1)\}^{[\sigma]}$,}
\blockentry{$\{(0,2,0),(0,17,2),(0,26,2),(0,41,0),(4,4,0),(4,39,0)\}^{[\sigma]}$,}
\blockentry{$\{(0,0,0),(1,0,1),(3,8,0),(3,35,0),(4,19,0),(4,24,0)\}^{[\sigma]}$,}
\blockentry{$\{(0,1,1),(0,42,1),(2,9,2),(2,34,2),(4,3,0),(4,40,0)\}^{[\sigma]}$,}
\blockentry{$\{(0,0,0),(0,3,2),(0,40,2),(2,0,1),(2,2,2),(2,41,2)\}^{[\sigma]}$,}
\blockentry{$\{(0,0,0),(0,1,2),(0,42,2),(2,8,2),(2,35,2),(4,0,1)\}^{[\sigma]}$,}
\blockentry{$\{(0,0,0),(1,5,1),(2,25,0),(3,24,1),(4,41,2),(4,8,0)\}$,}
\blockentry{$\{(0,0,0),(0,2,2),(1,21,1),(2,4,1),(3,36,1),(4,9,2)\}$,}
\blockentry{$\{(0,0,0),(1,6,1),(2,15,0),(3,2,0),(4,39,2),(4,5,0)\}$,}
\blockentry{$\{(0,0,0),(0,3,1),(1,18,0),(1,5,2),(4,17,1),(4,26,2)\}$,}
\blockentry{$\{(0,0,0),(0,36,2),(1,23,0),(1,3,2),(3,1,2),(4,14,1)\}$,}
\blockentry{$\{(0,0,0),(0,29,2),(1,7,0),(2,11,2),(4,33,1),(4,5,2)\}$.}
\end{alignedblocklist}
The three representatives of the short base blocks are
\begin{alignedblocklist}
\blockentry{$\shortblock{(0,18,2)}{(0,0,0)}{(0,5,1)}^{[\sigma]}$,}
\blockentry{$\shortblock{(0,6,2)}{(0,0,0)}{(0,16,1)}^{[\sigma]}$,}
\blockentry{$\shortblock{(0,10,1)}{(0,0,0)}{(1,4,0)}$.}
\end{alignedblocklist}
The full automorphism group of the resulting Steiner system is $\Gamma=G \rtimes \langle \sigma \rangle$.
\end{example}

\Needspace{4\baselineskip}
\begin{example}[$|G|=735$]\label{ex:735}
Let $G=\Z_5 \times(\F_{49} \rtimes \Z_3)$ with $\F_{49}=\F_7(i)$, $i^2=-1$, and $w=2$. Let $\theta(c,x,a)=(-c,i x,a)$,
an automorphism of order $4$. The following lists specify the eleven representatives of the $\Gamma$-orbits of a
$\theta$-invariant $(G,Q,6,1)$
difference family with $f=21$ full and $s=10$ short base blocks.
The eight representatives of the full base blocks are
\begin{alignedblocklist}
\blockentry{$\{(0,0,0),(0,0,1),(1,3+i,1),(1,4+6i,1),(4,6+3i,1),(4,1+4i,1)\}^{[\theta]}$,}
\blockentry{$\{(0,0,0),(1,2+i,1),(1,5+6i,1),(2,0,2),(4,1+i,2),(4,6+6i,2)\}^{[\theta^2]}$,}
\blockentry{$\{(0,1+i,0),(0,6+6i,0),(3,4+5i,1),(3,3+2i,1),(4,5+i,2),(4,2+6i,2)\}^{[\theta^2]}$,}
\blockentry{$\{(0,0,0),(1,0,1),(2,5+i,1),(2,2+6i,1),(4,3,1),(4,4,1)\}^{[\theta^2]}$,}
\blockentry{$\{(0,6+3i,2),(0,1+i,1),(0,1+4i,2),(0,6+6i,1),(1,6,1),(1,1,1)\}^{[\theta^2]}$,}
\blockentry{$\{(0,0,0),(0,4+2i,2),(1,2+4i,1),(1,6,2),(3,5i,1),(4,5+6i,0)\}$,}
\blockentry{$\{(0,0,0),(0,5+4i,1),(1,3,1),(2,6+4i,1),(3,6i,2),(4,2i,0)\}$,}
\blockentry{$\{(0,0,0),(0,3+3i,1),(1,3+5i,1),(2,1,1),(3,4i,1),(4,2+2i,2)\}$.}
\end{alignedblocklist}
The three representatives of the short base blocks are
\begin{alignedblocklist}
\blockentry{$\shortblock{(0,1,1)}{(0,0,0)}{(0,2,2)}^{[\theta^2]}$,}
\blockentry{$\shortblock{(0,2+i,1)}{(0,0,0)}{(2,3,2)}$,}
\blockentry{$\shortblock{(0,4+i,1)}{(0,0,0)}{(3,1,0)}$.}
\end{alignedblocklist}
The full automorphism group of the resulting Steiner system is $\Gamma=G \rtimes \langle \theta \rangle$.
\end{example}

\Needspace{4\baselineskip}
\begin{example}[$|G|=915$]\label{ex:915}
Let $G=\Z_5 \times(\F_{61} \rtimes \Z_3)$ and $w=13$. Let $\theta(c,x,a)=(-c,11x,a)$, an automorphism of order $4$.
The following lists specify the thirteen representatives of the $\Gamma$-orbits of a $\theta$-invariant $(G,Q,6,1)$
difference family with $f=27$ full and $s=10$ short base blocks.
The ten representatives of the full base blocks are
\begin{alignedblocklist}
\blockentry{$\{(0,0,0),(0,0,1),(1,16,2),(1,45,2),(4,7,2),(4,54,2)\}^{[\theta]}$,}
\blockentry{$\{(0,1,0),(0,60,0),(2,17,1),(2,44,1),(3,9,1),(3,52,1)\}^{[\theta^2]}$,}
\blockentry{$\{(0,0,1),(1,0,2),(2,29,0),(2,32,0),(3,3,2),(3,58,2)\}^{[\theta^2]}$,}
\blockentry{$\{(0,0,0),(0,12,2),(0,49,2),(1,3,0),(1,58,0),(3,0,2)\}^{[\theta^2]}$,}
\blockentry{$\{(0,2,2),(0,20,0),(0,41,0),(0,59,2),(2,27,2),(2,34,2)\}^{[\theta^2]}$,}
\blockentry{$\{(0,11,2),(0,50,2),(1,12,0),(1,49,0),(3,4,2),(3,57,2)\}^{[\theta^2]}$,}
\blockentry{$\{(0,0,0),(2,4,0),(3,27,1),(3,9,0),(4,1,0),(4,17,1)\}$,}
\blockentry{$\{(0,0,0),(1,40,0),(1,7,1),(2,23,1),(3,4,2),(4,54,1)\}$,}
\blockentry{$\{(0,0,0),(2,56,1),(3,4,1),(3,5,2),(4,12,2),(4,45,0)\}$,}
\blockentry{$\{(0,0,0),(1,1,2),(2,40,1),(2,46,0),(3,37,1),(4,43,1)\}$.}
\end{alignedblocklist}
The three representatives of the short base blocks are
\begin{alignedblocklist}
\blockentry{$\shortblock{(0,17,2)}{(0,0,0)}{(0,24,1)}^{[\theta^2]}$,}
\blockentry{$\shortblock{(0,17,1)}{(0,0,0)}{(2,15,2)}$,}
\blockentry{$\shortblock{(0,16,2)}{(0,0,0)}{(1,3,2)}$.}
\end{alignedblocklist}
The full automorphism group of the resulting Steiner system is $\Gamma=G \rtimes \langle \theta \rangle$.
\end{example}

Next, we treat the groups $A \times(R \rtimes \Z_3)$ with larger $A$ or with $R=\F_{25}$ and $Q \le R$.

\Needspace{4\baselineskip}
\begin{example}[$|G|=315$]\label{ex:315}
Let $G=\Z_{15} \times(\F_7 \rtimes \Z_3)$, $w=2$, and $Q=\{(3j,0,0):j \in \Z_5\}$. Let $\sigma(c,x,a)=(11c+5a,-x,a)$, an
automorphism of order $2$. The following lists specify the nine representatives of the $\Gamma$-orbits of a
$\sigma$-invariant $(G,Q,6,1)$
difference family with $f=9$ full and $s=4$ short base blocks.
The seven representatives of the full base blocks are
\begin{alignedblocklist}
\blockentry{$\{(0,0,0),(1,2,1),(1,5,1),(2,3,1),(5,0,2),(12,4,1)\}^{[\sigma]}$,}
\blockentry{$\{(0,0,0),(2,0,1),(4,0,1),(4,3,2),(9,4,2),(12,0,1)\}^{[\sigma]}$,}
\blockentry{$\{(0,0,0),(1,0,1),(1,4,2),(6,3,2),(8,2,2),(8,5,2)\}^{[\sigma]}$,}
\blockentry{$\{(0,2,0),(0,5,0),(2,0,2),(3,1,1),(4,0,1),(8,6,1)\}^{[\sigma]}$,}
\blockentry{$\{(0,0,0),(0,3,1),(2,1,1),(5,4,1),(8,0,2),(12,6,1)\}^{[\sigma]}$,}
\blockentry{$\{(0,0,0),(1,1,1),(12,1,1),(3,6,0),(8,6,1),(9,0,2)\}$,}
\blockentry{$\{(0,0,0),(1,5,2),(12,3,0),(2,4,2),(6,2,0),(9,3,2)\}$.}
\end{alignedblocklist}
The two representatives of the short base blocks are
\begin{alignedblocklist}
\blockentry{$\shortblock{(5,3,1)}{(0,0,0)}{(1,0,2)}$,}
\blockentry{$\shortblock{(5,2,2)}{(0,0,0)}{(4,1,2)}$.}
\end{alignedblocklist}
The full automorphism group of the resulting Steiner system is $\Gamma=G \rtimes \langle \sigma \rangle$.
\end{example}

\Needspace{4\baselineskip}
\begin{example}[$|G|=525$]\label{ex:525}
Let $G=\Z_{25} \times(\F_7 \rtimes \Z_3)$, $w=2$, and $Q=\{(5j,0,0):j \in \Z_5\}$. Let $\theta(c,x,a)=(7c,-x,a)$, an
automorphism of order $4$. The following lists specify the eight representatives of the $\Gamma$-orbits of a
$\theta$-invariant $(G,Q,6,1)$
difference family with $f=17$ full and $s=1$ short base blocks.
The seven representatives of the full base blocks are
\begin{alignedblocklist}
\blockentry{$\{(0,1,1),(0,6,1),(3,5,2),(4,2,2),(21,2,2),(22,5,2)\}^{[\theta]}$,}
\blockentry{$\{(0,1,2),(0,6,2),(2,6,0),(11,1,0),(14,1,0),(23,6,0)\}^{[\theta]}$,}
\blockentry{$\{(0,0,0),(0,0,1),(6,1,0),(8,6,0),(17,6,0),(19,1,0)\}^{[\theta]}$,}
\blockentry{$\{(0,0,0),(0,2,1),(1,2,0),(9,3,2),(16,3,2),(24,2,0)\}^{[\theta^2]}$,}
\blockentry{$\{(0,0,0),(12,6,0),(19,1,1),(2,1,2),(3,2,0),(5,3,0)\}$,}
\blockentry{$\{(0,0,0),(13,0,2),(16,2,1),(3,3,2),(5,1,1),(6,2,0)\}$,}
\blockentry{$\{(0,0,0),(13,6,2),(3,3,0),(5,1,2),(7,3,1),(8,5,2)\}$.}
\end{alignedblocklist}
The representative of the short base blocks is
\begin{alignedblocklist}
\blockentry{$\shortblock{(0,1,1)}{(0,0,0)}{(0,2,2)}^{[\theta]}$.}
\end{alignedblocklist}
The full automorphism group of the resulting Steiner system is $\Gamma=G \rtimes \langle \theta \rangle$.
\end{example}

\Needspace{4\baselineskip}
\begin{example}[$|G|=585$]\label{ex:585}
Let $G=\Z_{15} \times(\F_{13} \rtimes \Z_3)$, $w=3$, and $Q=\{(3j,0,0):j \in \Z_5\}$. Let $\theta(c,x,a)=(2c,5x,a)$, an
automorphism of order $4$. The following lists specify the ten representatives of the $\Gamma$-orbits of a
$\theta$-invariant $(G,Q,6,1)$
difference family with $f=18$ full and $s=4$ short base blocks.
The eight representatives of the full base blocks are
\begin{alignedblocklist}
\blockentry{$\{(5,0,0),(5,6,2),(5,7,2),(10,0,0),(10,4,2),(10,9,2)\}^{[\theta]}$,}
\blockentry{$\{(0,0,0),(0,0,1),(1,11,2),(2,3,2),(4,2,2),(8,10,2)\}^{[\theta]}$,}
\blockentry{$\{(0,0,0),(1,5,2),(4,8,2),(5,0,1),(5,1,2),(5,12,2)\}^{[\theta^2]}$,}
\blockentry{$\{(0,1,1),(0,12,1),(7,8,0),(7,9,2),(13,4,2),(13,5,0)\}^{[\theta^2]}$,}
\blockentry{$\{(1,4,1),(3,4,1),(4,9,1),(6,3,2),(9,10,2),(12,9,1)\}^{[\theta^2]}$,}
\blockentry{$\{(1,9,2),(3,1,0),(4,4,2),(7,4,0),(12,12,0),(13,9,0)\}^{[\theta^2]}$,}
\blockentry{$\{(0,0,0),(1,0,2),(3,11,1),(4,6,0),(7,2,1),(8,5,1)\}$,}
\blockentry{$\{(0,0,0),(3,4,2),(4,9,0),(5,5,2),(6,9,1),(7,1,2)\}$.}
\end{alignedblocklist}
The two representatives of the short base blocks are
\begin{alignedblocklist}
\blockentry{$\shortblock{(5,6,2)}{(0,0,0)}{(3,5,0)}^{[\theta^2]}$,}
\blockentry{$\shortblock{(5,6,1)}{(0,0,0)}{(3,7,0)}^{[\theta^2]}$.}
\end{alignedblocklist}
The full automorphism group of the resulting Steiner system is $\Gamma=G \rtimes \langle \theta \rangle$.
\end{example}

\Needspace{4\baselineskip}
\begin{example}[$|G|=945$]\label{ex:945}
Let $G=(\Z_5 \times \Z_3^2) \times(\F_7 \rtimes \Z_3)$, $w=2$, and $Q=\{(c,0,0,0,0):c \in \Z_5\}$. We write the elements as
$(c,u,v,x,a)$ with $(c,u,v) \in \Z_5 \times \Z_3^2$. Let $\theta(c,u,v,x,a)=(2c,-v,u,-x,a)$, an automorphism of order
$4$. The following lists specify the fifteen representatives of the $\Gamma$-orbits of a $\theta$-invariant
$(G,Q,6,1)$
difference family with $f=26$ full and $s=16$ short base blocks.
The eleven representatives of the full base blocks are
\begin{alignedblocklist}
\blockentry{$\{(0,0,0,1,1),(0,0,0,6,1),(1,1,0,3,0),(2,0,1,4,0),(3,0,2,4,0),(4,2,0,3,0)\}^{[\theta]}$,}
\blockentry{$\{(0,0,0,1,2),(0,0,0,6,2),(1,1,2,5,2),(2,1,1,2,2),(3,2,2,2,2),(4,2,1,5,2)\}^{[\theta]}$,}
\blockentry{$\{(0,0,0,1,0),(0,0,0,6,0),(1,1,1,6,1),(2,2,1,1,1),(3,1,2,1,1),(4,2,2,6,1)\}^{[\theta]}$,}
\blockentry{$\{(0,0,0,0,0),(0,0,0,0,1),(0,1,1,3,0),(0,1,2,4,0),(0,2,1,4,0),(0,2,2,3,0)\}^{[\theta]}$,}
\blockentry{$\{(0,0,0,0,0),(0,0,0,2,2),(2,1,2,6,0),(2,2,0,1,1),(3,1,0,1,1),(3,2,1,6,0)\}^{[\theta^2]}$,}
\blockentry{$\{(0,0,0,0,0),(0,0,0,2,1),(1,0,2,3,1),(1,2,0,6,1),(4,0,1,3,1),(4,1,0,6,1)\}^{[\theta^2]}$,}
\blockentry{$\{(0,0,0,0,0),(0,0,0,1,1),(0,0,1,5,1),(0,0,2,5,1),(2,2,2,0,1),(3,1,1,0,1)\}^{[\theta^2]}$,}
\blockentry{$\{(0,0,0,0,0),(0,1,0,3,0),(1,0,1,5,2),(2,1,2,0,1),(3,2,1,4,2),(4,2,1,1,1)\}$,}
\blockentry{$\{(0,0,0,0,0),(0,1,0,5,2),(1,2,0,1,1),(2,0,2,0,1),(3,0,0,2,0),(4,2,0,3,2)\}$,}
\blockentry{$\{(0,0,0,0,0),(0,0,1,6,1),(1,1,2,1,2),(2,1,2,5,2),(4,0,2,0,2),(4,2,0,2,0)\}$,}
\blockentry{$\{(0,0,0,0,0),(0,1,2,1,0),(1,0,0,6,2),(2,1,0,1,2),(3,1,0,6,1),(4,2,1,0,1)\}$.}
\end{alignedblocklist}
The four representatives of the short base blocks are
\begin{alignedblocklist}
\blockentry{$\shortblock{(0,0,1,0,1)}{(0,0,0,0,0)}{(2,0,0,4,0)}$,}
\blockentry{$\shortblock{(0,1,1,1,1)}{(0,0,0,0,0)}{(1,0,0,4,1)}$,}
\blockentry{$\shortblock{(0,1,1,0,1)}{(0,0,0,0,0)}{(4,0,0,3,1)}$,}
\blockentry{$\shortblock{(0,0,1,1,1)}{(0,0,0,0,0)}{(3,0,0,0,2)}$.}
\end{alignedblocklist}
The full automorphism group of the resulting Steiner system is $\Gamma=G \rtimes \langle \theta \rangle$.
\end{example}

\Needspace{4\baselineskip}
\begin{example}[$|G|=975$]\label{ex:975}
Let $G=\Z_{13} \times(\F_{25} \rtimes \Z_3)$ with $\F_{25}=\F_5(\lambda)$, $\lambda^2+\lambda+1=0$,
$w=\lambda$, and $Q=\{(0,r,0):r \in \F_5\}$.
Let $\theta(c,x,a)=(-c,2x,a)$, an automorphism of order $4$. The following lists specify the fourteen
representatives of the $\Gamma$-orbits of a $\theta$-invariant $(G,Q,6,1)$
difference family with $f=29$ full and $s=10$ short base blocks.
The eleven representatives of the full base blocks are
\begin{alignedblocklist}
\blockentry{$\{(1,3+\lambda,2),(1,2+4 \lambda,2),(5,0,2),(8,0,2),(12,4+3 \lambda,2),(12,1+2 \lambda,2)\}^{[\theta]}$,}
\blockentry{$\{(2,0,0),(6,4+3 \lambda,1),(6,1+2 \lambda,1),(7,3+\lambda,1),(7,2+4 \lambda,1),(11,0,0)\}^{[\theta]}$,}
\blockentry{$\{(2,4,2),(2,1,2),(6,0,0),(7,0,0),(11,3,2),(11,2,2)\}^{[\theta]}$,}
\blockentry{$\{(1,0,0),(3,0,1),(4,0,2),(9,0,2),(10,0,1),(12,0,0)\}^{[\theta]}$,}
\blockentry{$\{(0,0,0),(0,0,1),(2,4,1),(2,1,1),(11,3,1),(11,2,1)\}^{[\theta]}$,}
\blockentry{$\{(0,0,0),(12,1,0),(4,2+3 \lambda,0),(5,4,1),(6,3+2 \lambda,1),(9,2 \lambda,2)\}$,}
\blockentry{$\{(0,0,0),(1,1+3 \lambda,1),(12,\lambda,1),(2,3+\lambda,0),(3,1,2),(6,3+3 \lambda,2)\}$,}
\blockentry{$\{(0,0,0),(1,4+4 \lambda,1),(2,3+3 \lambda,1),(3,2,2),(5,\lambda,0),(8,4,0)\}$,}
\blockentry{$\{(0,0,0),(1,4+4 \lambda,2),(12,3,1),(4,1,1),(6,4+3 \lambda,0),(9,3+\lambda,2)\}$,}
\blockentry{$\{(0,0,0),(1,2+2 \lambda,0),(2,\lambda,1),(3,2,0),(6,4+\lambda,0),(8,3+\lambda,2)\}$,}
\blockentry{$\{(0,0,0),(10,\lambda,0),(4,4,0),(6,2,0),(8,1+3 \lambda,1),(9,4 \lambda,1)\}$.}
\end{alignedblocklist}
The three representatives of the short base blocks are
\begin{alignedblocklist}
\blockentry{$\shortblock{(0,2 \lambda,2)}{(0,0,0)}{(0,3+\lambda,0)}^{[\theta^2]}$,}
\blockentry{$\shortblock{(0,2+4 \lambda,1)}{(0,0,0)}{(3,3 \lambda,2)}$,}
\blockentry{$\shortblock{(0,4,2)}{(0,0,0)}{(7,2,2)}$.}
\end{alignedblocklist}
The full automorphism group of the resulting Steiner system is $\Gamma=G \rtimes \langle \theta \rangle$.
\end{example}

In the next two examples, we use the automorphisms $\mu(c,x,a)=(c,w x,a)$ of order $3$ and
$\sigma(c,x,a)=(-c,x,a)$ of order $2$.

\Needspace{4\baselineskip}
\begin{example}[$|G|=825$]\label{ex:825}
Let $G=\Z_{11} \times(\F_{25} \rtimes \Z_3)$ with $\F_{25}=\F_5(\lambda)$, $\lambda^2+\lambda+1=0$, $w=\lambda$, and
$Q=\{(0,r,0):r \in \F_5\}$. With $D$ as in Example~\ref{ex:891},
let $B_1,\dots,B_4$ be the blocks $\{(d,x_d,a_d):d \in D\}$ specified by the following four tuples
of pairs $(x_d,a_d)$ in increasing order of $d$.
\begin{alignedblocklist}
\blockentry{$((0,0),(3+2 \lambda,1),(2 \lambda,1),(3+\lambda,1),(1,2),(3 \lambda,2))$,}
\blockentry{$((0,0),(4 \lambda,2),(1+3 \lambda,1),(2+4 \lambda,1),(1+2 \lambda,2),(1+\lambda,0))$,}
\blockentry{$((0,0),(3 \lambda,1),(3+2 \lambda,1),(3,1),(1+3 \lambda,2),(\lambda,1))$,}
\blockentry{$((0,0),(1+3 \lambda,1),(3+4 \lambda,0),(3 \lambda,0),(1+4 \lambda,1),(2+3 \lambda,0))$.}
\end{alignedblocklist}
For $1 \le d \le 5$, let $C_d=(\{0\}\times T_d) \cup \{(d,0,0),(-d,0,0)\}$, where the sets $T_d$ are listed in order of $d$.
\begin{alignedblocklist}
\blockentry{$\{(0,1),(1+2 \lambda,0),(3+2 \lambda,1),(4+\lambda,2)\}$,}
\blockentry{$\{(0,2),(3 \lambda,2),(2+2 \lambda,0),(2+4 \lambda,1)\}$,}
\blockentry{$\{(0,1),(3,2),(4,0),(4+3 \lambda,1)\}$,}
\blockentry{$\{(0,2),(2+3 \lambda,2),(3,2),(3+4 \lambda,0)\}$,}
\blockentry{$\{(0,1),(1,2),(1+\lambda,2),(2,2)\}$.}
\end{alignedblocklist}
The short base block is
\begin{alignedblocklist}
\blockentry{$\{(0,3 \lambda,0),(0,3 \lambda,1),(0,2+2 \lambda,1),(0,2+2 \lambda,2),(0,3,0),(0,3,2)\}^{[\sigma]}$.}
\end{alignedblocklist}%
The blocks $\sigma^\varepsilon \mu^j(B_i)$ with $\varepsilon \in \{0,1\}$, $0 \le j \le 2$, $1 \le i \le 4$,
and $(i,j) \ne(1,0)$, the five blocks $C_d$, and this short block form a $\sigma$-invariant $(G,Q,6,1)$
difference family with $f=27$ full and $s=1$ short base blocks.
The five blocks $C_d$ and the short block are fixed by $\sigma$.
The full automorphism group of the resulting Steiner system is $\Gamma=G \rtimes \langle \sigma \rangle$.
\end{example}

\Needspace{4\baselineskip}
\begin{example}[$|G|=855$]\label{ex:855}
Let $G=\Z_{15} \times(\F_{19} \rtimes \Z_3)$, $w=7$, and $Q=\{(3j,0,0):j \in \Z_5\}$. Let $B_1,\dots,B_4$ be the
following four blocks.
\begin{alignedblocklist}
\blockentry{$\{(0,0,0),(1,8,2),(3,4,0),(7,5,1),(8,14,0),(10,3,2)\}$,}
\blockentry{$\{(0,0,0),(1,5,1),(4,12,0),(6,14,2),(8,15,1),(12,1,1)\}$,}
\blockentry{$\{(0,0,0),(1,1,0),(4,15,1),(6,18,2),(9,8,0),(10,11,0)\}$,}
\blockentry{$\{(0,0,0),(1,15,2),(2,17,0),(3,9,2),(4,13,2),(6,1,2)\}$.}
\end{alignedblocklist}%
Let $B_5$ be obtained from $B_4$ by replacing the point $(0,0,0)$ with $(9,1,1)$.
The following four full base blocks are fixed by $\sigma$.
\begin{alignedblocklist}
\blockentry{$\{(0,0,0),(0,1,0),(0,7,0),(0,11,2),(0,15,1),(0,15,2)\}^{[\sigma]}$,}
\blockentry{$\{(0,7,2),(0,10,1),(0,12,1),(0,15,1),(5,0,0),(10,0,0)\}^{[\sigma]}$,}
\blockentry{$\{(0,0,1),(0,9,1),(1,0,0),(4,9,2),(11,9,2),(14,0,0)\}^{[\sigma]}$,}
\blockentry{$\{(0,0,1),(0,2,0),(2,0,0),(7,0,2),(8,0,2),(13,0,0)\}^{[\sigma]}$.}
\end{alignedblocklist}%
The short base block is also fixed by $\sigma$.
\begin{alignedblocklist}
\blockentry{$\{(0,0,0),(0,3,1),(0,4,1),(0,5,2),(0,11,0),(0,12,2)\}^{[\sigma]}$.}
\end{alignedblocklist}%
The blocks $\sigma^\varepsilon \mu^j(B_i)$ with $\varepsilon \in \{0,1\}$, $0 \le j \le 2$, $1 \le i \le 4$, and
$(i,j) \ne(4,0)$, the blocks $B_5$ and $\sigma(B_5)$, the four displayed full base blocks, and the short
base block form a $\sigma$-invariant $(G,Q,6,1)$ difference family with $f=28$ full and $s=1$ short base blocks.
The full automorphism group of the resulting Steiner system is $\Gamma=G \rtimes \langle \sigma \rangle$.
\end{example}

The last two groups are not of the form $A \times(R \rtimes \Z_3)$.

\Needspace{4\baselineskip}
\begin{example}[$|G|=405$]\label{ex:405}
Let $\F_{81}=\F_3(t)$ with $t^4+t^3+t^2+t+1=0$, and write
$c_0+c_1 t+c_2 t^2+c_3 t^3$ as the string $c_3 c_2 c_1 c_0$. Let $G=\F_{81} \rtimes \Z_5$ with
$(u,a)(u',b)=(u+t^a u',\,a+b)$, and $Q=\{(0,a):a \in \Z_5\}$, which is not normal. Let $\theta(u,a)=(u^3,3a)$, an
automorphism of order $4$ induced by the Frobenius automorphism of $\F_{81}$. The following seven blocks represent the $\Gamma$-orbits of a $\theta$-invariant
$(G,Q,6,1)$
difference family with $f=12$ full and $s=4$ short base blocks.
The six representatives of the full base blocks are
\begin{alignedblocklist}
\blockentry{$\{(0000,0),(2100,0),(0010,1),(1221,4),(2012,1),(1022,4)\}^{[\theta^2]}$,}
\blockentry{$\{(0000,0),(2000,4),(0101,2),(1121,4),(2102,1),(1122,3)\}^{[\theta^2]}$,}
\blockentry{$\{(0000,0),(2000,2),(2010,4),(1220,2),(0111,4),(2002,0)\}^{[\theta^2]}$,}
\blockentry{$\{(0000,0),(0210,2),(1020,1),(0001,0),(1211,4),(1222,3)\}^{[\theta]}$,}
\blockentry{$\{(1100,0),(0210,4),(1020,2),(1211,3),(2202,0),(1222,1)\}^{[\theta]}$,}
\blockentry{$\{(0000,0),(0100,0),(0120,2),(2201,3),(0211,2),(2212,2)\}$.}
\end{alignedblocklist}
The representative of the short base blocks is
\begin{alignedblocklist}
\blockentry{$\{(0000,0),(0110,2),(2211,0),(2021,2),(1202,2),(1122,0)\}$.}
\end{alignedblocklist}
The full automorphism group of the resulting Steiner system is $\Gamma=G \rtimes \langle \theta \rangle$.
\end{example}

\Needspace{4\baselineskip}
\begin{example}[$|G|=675$]\label{ex:675}
Let $\F_{25}=\F_5(\lambda)$ with $\lambda^2+\lambda+1=0$. Let $\cH$ be the Heisenberg group defined
in Section~\ref{sec:con}.
Let $G=\F_{25} \rtimes \cH$ with $(u;x,y,z)(u';x',y',z')=(u+\lambda^{x} u';\ (x,y,z)(x',y',z'))$,
and write its elements as $(u;x y z)$. Let
$Q=\{(c;000):c \in \F_5\}$, which is not normal. Let $\sigma(u;x y z)=(-u;x y z)$, an automorphism of order $2$. The
following lists specify the twenty-nine representatives of the $\Gamma$-orbits of a $\sigma$-invariant $(G,Q,6,1)$
difference family with $f=8$ full and $s=43$ short base blocks.
The six representatives of the full base blocks are
\begin{alignedblocklist}
\blockentry{$\{(1+2 \lambda;002),(2+2 \lambda;100),(4;212),(4+3 \lambda;002),(3+3 \lambda;100),(1;212)\}^{[\sigma]}$,}
\blockentry{$\{(0;000),(0;221),(2+3 \lambda;210),(4;121),(3+2 \lambda;210),(1;121)\}^{[\sigma]}$,}
\blockentry{$\{(0;000),(0;012),(2+3 \lambda;120),(2;100),(3+2 \lambda;120),(3;100)\}^{[\sigma]}$,}
\blockentry{$\{(0;000),(0;011),(0;211),(0;212),(4+\lambda;112),(1+4 \lambda;112)\}^{[\sigma]}$,}
\blockentry{$\{(0;000),(3+3 \lambda;120),(3+4 \lambda;021),(3 \lambda;011),(4;022),(3+2 \lambda;012)\}$,}
\blockentry{$\{(0;000),(1;010),(1+\lambda;021),(2;001),(4 \lambda;020),(3+2 \lambda;011)\}$.}
\end{alignedblocklist}
The twenty-three representatives of the short base blocks are
\begin{alignedblocklist}
\blockentry{$\shortblock{(0;111)}{(0;000)}{(0;010)}^{[\sigma]}$,}
\blockentry{$\shortblock{(3;221)}{(0;000)}{(2+3 \lambda;000)}^{[\sigma]}$,}
\blockentry{$\shortblock{(1;211)}{(0;000)}{(4+\lambda;000)}^{[\sigma]}$,}
\blockentry{$\shortblock{(4+3 \lambda;222)}{(0;000)}{(2+3 \lambda;110)}$,}
\blockentry{$\shortblock{(3;102)}{(0;000)}{(1;200)}$,}
\blockentry{$\shortblock{(1;102)}{(0;000)}{(2;022)}$,}
\blockentry{$\shortblock{(1+4 \lambda;120)}{(0;000)}{(4+\lambda;002)}$,}
\blockentry{$\shortblock{(1;120)}{(0;000)}{(2;020)}$,}
\blockentry{$\shortblock{(3;201)}{(0;000)}{(4;002)}$,}
\blockentry{$\shortblock{(3+2 \lambda;112)}{(0;000)}{(2+3 \lambda;200)}$,}
\blockentry{$\shortblock{(3+2 \lambda;101)}{(0;000)}{(4;212)}$,}
\blockentry{$\shortblock{(1;122)}{(0;000)}{(4+3 \lambda;111)}$,}
\blockentry{$\shortblock{(4+4 \lambda;121)}{(0;000)}{(3;200)}$,}
\blockentry{$\shortblock{(2+3 \lambda;102)}{(0;000)}{(3+2 \lambda;010)}$,}
\blockentry{$\shortblock{(4+\lambda;100)}{(0;000)}{(2;220)}$,}
\blockentry{$\shortblock{(2+3 \lambda;211)}{(0;000)}{(1+3 \lambda;120)}$,}
\blockentry{$\shortblock{(2;120)}{(0;000)}{(4;112)}$,}
\blockentry{$\shortblock{(\lambda;202)}{(0;000)}{(1;210)}$,}
\blockentry{$\shortblock{(2;222)}{(0;000)}{(2+3 \lambda;202)}$,}
\blockentry{$\shortblock{(3;111)}{(0;000)}{(2+3 \lambda;001)}$,}
\blockentry{$\shortblock{(3;101)}{(0;000)}{(2+3 \lambda;122)}$,}
\blockentry{$\shortblock{(1+3 \lambda;112)}{(0;000)}{(3;202)}$,}
\blockentry{$\shortblock{(2 \lambda;221)}{(0;000)}{(3+2 \lambda;222)}$.}
\end{alignedblocklist}
The full automorphism group of the resulting Steiner system is $\Gamma=G \rtimes \langle \sigma \rangle$.
\end{example}

\subsection{\texorpdfstring{A difference family relative to $\Z_5 \times(\F_7 \rtimes \Z_3)$}{A difference family relative to Z5 x (F7 : Z3)}}\label{app:blocks-343}

In this subsection, we give the difference family used for $q=343$ in Subsection~\ref{sec:extension-method}.

\Needspace{4\baselineskip}
\begin{example}[$|G|=735$, $N=\Z_5 \times(\F_7 \rtimes \Z_3)$]\label{ex:5146}
Let $G=\Z_5 \times(\F_{49} \rtimes \Z_3)$ with $\F_{49}=\F_7(i)$, $i^2=-1$, and $w=2$, let
$N=\Z_5 \times(\F_7 \rtimes \Z_3)$, and let $\sigma(c,x,a)=(c,x^7,a)$, so that $\sigma$ maps $x_0+x_1 i$ to
$x_0-x_1 i$. The following lists specify the five representatives of the orbits of
$G \rtimes \langle \mu,\sigma \rangle$ on the development of a $\mu$- and $\sigma$-invariant
$(G,N,6,1)$ difference family with $18$ full and $9$ short base blocks. A superscript $[\sigma]$ indicates
that $\sigma(B)$ is a left translate of $B$. Such a representative accounts for three base blocks, and an unmarked
representative accounts for six. The three representatives of the full base blocks are
\begin{alignedblocklist}
\blockentry{$\{(0,0,0),(2,3+3i,2),(3,1+2i,0),(2,4+4i,1),(1,4+i,1),(0,4+5i,0)\}$,}
\blockentry{$\{(0,0,0),(2,i,2),(0,2+2i,1),(4,3+3i,2),(2,3+5i,2),(3,5+4i,2)\}$,}
\blockentry{$\{(0,0,0),(4,i,1),(0,1+2i,0),(1,2+3i,0),(1,3+5i,2),(3,6+4i,0)\}$.}
\end{alignedblocklist}
The two representatives of the short base blocks are
\begin{alignedblocklist}
\blockentry{$\shortblock{(0,i,1)}{(0,0,0)}{(1,3+4i,1)}$,}
\blockentry{$\shortblock{(0,1+3i,1)}{(0,0,0)}{(0,i,0)}^{[\sigma]}$.}
\end{alignedblocklist}
\end{example}

\section{\texorpdfstring{Automorphisms preserving the development}{Automorphisms preserving the development}}\label{app:proofs}

\subsection{Invariant difference families}

In this subsection, we prove four lemmas on difference families that are invariant under a group automorphism.

\begin{lemma}\label{lem:fixp}
Let $\cF$ be an $\alpha$-invariant $(G,N,6,1)$ difference family, where $\alpha \in \Aut(G)$ has prime
order $p \ge 5$ and $\alpha(N)=N$. Let $C=\{g \in G:\alpha(g)=g\}$. If $C \not\le N$, then there is a
$(C,C \cap N,6,1)$ difference family.
\end{lemma}
\begin{proof}
Any two points $x,y \in C$ in distinct cosets of $N$ determine a block fixed by $\alpha$.
Its other four points must also be fixed, since $p \ge 5$. The blocks contained in $C$ thus form a $6$-GDD
with groups the left cosets of $C \cap N$, invariant under left multiplication by $C$. Taking one representative
from each orbit of blocks under $C$ gives the required difference family by Proposition~\ref{prop:known}.
\end{proof}

\begin{lemma}\label{lem:aut3}
Let $\cF$ be an $\alpha$-invariant $(G,N,6,1)$ difference family, where $\alpha \in \Aut(G)$ has order
$3$ and $\alpha(N)=N$. Let $\Gamma=G \rtimes \langle \alpha \rangle$ act on $G$. If $\Gamma_0$
is a normal subgroup of $\Gamma$ of index $3$ with $\alpha \notin \Gamma_0$, then $\Gamma_0$ acts regularly on $G$, and
there is a $(\Gamma_0,N',6,1)$ difference family with $|N'|=|N|$. In particular, if
$|G|$ is odd and $|G| \not\equiv |N| \pmod{30}$, then $\Gamma_0$ is non-abelian.
\end{lemma}
\begin{proof}
The point stabilizers in $\Gamma$ are the conjugates of $\langle \alpha \rangle$, all intersecting the
normal subgroup $\Gamma_0$ trivially. Thus $\Gamma_0$ is regular, since $|\Gamma_0|=|G|$.
The group $\Gamma_0$ preserves the partition into left cosets of $N$. Under the identification $r \mapsto r(1)$,
these correspond to the left cosets
of the subgroup $N'=\{r \in \Gamma_0:r(1) \in N\}$ of order $|N|$. Taking one block from each $\Gamma_0$-orbit
and applying Proposition~\ref{prop:known} gives the required difference family. Theorem~\ref{thm:intro-short}
gives the last assertion.
\end{proof}

If $\alpha$ is conjugation by an element $h$ of order $3$, then $\Gamma$ is the direct product of the
left multiplications by $G$ and of the right multiplication by $h^{-1}$, and for a normal subgroup $K$ of
index $3$ of $G$ with $h \notin K$, the left multiplications by $K$ and the right multiplication by
$h^{-1}$ generate such a group $\Gamma_0 \cong K \times \Z_3$.

Let $\sigma \in \Aut(G)$ be an involution. A base block $B$ is called $\sigma$-invariant if $\sigma(B)$ is a
left translate of $B$. For $g \in G \setminus \{1\}$, the set $\{g,g^{-1}\}$ is called an \emph{inverse pair}. An inverse
pair $\{g,g^{-1}\}$ is called \emph{fixed} if $\sigma(g)=g$ and \emph{inverted} if
$\sigma(g)=g^{-1}$.

\begin{lemma}\label{lem:invcount}
Let $G$ be a group of odd order, let $\sigma \in \Aut(G)$ have order $2$ with $\sigma(N)=N$, and let
$\cF$ be a $\sigma$-invariant $(G,N,6,1)$ difference family.
\begin{enumerate}[label=(\roman*)]
\item Every fixed or inverted inverse pair outside $N$ occurs in the partial differences of a
$\sigma$-invariant base block. Every $\sigma$-invariant base block has a translate fixed by $\sigma$.
\item The number of $\sigma$-invariant short base blocks has the same parity as the number of all short
base blocks.
\item Let $B$ be a full block of $\dev \cF$ fixed by $\sigma$, and let $m$ be the number of fixed points of
$\sigma$ in $B$. Then $m$ is even, and $\partial B$ contains $\binom m2$ fixed and $(6-m)/2$ inverted inverse
pairs, that is, $0$ and $3$, $1$ and $2$, $6$ and $1$, or $15$ and $0$ for $m=0$, $2$, $4$, or $6$.
Moreover, for $m \in \{0,2,4,6\}$, let $x_m$ be the number of $\sigma$-invariant full base blocks whose translates
fixed by $\sigma$ have $m$ fixed points. Let $\phi$ and $\iota$ be the numbers of fixed and inverted inverse
pairs outside $N$, and let $\phi_S$ and $\iota_S$ be the numbers of those in the partial differences of the
$\sigma$-invariant short base blocks. Then
\[
15x_6+6x_4+x_2+\phi_S=\phi,\qquad 3x_0+2x_2+x_4+\iota_S=\iota.
\]
\end{enumerate}
\end{lemma}
\begin{proof}
\begin{enumerate}[label=(\roman*)]
\item Let the pair occur in $\partial B$. Since $\partial(\sigma B)=\sigma(\partial B)$, it also occurs in
$\partial(\sigma B)$. Uniqueness of partial differences implies that $\sigma B$ is a translate of $B$.
The $G$-orbit of a $\sigma$-invariant base block has odd length and is mapped to itself by $\sigma$.
Hence it contains a block fixed by $\sigma$.
\item The automorphism $\sigma$ pairs the $G$-orbits of the base blocks that are not $\sigma$-invariant, and
the two orbits of a pair have the same length. Hence the short base blocks that are not $\sigma$-invariant form
pairs, and their number is even.
\item The $6-m$ points of $B$ not fixed by $\sigma$ are interchanged in pairs, so $m$ is even. For distinct
$u,v \in B$, uniqueness of ordered differences implies that the difference $u^{-1} v$ is fixed exactly when both
$u$ and $v$ are fixed, and inverted exactly when $v=\sigma(u)$. Thus there are $\binom m2$ fixed and $(6-m)/2$
inverted pairs. Since $\partial B$ is unchanged by translation, $m$ depends only on the $G$-orbit of $B$,
so $x_m$ is well defined. By (i),
every fixed or inverted inverse pair outside $N$ occurs in the partial differences of exactly one
$\sigma$-invariant base block. Summing the counts over the $\sigma$-invariant full base blocks and adding
$\phi_S$ and $\iota_S$ gives the equations.
\end{enumerate}
\end{proof}

The following lemma describes the short base blocks of a $\sigma$-invariant difference family in two cases.

\begin{lemma}\label{lem:inv}
Let $G$ be a group of odd order, let $\sigma \in \Aut(G)$ have order $2$ with $\sigma(N)=N$, and let
$\cF$ be a $\sigma$-invariant $(G,N,6,1)$ difference family.
\begin{enumerate}[label=(\roman*)]
\item If $\sigma$ fixes every non-normal subgroup of order $3$ pointwise, then every short base block
has a translate contained in the fixed subgroup of $\sigma$.
\item Suppose $G=A \times(\F_q \rtimes \Z_3)$ as in Section~\ref{sec:con}, with $3 \nmid |A|$, and
$\sigma(c,x,a)=(c,-x,a)$. Every $\sigma$-invariant short base block has a translate $S(x,-x)$ with $x \ne 0$.
Its partial differences contain exactly one inverted inverse pair and no fixed inverse pair.
\end{enumerate}
\end{lemma}
\begin{proof}
For (i), Lemma~\ref{lem:shortdiff} implies that the partial differences of every short block contain
a fixed inverse pair. By Lemma~\ref{lem:invcount}~(i), it has a translate $S$ with $\sigma S=S$. Let $H$ be the stabilizer of $S$, so
that $S=H u \cup H v$.
If $\sigma$ interchanges the cosets, then $H^v=\sigma(H^u)=H^u$, contrary to
Lemma~\ref{lem:cosets}~(ii). Thus each coset is invariant and, since it has odd size, contains a fixed
point. As $\sigma$ fixes $H$ pointwise, both cosets consist of fixed points.

For (ii), the only $\sigma$-invariant subgroup of order $3$ is $H=\Z_3$, since the other
subgroups are generated by $(0,y,1)$ with $y \ne 0$ and are paired by $y \mapsto-y$.
By Lemma~\ref{lem:invcount}~(i), we may take a translate $S$ fixed by $\sigma$. Its stabilizer is $H$,
so $S=H u \cup H v$.
An invariant coset has a fixed point and hence consists of fixed points, which normalize $H$.
If both cosets were invariant, we would have $H^u=H^v=H$, contrary to Lemma~\ref{lem:cosets}~(ii).
Hence $v=\sigma(u)$ after choosing the coset representatives. Taking $u=(c,x,0)$ and translating by
$(-c,0,0)$ gives $S(x,-x)$. The automorphism $\sigma$ maps the inverse pair from $H^u$ to the one from $H^{\sigma(u)}$, and, for
$h \in H \setminus \{1\}$, the pair of $u^{-1} h \sigma(u)$ to the pair of $u^{-1} h^{-1} \sigma(u)$.
Only the pair of $u^{-1} \sigma(u)$ is inverted.
\end{proof}

\subsection{\texorpdfstring{Proofs of Propositions~\ref{prop:fq}, \ref{prop:861}, and~\ref{prop:normal}}{Proofs of Propositions 4.2, 4.3, and 4.5}}

In this subsection, we prove Propositions~\ref{prop:fq}, \ref{prop:861}, and~\ref{prop:normal}. For prime $q \equiv 1 \pmod 3$, the automorphisms of $\F_q \rtimes \Z_3$ are
$(x,a) \mapsto(\beta x+(1-w^a)t,a)$ with $\beta \in \F_q^*$ and $t \in \F_q$.
Indeed, an automorphism preserves the unique Sylow $q$-subgroup and the action of $\Z_3$ on it.
Thus $\Aut(\F_q \rtimes \Z_3) \cong \F_q \rtimes \F_q^*$. Up to conjugacy, a nonidentity automorphism of prime
order is either conjugation by $(t,0)$ for $t \ne 0$, or multiplication of $x$ by a scalar $\beta$ of prime order.
In the following two proofs we may assume prime order and replace an automorphism by a conjugate, since
powers preserve the development and conjugation carries the difference family to an isomorphic one.

\begin{proof}[Proof of Proposition~\ref{prop:fq}]
Conjugation by $(t,0)$ with $t \ne 0$ fixes the subgroup $\F_q \times \{0\}$, which admits no $(\F_q,6,1)$ difference family
by Theorem~\ref{thm:intro-short}. A scalar of prime order at least $5$ fixes only the subgroup $\Z_3$. Lemma~\ref{lem:fixp} rules out both cases. A scalar of order $3$ is conjugation by
$(0,1)$ or its inverse. Lemma~\ref{lem:aut3}, with $K=\F_q \times \{0\}$, gives a regular abelian group of
order $3q \not\equiv 1 \pmod{30}$, a contradiction.

It remains to rule out invariance under $\sigma(x,a)=(-x,a)$. The block $B$ through $(0,0)$ and $(0,1)$
is fixed by $\sigma$.
By Lemma~\ref{lem:inv}~(ii), no invariant short block contains a fixed inverse pair, so $B$ is full.
It has exactly two fixed points and two pairs $\{(x,a),(-x,a)\}$ and $\{(y,b),(-y,b)\}$, with $x,y \ne 0$.
Neither pair can have second coordinate $0$ or $1$, since its differences with the fixed point with that coordinate
would repeat an ordered difference. Hence $a=b=2$, but then
$(x,2)^{-1}(y,2)=(-y,2)^{-1}(-x,2)$, again contradicting the uniqueness of differences in a full block.
\end{proof}

\begin{proof}[Proof of Proposition~\ref{prop:861}]
Since $\nu(G)=7$, Corollary~\ref{cor:k6-counts} gives $s=2$ and $f=7(p-1)/10$.
We have $\Aut(G)=\Aut(\Z_p) \times \Aut(\F_7 \rtimes \Z_3)$, with the second factor of order $42$.
An automorphism of prime order $\ell \ge 5$ has fixed subgroup of order $21$, $7p$, or $7$ by the description above.
Lemma~\ref{lem:fixp} together with Fisher's inequality rules out the first possibility. The same lemma
and Theorem~\ref{thm:intro-short} rule out the latter two, since the fixed subgroups are abelian and their orders
are not $1$ modulo $30$. As $3 \nmid p-1$, an automorphism of order $3$ is conjugation by an element of order
$3$. Lemma~\ref{lem:aut3} with $K=\{(c,x,0)\}$ gives an abelian regular group of order $21p \not\equiv 1 \pmod{30}$,
which is impossible.

Up to conjugacy there are three involutions,
\[
\sigma_1(c,x,a)=(-c,x,a),\qquad \sigma_2(c,x,a)=(c,-x,a),\qquad \sigma_3(c,x,a)=(-c,-x,a).
\]
Use the notation of Lemma~\ref{lem:invcount}~(iii), and let $s_0$ be the number of invariant short base blocks,
which is even by Lemma~\ref{lem:invcount}~(ii).
\begin{enumerate}[label=(\roman*)]
\item For $\sigma_1$, there are $10$ fixed inverse pairs in $\{(0,x,a)\}$ and $(p-1)/2$ inverted pairs in
$Z(G)$. By Lemma~\ref{lem:inv}~(i), both short blocks have translates in the fixed subgroup and exhaust
its ten pairs. Thus every invariant full block has no fixed points by Lemma~\ref{lem:invcount}~(iii) and contributes
three inverted pairs. This implies $3 \mid(p-1)/2$, contrary to $p \equiv 11 \pmod{30}$.
\item For $\sigma_2$, there are $(3p-1)/2$ fixed and three inverted pairs. By Lemma~\ref{lem:invcount}~(iii) and Lemma~\ref{lem:inv}~(ii),
\[
15x_6+6x_4+x_2=\frac{3p-1}2,\qquad 3x_0+2x_2+x_4+s_0=3.
\]
The equations imply $x_2 \equiv 1 \pmod 3$ and $x_2 \le 1$, so $x_2=1$, $x_0=0$, and $x_4+s_0=1$.
As $s_0$ is even, $x_4=1$, giving $30x_6=3p-15$, impossible for $p \equiv 11 \pmod{30}$.
\item For $\sigma_3$, the fixed subgroup is $\Z_3$, giving one fixed inverse pair, and there are $(7p-1)/2$
inverted pairs. An invariant full block has at most two fixed points and contributes three fixed or inverted
pairs by Lemma~\ref{lem:invcount}~(iii). Each short block contributes at most five such pairs. Hence
$(7p+1)/2 \le 3f+10=21(p-1)/10+10$, impossible for $p \ge 11$.
\end{enumerate}
\end{proof}

\begin{proof}[Proof of Proposition~\ref{prop:normal}]
Let $f$ and $s$ be the numbers of full and short base blocks of $\cF$, and let $\Omega$ be the set of $G$-orbits
of blocks of $\dev \cF$, so that $|\Omega|=f+s$. Since $G$ is normal in $\Gamma$, the $\Gamma$-orbits on $\dev \cF$
correspond to the $\langle \alpha \rangle$-orbits on $\Omega$. Let $\sigma(c,x,a)=(c,-x,a)$, so that $\alpha=\sigma$ or
$\alpha^2=\sigma$. We use the notation of Lemma~\ref{lem:invcount}~(iii) for $\sigma$ and $N=Q$, and we let $s_0$ be the
number of $\sigma$-invariant short base blocks.

The fixed inverse pairs outside $Q$ are those of $(c,0,1)$, $c \in \Z_5$, so $\phi=5$, and the inverted inverse pairs
are those of $(0,x,0)$, $x \ne 0$, so $\iota=(q-1)/2$. By Lemma~\ref{lem:inv}~(ii), $\phi_S=0$ and $\iota_S=s_0$. A
block fixed by $\sigma$ meets the fixed subgroup $\{(c,0,a)\}$ in at most three points, one in each coset of $Q$ in
that subgroup. Hence $x_4=x_6=0$. Lemma~\ref{lem:invcount}~(iii) gives $x_2=5$ and $3x_0+s_0=(q-21)/2$, and
Corollary~\ref{cor:k6-counts} gives $3f+s=(3q-1)/2$. Since $q \equiv 1 \pmod 6$, it follows that $s_0 \equiv 2$ and
$s \equiv 1 \pmod 3$. In particular, $s_0 \ge 2$, and hence $q \ge 25$. The elements of $\Omega$ fixed by $\sigma$ are the
orbits of the $\sigma$-invariant base blocks. There are $x_0+5+s_0$ of them, and the two equations give
\[
f+s+x_0+5+s_0=\frac{2(q+2+s+s_0)}3.
\]

Let $\alpha=\sigma$. By Burnside's lemma, the number of $\Gamma$-orbits is
\[
\frac{f+s+x_0+5+s_0}2=\frac{q+2+s+s_0}3.
\]
By Lemma~\ref{lem:invcount}~(ii), $s-s_0$ is even. Since $s-s_0 \equiv 2 \pmod 3$, we have $s-s_0 \ge 2$, so
$s+s_0=(s-s_0)+2s_0 \ge 6$. This gives the bound $(q+8)/3$. Equality holds if and only if $s_0=2$ and $s=4$. Since
$s_0 \equiv 2 \pmod 3$ and $s_0 \le s$, the condition $s=4$ implies $s_0=2$.

Let $\alpha=\theta$, so that $\theta^2=\sigma$. An element of $\Omega$ fixed by $\theta$ is fixed by $\sigma$, and it
contains a block $B$ fixed by $\theta$, since a group of order $4$ acts on an odd number of blocks. The points fixed
by $\theta$ are those of $\Z_3$, and the orbits of length $2$ of $\theta$ are the pairs $\{(c,0,a),(-c,0,a)\}$ with
$c \ne 0$, whose two points lie in the same coset of $Q$. Hence $B$ consists of two points of $\Z_3$ and an orbit of
length $4$. Its partial differences contain the fixed inverse pair of $(0,0,1)$, so $B$ is full by
Lemma~\ref{lem:inv}~(ii), and its $G$-orbit is the one containing this pair. Conversely, $\theta$ fixes $(0,0,1)$ and
hence maps this $G$-orbit to itself. Thus $\theta$ and $\theta^3$ fix exactly one element of $\Omega$, and
Burnside's lemma gives
\[
\frac{f+s+2+x_0+5+s_0}4=\frac{q+5+s+s_0}6
\]
$\Gamma$-orbits. No orbit of a short base block is fixed by $\theta$. Hence the orbits of the $s_0$
$\sigma$-invariant short base blocks form pairs under $\theta$, and those of the other short base blocks form sets of
four. Thus $s_0$ is even and $s-s_0$ is divisible by $4$. Since $s_0 \equiv 2$ and $s-s_0 \equiv 2 \pmod 3$, we have
$s_0 \ge 2$ and $s-s_0 \ge 8$, so $s+s_0 \ge 12$. This gives the bound $(q+17)/6$. Equality holds if and only if $s_0=2$
and $s=10$. If $s=10$, then $s_0 \in \{2,8\}$, and $4 \mid s-s_0$ gives $s_0=2$.
\end{proof}

\begin{remark}
For $q=25$ and $\alpha=\theta$, the above equations give $x_0=0$, $s_0=2$, $3f+s=37$, and $s \equiv 10 \pmod{12}$.
Corollary~\ref{cor:k6-counts} gives $2s \le \nu(G)=25$, so $s=10$ and $f=9$. An exhaustive computer search shows that
there is no $\theta$-invariant difference family with these numbers.
\end{remark}

\FloatBarrier

\section*{Use of generative AI}

This work began in November 2025, motivated by the problem of generalizing the designs of
Banakh, Hetman, and Ravsky~\cite{BHR1,BHR2}. The author used several models through ChatGPT and Codex
(OpenAI) and Claude Code (Anthropic). These tools helped in the computer searches for the base
blocks of the difference families in Appendix~\ref{app:blocks}. They also helped to find the choice
of cyclotomic classes in Lemmas~\ref{lem:q1mod60}--\ref{lem:1r1}, to improve the bounds on $q$ in
Proposition~\ref{prop:large-q}, and to check and simplify proofs. The author takes full
responsibility for the content of the paper.

\end{document}